\documentclass{amsart}

\usepackage{amssymb}
\usepackage[english]{babel}
\usepackage{enumerate}
\usepackage{enumitem}
\usepackage{tikz}
\usepackage{cancel}
\usepackage[all,cmtip]{xy}
\usepackage{geometry}
\usepackage{multicol,multirow,tabularx}
\usepackage{hyperref}
\hypersetup{
    colorlinks,%
    citecolor=blue,%
    filecolor=blue,%
    linkcolor=blue,%
    urlcolor=blue
}

\usepackage{marginnote}
\usepackage[utf8]{inputenc}
\usepackage{tikz-cd}
\usepackage[utf8]{inputenc}
\usepackage[T1]{fontenc}
\usepackage{amssymb}
\usepackage[all]{xy}
\usepackage{graphicx}
\usepackage{amsmath}
\usepackage{colonequals}
\usepackage{xcolor,colortbl}
\usepackage{array}
\usepackage{amsthm}
\usepackage{mathtools}
\usepackage{hyperref}
\usepackage{enumitem}
\newtheorem{thm}{Theorem}[section]
\newtheorem{theorem}[thm]{Theorem}
\newtheorem{lem}[thm]{Lemma}
\newtheorem{lemma}[thm]{Lemma}
\newtheorem{defi}[thm]{Definition}
\newtheorem{prop}[thm]{Proposition}
\newtheorem{cor}[thm]{Corollary}
\newtheorem{corollary}[thm]{Corollary}
\newtheorem{ex}[thm]{Example}
\newtheorem{example}[thm]{Example}

\newtheorem{rem}[thm]{Remark}
\newtheorem{remark}[thm]{Remark}

\newtheorem{introthm}{Theorem}
\newtheorem{prob}[introthm]{Problem}

\theoremstyle{definition}

\newtheorem*{thm*}{Theorem}

\newcommand{\defeq}{\vcentcolon=}

\newcommand{\map}{\longrightarrow}

\newcommand{\ra}{\rightarrow}
\newcommand{\Z}{\mathbb{Z}}

\def\dim{\operatorname{dim}}

\def\rank{\operatorname{rank}}

\def\deg{\operatorname{deg}}

\def\det{\operatorname{det}}

\def\NE{\overline{\operatorname{NE}}}

\def\Pic{\operatorname{Pic}}

\def\Spec{\operatorname{Spec}}

\def\Bir{\operatorname{Bir}}

\def\Aut{\operatorname{Aut}}

\def\Mov{\operatorname{Mov}}

\def\disc{\operatorname{disc}}

\newcommand{\ZZ}{\mathbb{Z}}
\newcommand{\QQ}{\mathbb{Q}}

\newcommand{\CC}{\mathbb{C}}
\newcommand{\PP}{\mathbb{P}}

\newcommand{\rmap}{\dasharrow}
\newcommand{\psmap}{\smash{\xymatrix@C=0.5cm@M=1.5pt{ \ar@{..>}[r]& }}}
\definecolor{myorchid}{HTML}{9837ba}

\title{Gizatullin's problem for K3 surfaces in Fano threefolds} 

\author{Michela Artebani}
\address{ \sc Michela Artebani,
Departamento de Matemática,
Universidad de Concepción,
Avenida Esteban Iturra s/n,
Concepción, Chile
}
\email{martebani@udec.cl}
\author{Alice Garbagnati}
\address{\sc Alice Garbagnati,
Dipartimento di Matematica ``Federigo Enriques'',
Università degli Studi di Milano,
Via Cesare Saldini 50,
20133 Milano, Italy
}
\email{alice.garbagnati@unimi.it}
\author{Daniela Paiva}
\address{\sc Daniela Paiva
Departement Mathematik und Informatik,
Universität Basel,
Spiegelgasse 1,
4051 Basel, Switzerland
}
\email{danielaalejandra.paivapenuela@unibas.ch}
\date{}

\begin{document}

\begin{abstract}
We formulate and study a version of Gizatullin’s problem for anticanonical K3 surfaces in Fano threefolds: given a smooth K3 surface $S\in |-K_Y|$, we ask which automorphisms of $S$ are induced by birational self-maps of the ambient threefold $Y$. We first describe three geometric settings in which involutions of anticanonical K3 surfaces arise from birational involutions of weak Fano threefolds, namely hyperelliptic anticanonical models, conic bundles, and del Pezzo fibrations of degree one or two. We then study blow-ups of Fano threefolds along curves contained in anticanonical K3 sections and use the volume-preserving Sarkisov program to obtain numerical restrictions on curves that can initiate such birational transformations. As a consequence, when $Y$ has Picard number one and $S$ has Picard number two, we prove that non-regular birational self-maps of $Y$ inducing automorphisms of $S$ can occur for only finitely many Picard lattices of $S$. Finally, we give a complete analysis for Aut-general K3 surfaces of Picard number two embedded in $\mathbb P^4$ as complete intersections of a quadric and a cubic. Viewing these surfaces as anticanonical sections of three different Fano threefolds, we determine, in terms of the discriminant of their Picard lattice, when their automorphism groups are induced by birational transformations of each ambient threefold.
\end{abstract}
 
\maketitle
\tableofcontents

\section{Introduction}

Projective K3 surfaces are smooth projective regular surfaces with trivial canonical bundle. In particular, they do not admit a canonical model. 
As a consequence, automorphisms of the abstract surface $S$ are not necessarily automorphisms of an embedded model $\varphi_{|h|}(S)\subset\mathbb{P}^n$, i.e. they are not necessarily induced by automorphisms of the ambient projective space. 
The Matsumura and Monsky results, \cite{Matsumura}, show that the K3 surfaces which are quartic hypersurfaces in $\mathbb{P}^3$ are the unique exceptional case in the classical extension theorem. Indeed, they prove that if $X\subset \mathbb P^n$, with $n\geq 3$, is a smooth
hypersurface of degree $d\geq 3$, then every
automorphism of $X$ is induced by a projective transformation of
$\mathbb P^n$ except when $(n,d)=(3,4)$.

 If $S$ is a K3 surface admitting a model as a smooth
quartic in $\mathbb{P}^3$ and has Picard number one, then $\operatorname{Aut}(S)$ is trivial,
whereas for larger Picard number there are many examples with infinite
automorphism group. On the other hand, the subgroup induced by projective
transformations is always finite. 

It is therefore
natural to ask whether automorphisms that do not extend regularly to the
ambient projective space may nevertheless extend birationally. This leads
to the following classical problem, attributed to Gizatullin; see
\cite{Do}.

\begin{prob}[Gizatullin]\label{prob:Gizatullin for P3} Let $S$ be a smooth quartic surface in $\mathbb{P}^3$. Is every nontrivial automorphism of $S$ induced by a birational automorphism of  $\mathbb{P}^3$? If not, can one characterize the automorphisms of $S$
that are induced by birational transformations of $\mathbb{P}^3$?
\end{prob}
Oguiso exhibited both examples of smooth quartic surfaces whose full automorphism group is induced by birational transformations of 
$\mathbb P^3$, and examples for which no nontrivial automorphism arises in this way  \cite{Oguiso1,Oguiso2}. A central tool for the negative results is a theorem
of Takahashi \cite[Theorem~2.3 and Remark~2.4]{Takahashi}, which constrains
the curves that may occur as centers of a Cremona transformation preserving
a smooth quartic surface. Building on this idea, Paiva and Quedo obtained a
discriminant bound which excludes the existence of non-projective Cremona
transformations for all but finitely many rank two Picard lattices of quartics in $\mathbb{P}^3$, \cite{paivaquedo}.

Araujo, Paiva and Zikas subsequently introduced a different and more
geometric approach based on the volume-preserving Sarkisov program for the
Calabi--Yau pair $(\mathbb P^3,S)$ \cite{APZ}. A key ingredient of their
work is the classification of the curves $C\subset S$ whose blow-ups can
initiate Sarkisov links. This gives a sharper obstruction to the existence
of Cremona transformations preserving $S$. In the complementary cases,
they analyze the automorphism group of a general quartic surface and
construct Cremona transformations realizing its generators, sometimes as
compositions of several Sarkisov links. In this way they obtain a complete
solution of Gizatullin's problem for general quartic K3 surfaces of Picard
number two: either the restriction map from the decomposition group of the
quartic is surjective onto $\operatorname{Aut}(S)$, or its image is trivial.

Focusing on K3 surfaces of Picard number 
$2$ is natural, since this is the first nontrivial case in which the problem arises. 
Furthermore, for an
Aut-general K3 surface of Picard number two, the automorphism group is
determined by its Picard lattice; see, for instance, \cite{Galluzzi}. Here a
K3 surface is called Aut-general if every automorphism acts as $\pm
\operatorname{id}$ on its transcendental lattice. This condition holds for
a very general member of each family with fixed Picard lattice.

Problem \ref{prob:Gizatullin for P3} allows several reasonable generalizations, for example one can ask similar questions for K3 surfaces embedded in $\mathbb P^n$.

In this paper we adopt a different point of view: 
regarding quartic surfaces in $\mathbb{P}^3$ as anticanonical hypersurfaces in the Fano 3-fold $\mathbb{P}^3$, we extend Gizatullin's question to anticanonical K3 surfaces in arbitrary Fano threefolds.

\begin{prob}\label{prob:Gizatullin} Let $Y$ be a Fano threefold and $S\in |-K_Y|$ be a K3 surface in its anticanonical linear system. Is every nontrivial automorphism of $S$ induced by a birational self-map of the threefold $Y$? If not, can one characterize the automorphisms of $S$ that are induced by birational transformations of $Y$?
\end{prob}

More precisely, let $\operatorname{Bir}(Y,S)$ be the subgroup of
$\operatorname{Bir}(Y)$ consisting of birational maps that preserve $S$ and
induce a birational self-map of it,  and let
$\operatorname{Aut}(Y,S)=\operatorname{Aut}(Y)\cap
\operatorname{Bir}(Y,S)$. 
Since every birational self-map of a smooth K3
surface is regular, restriction gives a homomorphism
\[
 \operatorname{Bir}(Y,S)\longrightarrow \operatorname{Aut}(S).
\]
Thus Problem~\ref{prob:Gizatullin} asks for the image of this homomorphism.
The formulation keeps the K3 surface in codimension one, as in the original
problem, but brings into play the birational geometry of Fano and weak Fano
threefolds.
It is essential that this is a problem about the pair $(Y,S)$, rather than
about the abstract surface alone. The same polarized K3 surface may occur as
an anticanonical divisor in different Fano threefolds, and an automorphism of
$S$ may be induced birationally in one ambient threefold but not in another. We study Problem \ref{prob:Gizatullin} 
mainly for Fano threefolds with Picard number $1$. 

There is also a sharp distinction between extension by a regular
automorphism and extension by a birational map. The regular extension
problem has recently been studied for hypersurfaces in more general
polarized varieties by Quedo \cite{Quedo26}.\\ 

Our first
results provide geometric constructions that work without any assumption on
$\rho(S)$. They arise from three structures on weak Fano
threefolds: hyperelliptic anticanonical models, conic bundles, and del Pezzo
fibrations of degree one or two.

\begin{theorem}\label{thm:intro-geometric-involutions}
Let $X$ be a smooth weak Fano threefold and let $S\in |-K_X|$ be a smooth
K3 surface. Assume that one of the following holds:
\begin{enumerate}
\item the anticanonical map $\varphi_{|-K_X|}$ has degree two;
\item there is a conic bundle $\pi\colon X\to \mathbb P^2$ such that
      $-K_X$ is $\pi$-ample;
\item there is a del Pezzo fibration $\pi\colon X\to \mathbb P^1$ whose
      general fiber has degree one or two.
\end{enumerate}
Then $X$ admits a birational involution whose restriction to $S$ is an
involution. In the first two cases, the induced involution is the covering
involution of the (generically finite) degree-two morphisms obtained by restricting $\varphi_{|-K_X|}$ and $\pi$ to $S$. In the third case, the involution preserves each fiber of the genus-one fibration 
$\pi_{|S}$.
\end{theorem}

A systematic way of producing such weak Fano models is to blow-up the
ambient Fano threefold along a curve contained in the K3 surface. Let
$\operatorname{Pic}(Y)=\mathbb ZH$, write $-K_Y=sH$ and $H^3=h$, and set
$H_S=H|_S$. If $C\subset S$ is a smooth curve and
$p\colon X=\operatorname{Bl}_C(Y)\to Y$ is the blow-up, then the strict
transform of $S$ is isomorphic to $S$, belongs to $|-K_X|$, and
\[
 (-K_X)|_S=sH_S-C.
\]
This observation turns positivity and projective properties of $-K_X$ into
questions about divisors on the K3 surface.

\begin{theorem}\label{thm:intro-hyperelliptic-blowup}
Let $Y$ be a Fano threefold with $\operatorname{Pic}(Y)=\mathbb ZH$,
$-K_Y=sH$ and $H^3=h$. Let $S\in |-K_Y|$ be smooth, $C\subset S$ be
a smooth curve, and $X=\operatorname{Bl}_C(Y)$. If the divisor
$sH_S-C$ is ample, base point free and hyperelliptic, then $X$ is a
hyperelliptic weak Fano threefold. Its covering involution induces the
covering involution associated with $|sH_S-C|$ on $S$, and hence gives a
birational self-map of $Y$ inducing an involution of $S$.
\end{theorem}

If $C$ has genus $g$ and degree $d=H\cdot C$, the condition
$(sH_S-C)^2=2$ is equivalent to
\[
 g=\frac{4+2sd-s^3h}{2}.
\]
Consequently, when this equality holds and $sH_S-C$ is ample and base
point free, the anticanonical model of $X$ is a double cover of $\mathbb P^3$
and its restriction to $S$ is a double cover of $\mathbb P^2$.

For obstructions and finiteness results we use the volume-preserving
Sarkisov program for the log Calabi--Yau pair $(Y,S)$
\cite{CortiKal,ACM}. A birational self-map of $Y$ inducing an automorphism
of $S$ is volume preserving and therefore decomposes into
volume-preserving Sarkisov links. If the map is not regular, the first link
starts by extracting a curve $C\subset S$ which is not a complete
intersection. Writing $g=p_a(C)$ and $d=H\cdot C$, we obtain that if the extraction of $C$ starts a volume-preserving Sarkisov link, then $g$ and $d$ satisfy the following bounds
\[
 0\leq g<\frac{d^2}{2sh}+1<\frac{s^3h}{2}+1,
 \qquad 0<d<s^2h.
\]
In particular, only finitely many numerical types of curves may initiate
such a link. When $\rho(S)=2$, this yields a finiteness theorem for the
possible Picard lattices.

\begin{theorem}\label{thm:intro-finiteness}
Let $Y$ be a Fano threefold such that
$\operatorname{Pic}(Y)=\mathbb ZH$, $-K_Y=sH$ and $H^3=h$. Let
$S\in |-K_Y|$ be a smooth K3 surface with $\rho(S)=2$, and let
$r=\operatorname{disc}\operatorname{Pic}(S)$. If
\[
 r<-(s^2h-1)^2-2sh,
\]
then
\[
 \operatorname{Bir}(Y,S)=\operatorname{Aut}(Y,S).
\]
Consequently, every automorphism of $S$ that extends birationally to $Y$ also extends regularly to $Y$. In particular, for fixed $Y$, non-regular birational self-maps inducing
automorphisms of $S$ can occur for only finitely many isometry classes of
rank-two Picard lattices.
\end{theorem}

Our principal case study consists of degree-six K3 surfaces. Let
$S\subset \mathbb P^4$ be a smooth complete intersection of a quadric and a
cubic. Such a surface may occur as an anticanonical divisor in three Fano
threefolds of Picard number one: a smooth cubic threefold
$T\subset\mathbb P^4$, a smooth quadric threefold $Q\subset\mathbb P^4$,
and a smooth complete intersection $Z=Z_{2,3}\subset\mathbb P^5$. The
answer depends on which of these ambient threefolds is chosen. For
Aut-general surfaces of Picard number two, it is completely determined by
the discriminant of the Picard lattice.

\begin{theorem}\label{thm:intro-degree-six}
 Let $S \subset \mathbb{P}^4$ be an Aut-general K3 surface
of degree six with $\rho(S)=2$, and let
$r=\operatorname{disc}\operatorname{Pic}(S)$.
For each realization of $S$ as an anticanonical divisor
in a smooth threefold $Y\in\{T,Q,Z\}$, the restriction
homomorphism
$
\operatorname{Aut}(Y,S)\rightarrow \operatorname{Aut}(S)
$
has trivial image (in particular $\operatorname{Aut}(Y,S)=\{1\}$  if $Y$ is either $T$ or $Q$). Moreover, the following statements hold.
\begin{enumerate}
\item
If $Y=T$, then $\operatorname{Bir}(T,S)=\{1\}$
for $r<-37$ or $r=-33$.
For $-37\leq r<0$ and $r\neq -33$, the restriction map
$
\operatorname{Bir}(T,S)\rightarrow \operatorname{Aut}(S)
$
is surjective.

\item
If $Y=Q$, then $\operatorname{Bir}(Q,S)=\{1\}$
for $r<-76$ or $r\in\{-60,-72,-73\}$.
For $-76\leq r<0$ and $r\notin\{-60,-72,-73\}$,
the restriction map
$
\operatorname{Bir}(Q,S)\rightarrow \operatorname{Aut}(S)
$
is surjective.

\item
If $Y=Z$ and $r<-16$, then
$
\operatorname{Bir}(Z,S)=\operatorname{Aut}(Z,S),
$
and the restriction map
$\operatorname{Bir}(Z,S)\to\operatorname{Aut}(S)$
has trivial image.
For $-16\leq r<0$, this restriction map is surjective.
\end{enumerate}
\end{theorem}
 
We conclude the introduction with an outline of the paper.

In Section \ref{sec: preliminaries} 
 we fix notation and collect preliminary results
on Fano threefolds and their anticanonical K3 sections.
We relate the anticanonical linear system of a threefold
to its restriction to a smooth anticanonical divisor,
and give criteria for an automorphism of a hypersurface
to extend to the ambient Fano variety.

Section \ref{Sec: examples} establishes the three geometric constructions summarized in
Theorem~\ref{thm:intro-geometric-involutions}. We treat hyperelliptic weak
Fano threefolds, conic bundles over $\mathbb P^2$, and del Pezzo fibrations
of degree one or two. These constructions produce birational involutions of
the ambient threefold and do not depend on the Picard number of the K3
surface.

In Section \ref{sec: blowing up a curve} we study blow-ups $X=\operatorname{Bl}_C(Y)$ along curves
$C\subset S$. We characterize the weak Fano condition in terms of the
divisor $sH_S-C$, apply the hyperelliptic construction, and introduce the
volume-preserving Sarkisov program for the pair $(Y,S)$. We then derive the
numerical restrictions on the genus and degree of a curve that can initiate
a Sarkisov link.

Section \ref{sec: autom of K3 surface with Picard number 2} turns to K3 surfaces of Picard number two. After recalling the
relevant lattice theory and the description of their automorphism groups,
we distinguish automorphisms induced by the ambient projective space from
those requiring genuinely birational transformations. We prove
Theorem~\ref{thm:intro-finiteness} and formulate a practical procedure,
combining the discriminant bound, the search for suitable curves, and the
analysis of the resulting Sarkisov links, for addressing
Problem~\ref{prob:Gizatullin} in Picard number two.

Finally, Section \ref{sec: degree 6 and Picard number 2 K3 surfaces} carries out this procedure for degree-six K3 surfaces of
Picard number two. We classify the possible Picard lattices and their
automorphism groups, determine the curves whose blow-ups are weak Fano or
initiate Sarkisov links, and construct the required birational maps for the
three ambient Fano threefolds $T$, $Q$, and $Z$. This proves
Theorem~\ref{thm:intro-degree-six}.

Throughout the paper, we work over the field of complex numbers.\\

\paragraph{\textit{Acknowledgements}}  
This project was motivated by the series of lectures in the Latin American and Caribbean Workshop on Mathematics and Gender, May 15 - 20, 2022. The authors would like to thank Carolina Araujo and Sokratis Zikas for their valuable contributions and insights during the preparation of this work. 
Michela Artebani was partially supported by the VRID Research Grant
No.~2025001474INV of the Universidad de Concepci\'on (Chile) and Proyecto ANID/FONDECYT/Regular 1211708.
Alice Garbagnati is a member of INDAM-GNSAGA. 
Daniela Paiva was supported by grants from CAPES, Instituto Serrapilheira (Chamada 07/2023), and ERC StG Saphidir No. 101076412.

\section{Preliminaries and first results}\label{sec: preliminaries}
\subsection{Fano 3-folds and anticanonical K3 surfaces}\label{sec: preliminaries on Fano and anticanonical K3s}

We recall that a smooth projective variety is called {\em Fano} if its anticanonical divisor is ample, {\em weak Fano (or almost Fano)} if the anticanonical divisor is big and nef, and  {\em strictly weak Fano} if it is weak Fano and not Fano.

If $Y$ is a Fano 3-fold, the {\em index} of $Y$ is the positive integer $s$ such that $-K_Y=sH_Y$ for some primitive ample class $H_Y$ and the {\em degree} of $Y$ is $h:=H_Y^3$. We set
\[
g_Y:=1+\frac{(-K_Y)^3}{2s^2}.
\]
When $s=1$ this is the {\em genus} of $Y$. 
Observe that $(-K_Y)^3=s^3h$.

By \cite{Sh}, if $Y$ is a smooth Fano 3-fold, then the general member of $|-K_Y|$ is smooth. Moreover, each smooth irreducible surface $S$ in the linear system $|-K_Y|$ is a K3 surface equipped with the ample class $H_S={H_Y}|_{S}$, obtained by the restriction of $H_Y$. 
Observe that 
\[
H_S^2=({H_Y}_{|S})^2=H_Y^2(-K_Y)=sH_Y^3=sh,
\]
thus the arithmetic genus of the curves in the linear system associated to $H_S$ is $g_Y$.
The class $H_S$ is primitive in ${\rm Pic}(S)$, more generally the following proposition holds.

\begin{prop}\label{prop: Pic(y)->Pic(S) injective}
Let $Y$ be a smooth Fano $3$-fold or a smooth weak Fano $3$-fold whose anticanonical morphism does not contract divisors to points and $S\in |-K_Y|$ be a smooth K3 surface. Then the restriction \[\Pic(Y)\to \Pic(S)\] is injective with torsion free cokernel.
\end{prop}

The proposition is an immediate consequence of a version of Lefschetz hyperplane theorem \cite[Theorem C]{Fu} when one assumes $Y$ to be a Fano 3-fold, and it is proved in \cite[Lemma 6.4]{CHNP} when $Y$ is weak Fano and its anticanonical morphism does not contract divisors to points.
If $-K_Y$ is very ample, the Noether-Lefschetz theorem in \cite[Theorem~1]{RS09} implies that, for a very
general member $S\in |-K_Y|$, the restriction map in the statement
is an isomorphism. Indeed, in this case
$\omega_Y\otimes\mathcal O_Y(-K_Y)\simeq\mathcal O_Y$ is globally
generated. Without the very ampleness assumption, this need not hold;
see, for instance, Example~\ref{ex: anticanoncial Fano (4,1)} below.

The classification of smooth Fano 3-folds with Picard number one is known and consists of 17 classes (see \cite{IskI} and \cite{IskII}, \cite[Section 12.2]{IskProk} or \cite{fanography}). The possible values for $(-K_Y^3,s)$ are the following: 
\[
(2d,1),\ d\in \{1,\dots,11\}\backslash \{10\}\quad (8e,2),\  e\in\{1,\dots,5\}\quad (54,3)\quad (64,4).
\]
The following result describes the geometry of some of their anticanonical K3 surfaces.

\begin{lemma}\label{lem: K3 in Fanos}
Let $Y$ be a Fano $3$-fold with Picard number one and $S\in |-K_Y|$ be a smooth K3 surface, then $H_S$ is primitive and $H_S^2=sh.$ The linear system $|H_S|$ on $S$ consists of curves of arithmetic genus $g_Y$ and $g_Y\leq 12$, $g_Y\neq 11$. Moreover,
\begin{itemize}
\item If $\varphi_{|H_S|}:S\ra\mathbb{P}^2$ is a double cover of $\mathbb{P}^2$ branched along a sextic, then  $(-K_Y^3,s)\in\{(2,1),(8,2)\}$. 
\item If $\varphi_{|H_S|}:S\ra\mathbb{P}^3$ is an embedding of $S$ as a quartic in $\mathbb{P}^3$, then  $(-K_Y^3,s)\in\{(4,1), (16,2), (64,4)\}$.
\item If $\varphi_{|H_S|}:S\ra\mathbb{P}^3$ is a double cover of a quadric in $\mathbb{P}^3$,  then $(-K_Y^3,s)\in\{(4,1), (16,2)\}$.
\item If $\varphi_{|H_S|}:S\ra\mathbb{P}^4$ is an embedding of $S$ in $\mathbb{P}^4$ as a complete intersection of a cubic and a quadric,  then $(-K_Y^3,s)\in\{(6,1),(24,2),(54,3)\}$.
\item If $\varphi_{|H_S|}:S\ra\mathbb{P}^5$ is an embedding of $S$ in $\mathbb{P}^5$ as complete intersection of three quadrics, then $(-K_Y^3,s)\in\{(8,1),(32,2)\}$. 
\end{itemize}
\end{lemma}
\begin{proof} The primitivity of $H_S$ follows by Proposition \ref{prop: Pic(y)->Pic(S) injective}. The description of the Fano 3-folds is well known, see \cite{IskProk}, and then also the description of their anticanonical sections follows.\end{proof}

Observe that in the case $(-K_Y^3,s)=(4,1)$ appearing in the third item, $Y$ belongs to the subfamily of Fano $3$-folds consisting of double covers of quadrics in $\mathbb{P}^4$ branched along a divisor cut out by a quartic hypersurface.

\subsection{Anticanonical linear systems}
We now show that if $S$ is a smooth surface in the anticanonical linear system of a smooth projective threefold $X$, then several properties of the anticanonical linear system of $X$ can be translated in terms of its restriction to $S$.

\begin{prop}\label{anticanonical-ls}
Let $X$ be a smooth projective threefold such that $H^1(X,\mathcal O_X)=0$ 
and let $S\in |-K_X|$ be a smooth surface.  Set $M:=(-K_X)|_S$. Then the following hold:
\begin{enumerate}[label=(\roman*)]
\item the restriction map $H^0(X,-K_X)\to H^0(S,M)$ is surjective;
\item  $|-K_X|$ is base point free if and only if $|M|$ is base point free;
\item  $-K_X$ is nef if and only if $M$ is nef;
\item if $-K_X$ is big, then $M$ is big;
\item $-K_X$ is nef and big if and only if $M$ is nef and big.
\end{enumerate}
\end{prop}

\begin{proof}
Since $S\in |-K_X|$, for any positive integer $m$ we have an exact sequence
\begin{equation}\label{exseq}
0\to \mathcal O_X(-(m-1)K_X) \to \mathcal O_X(-mK_X)\to \mathcal O_S(mM)\to 0.
\end{equation}
By the hypothesis $H^1(X,\mathcal O_X)=0$, the induced exact sequence in cohomology with $m=1$ gives the statement in  (i). The exact sequence also implies that
\[
h^0(-mK_X)\leq \sum_{k=1}^m h^0(kM)+1.
\]
If $M$ is not big, then its sections grow at most linearly, i.e. $h^0(kM)=O(k)$, and thus $\sum_{k=1}^m h^0(kM)+1=O(m^2)$. 
The previous inequality thus implies that $-K_X$ is not big, proving (iv).

By (i), the complete linear system $|M|$ is exactly the restriction of $|-K_X|$ to $S$.
If $|-K_X|$ is base point free, then its restriction to $S$ is base point free, and therefore $|M|$ is base point free. 
Conversely, if $p\in X$ is a base point of $|-K_X|$, then $p\in S$ and is a base point of $|M|$. This proves (ii).

If $-K_X$ is nef, then its restriction $M$ is nef. Conversely, if $-K_X$ is not nef, then there exists a curve $C$ such that $(-K_X)\cdot C<0$. 
This curve must be contained in the base locus of $|-K_X|$, in particular it is contained in $S$ and $M\cdot C=(-K_X)\cdot C<0$. Thus $M$ is not nef. 
This proves (iii)

For a nef divisor on a smooth projective variety, bigness is equivalent to positivity of the top self-intersection. 
Observe that $(-K_X)^3=(-K_X)_{|S}^2=M^2$ since $S\sim -K_X$. Thus $-K_X^3>0$ if and only if $M^2>0$, proving (v). 
\end{proof}

\begin{cor}
Let $X$ be a smooth projective threefold such that $H^1(X,\mathcal O_X)=0$ 
and $S\in |-K_X|$ be a smooth surface. 
Then $X$ is weak Fano if and only if $(-K_X)_{|S}$ is nef and big.
\end{cor}

If the anticanonical linear system of a weak Fano $3$-fold $X$ is base point free, then the associated morphism 
\[
\varphi_{|-K_X|}:X\to \varphi(X)\subseteq \mathbb{P}^{N},\quad N=\frac{(-K_X)^3}{2}+2,
\]
factorizes as $\mu\circ \psi$, where $\psi:X\to X'$ is a morphism with connected fibers onto a Gorenstein Fano $3$-fold $X'$ with canonical singularities and $\mu: X'\to \varphi(X)$ is a finite morphism of degree one or two. 
In the first case $\varphi(X)$ is a threefold of degree $2(N-2)$. In the second case $X$ (or $X'$) is called {\em hyperelliptic} and $W=\varphi(X)$ is a variety  with $\deg(W)={\rm cod}(W)+1$ \cite{JPRI, JPRII}. 
 
By Proposition \ref{anticanonical-ls} we obtain the following. Recall that a divisor on a K3 surface is called hyperelliptic if the associated linear system is base point free and defines a degree two morphism.

\begin{cor}\label{deg}
Let $X$ be a weak Fano threefold such that $|-K_X|$ is base point free, $S\in |-K_X|$ be a K3 surface 
and $M:=(-K_X)_{|S}$. Then 
$\deg(\varphi_{|-K_X|})=\deg(\varphi_{|M|})$. 
In particular $X$ is hyperelliptic if and only if 
$M$ is hyperelliptic on $S$.
\end{cor}
\begin{proof}
Let $\varphi=\varphi_{|-K_X|}$, $\sigma\in H^0(X,-K_X)$ be a section defining $S$ and let
$H_\sigma\subset \mathbb P(H^0(X,-K_X)^\vee)$ be the corresponding hyperplane. Then $S=\varphi^{-1}(H_\sigma)$.
Moreover, under the natural identification of $\mathbb P(H^0(S,M)^\vee)$ with the hyperplane $H_\sigma$, the morphism $\varphi_{|M|}$ coincides with the restriction of $\varphi$ to $S$ by Proposition \ref{anticanonical-ls}. 
Let $D=\varphi(S)$. Observe that $S=\varphi^*(D)$ since $D$ is an hyperplane section of $\varphi(X)$.

Since $X$ is weak Fano,  $\varphi$ is generically finite of degree $d$. By the projection formula 
\[
\deg(\varphi_{|S})D=\varphi_*(S)=\varphi_*\varphi^*(D)=dD.
\]
Thus $\deg(\varphi_{|M|})=\deg(\varphi_{|S})=d$.
\end{proof}

The classification of hyperelliptic smooth Fano $3$-folds has been given in \cite{IskI} and \cite{IskII}.

In particular the only examples of hyperelliptic smooth Fano $3$-folds with Picard number one are the following:
\begin{itemize}
\item $(-K_Y^3,s)=(2,1)$: $W=\mathbb P^3$ and the branch locus is a sextic surface;
\item $(-K_Y^3,s)=(4,1)$: $W$ is a quadric in $\mathbb P^4$ and the branch locus is cut out by a quartic hypersurface;
\item $(-K_Y^3,s)=(8,2)$: $W$ is a cone over the Veronese surface and the branch locus is cut out by a cubic hypersurface.
\end{itemize}
 The classification of singular hyperelliptic Fano $3$-folds with canonical Gorenstein singularities is given in \cite{PrzhiyalkovskiCheltsovShramov}, see also \cite{JPRI, JPRII} for the case of Picard number two.

\subsection{Extending automorphisms to the ambient variety}

We now discuss conditions which assure that an automorphism of a projective variety, or more specifically a hypersurface of a Fano variety, is induced by the ambient space.

 \begin{prop}\label{prop: automorphism preserving ample divisors} 
 Let $X$ be a smooth projective variety, $\varphi:X\to \mathbb{P}(H^0(X,H)^{\vee})\cong\mathbb P^n$ be a morphism associated to a base point free class $H\in {\rm Pic}(X)$ and $\alpha\in {\rm Aut}(X)$. There exists an automorphism 
 $\tilde \alpha\in {\rm Aut}(\mathbb P^n)$ such that $\tilde \alpha\circ \varphi=\varphi\circ \alpha$ if and only if $\alpha^*(H)=H$.
 In particular, if $\varphi$ is an embedding and $X$ is identified to $\varphi(X)$, $\alpha$ is induced by an automorphism of $\mathbb P^n$ if and only if $\alpha^*(H)=H$.
\end{prop}
\proof  
Assume first that there exists $\tilde \alpha\in {\rm Aut}(\mathbb P^n)$ such that $\tilde \alpha\circ \varphi=\varphi\circ \alpha$. 
Since every automorphism of $\mathbb P^n$ preserves $\mathcal O_{\mathbb P^n}(1)$, we get
\[
\alpha^*H
=\alpha^*\varphi^*\mathcal O_{\mathbb P^n}(1)
=\varphi^*\tilde\alpha^*\mathcal O_{\mathbb P^n}(1)
\simeq \varphi^*\mathcal O_{\mathbb P^n}(1)
=H.
\]
Hence $\alpha^*(H)=H$. 
Conversely, if $\alpha^*(H)=H$, then $\alpha$ induces a linear automorphism 
of $V=H^0(X,H)$ and of its dual $V^{\vee}$ which defines a projectivity $\tilde\alpha$ of $\mathbb P(V^\vee)$ with the required properties.
\endproof

\begin{rem}\label{auto-finite} {\rm If $X\subseteq \mathbb P^n$ is a smooth projective variety, then the group ${\rm Aut}(\mathbb P^n,X)$ of automorphisms of $\mathbb P^n$ preserving $X$ is an algebraic group.
This implies that, in case it is discrete, it is a finite group. 
This holds if $X$ is non-degenerate and $\dim {\rm Aut}(X)=h^0(X,T_X)=0$, 
since the restriction homomorphism
$
\Aut(\mathbb P^n,X)\to \Aut(X)
$
is injective.}
\end{rem}

We now consider hypersurfaces in Fano varieties of Picard number one.
The following result shows that 
automorphisms of either hypersurfaces of dimension $\geq 3$, or surfaces which are not anticanonical, are always induced by projectivities in any embedding of $Y$.

\begin{prop}\label{prop:aut non K3 case}
Let $Y$ be a Fano variety of dimension $\geq 3$ with $\Pic(Y)=\Z H$, where $H$ is ample,  and $W\subset Y$ be a smooth hypersurface.
Let $H_W:={H}_{|W}$ and $\alpha\in {\rm Aut}(W)$ be an automorphism of $W$. 
If either $\dim(Y)\geq 4$ or
the class of $W$ in $\Pic(Y)$ is not $-K_Y$, then $\alpha^*(H_W)=H_W$.  
If $H_W$ is very ample, then 
$\alpha$ is the restriction to $\varphi_{|H_W|}(W)$ of a projectivity of $\mathbb{P}(H^0(W,H_W)^{\vee})$.
\end{prop}
\proof 
If $\dim(Y)\geq 4$, then $\Pic(W)\cong \Pic(Y)=\mathbb Z H_W$ by the Lefschetz hyperplane theorem, thus $\alpha^*(H_W)=H_W$.
Assume now that $-K_Y=sH$ and that the class of $W$ in $\Pic(Y)$ is $dH$,  where $s,d$ are distinct positive integers. 
By adjunction formula $K_W=(K_Y+[W])_{|W}=(d-s)H_W$, which is not trivial since $d\not=s$ by hypothesis. If $\alpha$ is an automorphism of $W$, then clearly $\alpha^*(K_W)=K_W$, i.e. $\alpha^*((d-s)H_W)=(d-s)H_W$. This implies that $\alpha^*(H_W)=H_W$ since ${\rm Pic}(W)$ is torsion free (see \cite[Theorem~3.1.17 and Example~3.1.18]{Lazarsfeld}).
Thus the result follows from 
Proposition \ref{prop: automorphism preserving ample divisors}.
\endproof

As we will see, the situation changes if one considers anticanonical hypersurfaces of a Fano 3-fold with $\rho(Y)=1$: the hypersurface $W$ can have automorphisms which do not preserve $H_W$, and thus are not induced by a projective transformation.

The next result gives a simple criterion ensuring that an automorphism of a smooth hypersurface of a Fano variety extends to the ambient space.

For more general results in the same spirit when the ambient space is either Fano or Calabi-Yau, see \cite{Quedo26}.
 
\begin{prop}\label{extension-of-aut}
Let $Y\subsetneq \mathbb P^N$ be a Fano variety embedded by a complete linear system $|H|$. Denote by $m$ the largest degree of the minimal homogeneous generators of the
ideal sheaf $\mathcal I_Y\subseteq\mathcal O_{\mathbb P^N}$ 
and let $W\subseteq Y$ be a smooth divisor. Assume that
\[
H^0(Y,tH-W)=0
 \text{ for every }1\le t\le m \text{ and } 
H^1(Y,H-W)=0.
\]
If an automorphism $\alpha\in\Aut(W)$ satisfies $\alpha^{*}H_W = H_W$, where $H_W:=H_{|W}$, then
$\alpha$ extends to an automorphism of $Y$.
\end{prop}

\begin{proof}
Consider the  exact sequence
\[
\xymatrix{
0\ar[r] & H^0(Y,H-W)\ar[r] & H^0(Y,H)\ar[r] & H^0(W,H_W)\ar[r] & H^1(Y,H-W).
}
\]

\noindent
Since $h^0(Y,H-W)=h^1(Y,H-W)=0$ by hypothesis, the restriction map
$H^0(Y,H)\to H^0(W,H_W)$ is an isomorphism.
Consequently the complete linear system $|H_W|$ on $W$ is the restriction of
$|H|$ on $Y$, and  
$
\mathbb P(H^0(W,H_W)^\vee)
\cong
\mathbb P(H^0(Y,H)^\vee)
\cong
\mathbb P^N.
$
Since $\alpha^{*}H_W = H_W$, the automorphism $\alpha$ acts on
$|H_W|$ and therefore induces a unique projective linear transformation
$
\tilde \alpha\in \Aut(\mathbb P^N)
$
whose restriction to $W$ is $\alpha$.

We now prove that $\tilde \alpha$ leaves $Y$ invariant.
Given an integer $d\ge 1$, consider the linear system of degree $d$ hypersurfaces
in $\mathbb P^N$ that contain $W$.  By the same cohomology sequence (with $H$
replaced by $d H$) we have injectivity of
$H^0(Y,d H)\to H^0(W,d H_W)$
whenever $H^0(Y,dH-W)=0$.
If $d$ equals any degree in the minimal set of generators of
$\mathcal I_Y$, then the condition holds by hypothesis.  Hence the space of degree $d$
hypersurfaces through $W$ coincides with the space of degree $d$
hypersurfaces through $Y$.  Since $\tilde \alpha$ preserves each of these
spaces for all such $d$, it follows that $\tilde \alpha(Y)=Y$.
Therefore the restriction $\tilde \alpha|_Y$ is an automorphism of $Y$ whose
further restriction to $W$ is $\alpha$, completing the proof.
\end{proof}

\begin{rem}\label{rem} {\rm If $Y$ has Picard number one with ${\rm Pic}(Y)=\mathbb Z H$, it is embedded  by $\ell H$ and the class of $W$ is $rH$, then the cohomological vanishing in the previous proposition holds whenever $r>m\ell$, by Kodaira vanishing and Serre's duality. 
Among Fano threefolds, the only example in this setting for which $W\in |-K_Y|$ and $r>m\ell$, is the smooth quadric threefold $Q\subset\mathbb P^4$ in its natural embedding, with $\ell=1$, $m=2$, and $r=3$.
}

\end{rem}
\endproof

\section{Involutions of anticanonical K3 surfaces induced by the ambient space}\label{Sec: examples}

In this section, we discuss three geometric settings in which involutions of anticanonical K3 sections arise as restrictions of birational involutions of the ambient weak Fano variety $X$. The first case deals with hyperelliptic weak Fano threefolds, and more generally with the case when $X$ admits a degree two map defined by a linear system. The other two cases deal with weak Fano varieties with a conic bundle structure and with a del Pezzo fibration.

\subsection{The hyperelliptic case}

We start by observing that anticanonical K3 surfaces of hyperelliptic weak Fano threefolds always have an involution induced by the ambient space.

\begin{prop}\label{hyp}
Let $X$ be a hyperelliptic weak Fano 3-fold and $S\in |-K_X|$ be a smooth K3 surface. 
Then the birational covering involution associated to $\varphi_{|-K_X|}$ restricts to an involution of $S$.
\end{prop}

\begin{proof} 
Since $X$ is hyperelliptic, the map $\varphi=\varphi_{|-K_X|}$ has degree two.
By Corollary \ref{deg} the restriction of $\varphi$ to $S$ 
 has degree two as well and it coincides with the map associated to the linear system of $(-K_X)_{|S}$.
 Thus the covering involution of  $\varphi_{|S}$ is an involution of $S$ which is the restriction of the birational involution associated to $\varphi$.
\end{proof}

Considering hyperelliptic Fano threefolds of Picard number one (see \S\ref{sec: preliminaries on Fano and anticanonical K3s}), one obtains the following families of examples.

\begin{example}\label{ex: anticanonical of Fano 2:1 P3}{\rm 
Let $Y$ be a Picard number one Fano 3-fold with $(-K_Y^3,s)=(2,1)$. Then $\varphi_{|-K_Y|}:Y\ra \mathbb{P}^3$ is a double cover of $\mathbb{P}^3$ branched along a divisor of degree $6$. 

The restriction of the anticanonical map to a K3 surface $S\in |-K_Y|$ defines a double cover $S\to \mathbb P^2$, associated to the linear system $|(-K_Y)_{|S}|=|H_S|$. 
Thus, a very general anticanonical section of $Y$ is a K3 surface such that $\Pic(S)=\Z H_S$, with $H_S^2=2$.
}\end{example}

\begin{example}\label{ex: anticanoncial Fano (4,1)}{\rm Let $Y$ be a Picard number one Fano 3-fold with $(-K_Y^3,s)=(4,1)$. Generically, the anticanonical map embeds $Y$ as a quartic hypersurface in $\mathbb{P}^4$, its automorphism group is trivial by \cite[Theorem 2, Theorem 5]{Matsumura} and an anticanonical section $S$ of $Y$ is embedded as a quartic surface in $\mathbb{P}^3$ (generically, $S$ has a trivial automorphism group). However, there is a subfamily of Fano 3-folds with Picard number one and $(-K_Y^3,s)=(4,1)$ whose anticanonical map is the double cover of a quadric in $\mathbb{P}^4$, branched along a surface of degree $8$. 
The general member $Y$ of such a family is naturally endowed with a cover involution $\iota_Y$. An anticanonical K3 surface in $Y$ still has a polarization of degree 4 (which is indeed the one induced by $H_Y$), but the associated linear system exhibits $S$ as a double cover of a smooth quadric $Q$ in $\mathbb{P}^3$. Since a smooth quadric in $\mathbb{P}^3$ is an embedded copy of $\mathbb{P}^1\times\mathbb{P}^1$, the K3 surface $S$ is a double cover of $\mathbb{P}^1\times \mathbb{P}^1$ branched along a curve of bidegree $(4,4)$. The cover involution $\iota_S$ is the restriction of $\iota_Y$. Observe that in this case the anticanonical K3 surfaces have necessarily $\rho(S)\geq 2$, since $\Pic(S)$ contains the pull-back of $\Pic(Q)\cong \mathbb Z^2$. More precisely, the pull-backs of the classes of the fibers of the two projections $\mathbb{P}^1\times \mathbb{P}^1\ra\mathbb{P}^1$, generate a sublattice of $\Pic(S)$ isometric to $U(2)$.
}\end{example}

\begin{example}\label{ex: anticanonical of Fano (8,2)}
{\rm Let $Y$ be a Picard number one Fano 3-fold with $(-K_Y^3,s)=(8,2)$. Then $Y$ has a model as a hypersurface of degree 6 in the weighted projective space $\mathbb{P}(1,1,1,2,3)$. Denote $x_0,x_1,x_2,y,z$ the variables of $\mathbb{P}(1,1,1,2,3)$ (ordered w.r.t. the weights), up to a change of coordinates, $Y$ can be written as \begin{equation}\label{eq: Fano (8,2)}z^2= y^3+y^2f_2(x_0,x_1,x_2)+yf_4(x_0,x_1,x_2)+f_6(x_0,x_1,x_2),\end{equation} 
where $f_i$ is homogeneous of degree $i$.
Observe that $-K_Y=2H_Y$ defines a double cover 
onto a cone over the Veronese surface in $\mathbb P^5$. The covering involution is the involution $\iota_Y$ which changes the sign of the variable $z$. 
The linear system $|H_Y|$ defines a rational map $\varphi_{|H_Y|}:Y\dashrightarrow\mathbb{P}^2$ which is induced by the projection of $\mathbb{P}(1,1,1,2,3)$ to $\mathbb{P}^2_{(x_0:x_1:x_2)}$. Observe that the linear system has a base point in $(0,0,0,1,1)$, but where the map is well defined, it is a fibration on $Y$ whose generic fiber is a genus one curve. 
The involution $\iota_Y$ restricts to the elliptic involution on each fiber.

Since $-K_Y=2H_Y$, the anticanonical sections are the zero loci of polynomials of degree two, of the form $\alpha y=q_2(x_0,x_1,x_2)$, with $\alpha\in \mathbb C$. If $\alpha\neq 0$,  substituting $ y=q_2(x_0:x_1:x_2)/\alpha$ into \eqref{eq: Fano (8,2)} yields an equation of $S$ as double cover of $\mathbb{P}^2_{(x_0:x_1:x_2)}$ branched along a curve of degree 6: the cover involution $\iota_S$ is the restriction of $\iota_Y$ and for a generic choice of $\alpha$ and $q_2$, the surface $S$ is smooth.  On the other hand, if $\alpha=0$,   the equation of the anticanonical section $S$ is 
$$
\left\{\begin{array}{l}z^2= y^3+y^2f_2(x_0,x_1,x_2)+yf_4(x_0,x_1,x_2)+f_6(x_0,x_1,x_2)\\q_2(x_0,x_1,x_2)=0.\end{array}\right.
$$
In this case the surface $S$ is naturally endowed with a map to the conic $q_2(x_0,x_1,x_2)=0$ in $\mathbb{P}^2_{(x_0:x_1:x_2)}$: the fiber over a point $p=(p_0,p_1,p_2)$ is an elliptic curve whose Weierstrass equation is $z^2= y^3+y^2f_2(p_0,p_1,p_2)+yf_4(p_0,p_1,p_2)+f_6(p_0,p_1,p_2)$. Observe that this case is slightly different with respect to the ones considered until now, since the anticanonical section $S$ is now singular (at the point $(0,0,0,1,1)$). Indeed, the anticanonical section $S$ is the Weierstrass model of an elliptic fibration on a (smooth) K3 surface $\widetilde{S}$. The surface $\widetilde{S}$ is obtained by blowing up the point at infinity of the Weierstrass model, and this introduces the zero section. Therefore $\widetilde{S}$ admits a genus one fibration with a section. Since the Picard group of $\widetilde{S}$ contains the class of the fiber and of the zero section, we have $\rho(\widetilde{S})\geq 2$ and a copy of the lattice $U$ is contained in $\Pic(\widetilde S)$. The involution $\iota_Y$ restricts to the elliptic involution of each fiber of the fibration on $\widetilde{S}$ and to an automorphism of the singular surface $S$. 
}\end{example}

In the following example $Y$ is not hyperelliptic but still carries an involution associated to the map defined by the fundamental class $H_Y$. This is the only example of this type among smooth Fano threefolds.

\begin{example}\label{hyperelliptic and Pic(S)=U(2)}{\rm Let $Y$ be a Picard number one Fano 3-fold with $(-K_Y^3,s)=(16,2)$. Then $Y$ has a model as a hypersurface of degree $4$ in a weighted projective space $\mathbb{P}(1,1,1,1,2)$, so that it has an equation of the form $t^2=f_4(x_0,x_1,x_2,x_3)$, where $t$ is the variable of weight $2$. Observe that  $\varphi_{|H_Y|}:Y\to \mathbb P^3$ is a double cover and the associated involution $\iota_Y$ is the map changing the sign of $t$.
Similarly to what happens in Example \ref{ex: anticanonical of Fano (8,2)}, there are two different types of anticanonical sections $S$: $\alpha t=q_2(x_0,x_1,x_2,x_3)$ with either $\alpha\neq 0$ or with $\alpha=0$. In the first case $S$ has a model as a quartic hypersurface in $\mathbb{P}^3$, in the second case $S$ is a degree two cover of $\mathbb{P}^1\times \mathbb{P}^1$ with associated involution $\iota_S$ (this implies $\Pic(S)$ contains a sublattice isometric to $U(2)$). 
In the first case the involution $\iota_Y$ 
does not preserve $S$, while in the second case 
it restricts to the involution $\iota_S$.}\end{example}

In \cite{JPRI} and \cite{JPRII} the authors consider strictly weak Fano threefolds  $X$ such that $\rho(X)=2$. They show that $X$ is hyperelliptic only if  $(-K_X)^3=2,4,6$ or $8$ and the case $(-K_X)^3=6$ appears only if the anti-pluricanonical map (i.e. the morphism defined by a base-point free positive multiple of $-K_X$) is a small contraction. The cases $(-K_X)^3=2,4,8$ correspond to double covers of $\mathbb{P}^3$, of a quadric in $\mathbb{P}^4$ and of a cone in $\mathbb{P}^6$ over the Veronese surface in $\mathbb{P}^5$ respectively. They already appear for Fano 3-folds with Picard number one and we discussed these cases in Examples \ref{ex: anticanonical of Fano 2:1 P3}, \ref{ex: anticanoncial Fano (4,1)} and \ref{ex: anticanonical of Fano (8,2)} respectively. The remaining one is considered in the following example.

\begin{example}\label{example: hyperelliptic and Pic(S)=(2)+(-2)}{\rm Let $X$ be a hyperelliptic weak Fano threefold with $\rho(X)=2$ and $(-K_X)^3=6$; in this case an anticanonical section $S$ of $X$ is a K3 surface admitting a polarization of degree 6 (the restriction of $-K_X$) which is hyperelliptic, therefore there exist two classes in $\Pic(S)$, say $H$ and $E$, such that $H^2=6$, $E^2=0$ and $H\cdot E=2$. These two classes span a lattice isometric to $\langle 2\rangle\oplus \langle -2\rangle$ (with basis $\{H-E, H-2E\}$). The K3 surface $S$ is a double cover of a Hirzebruch surface $\mathbb F_1$ embedded as a rational normal scroll of degree $3$ in $\mathbb{P}^4$, see \cite[Proposition 5.7]{SaintDonat}.}
\end{example}

Finally,  there exist smooth Fano threefolds carrying natural involutions whose associated double cover is not defined by a complete linear system.

\begin{example}\label{example: GM}{\rm 
Let $Y$ be a special Gushel-Mukai threefold,  which is a double cover of a del Pezzo threefold $V_5\subseteq \mathbb P^6$ ramified along an anticanonical divisor \cite{fanography}. 
In this case $(-K_Y^3,s)=(10,1)$ and $Y$ is not hyperelliptic.  
The double cover to $V_5$ is defined by a codimension one linear subsystem of $|-K_Y|=|H_Y|$. Let $\iota_Y$ be the associated involution.
A general anticanonical section of $Y$ is not preserved by $\iota_Y$.
On the other hand, if $S$ is the preimage of a general hyperplane section of $V_5$, then $S$ is preserved by $\iota_Y$ and is a K3 surface with a degree $10$ polarization and an involution whose associated double cover maps onto a del Pezzo surface of degree $5$.  
}
\end{example}

 \subsection{Conic bundles}

In this section we show that the smooth anticanonical sections of weak Fano threefolds $X$ with a conic bundle structure and Picard number two carry natural involutions induced by birational involutions of the ambient space. In what follows, by {\em conic bundle} we mean a projective flat morphism $\pi:X\to Y$ 
of smooth irreducible varieties whose generic fiber is a smooth rational curve. 

We recall the following standard result; see \cite{Pro18}.

\begin{prop}\label{conicbundle}
Let $X$ be a smooth projective threefold and let
$\pi:X \to \PP^2$
be a conic bundle such that $-K_X$ is $\pi$-ample.
Then 
$\mathcal E=\pi_*\mathcal O_X(-K_X)$
  is a locally free sheaf of rank $3$ on $\PP^2$ and the natural evaluation morphism induces a
closed immersion over $\PP^2$
\[
\Phi:X \hookrightarrow \PP_{\PP^2}(\mathcal E)
\]
such that for every $y\in \PP^2$ the restriction $\Phi|_{X_y}$ identifies the scheme-theoretic fiber $X_y:=\pi^{-1}(y)$ with a  plane conic in $\PP(\mathcal E\otimes k(y))\cong \PP^2$, possibly reducible or non-reduced.
\end{prop}

\begin{proof} Since $\pi$ is flat and its generic fiber has dimension one, it is a morphism of relative dimension one. Since $X$ is smooth, $\pi$ is projective and $-K_X$ is $\pi$-ample, $\pi$ is a conic bundle in the sense of \cite[Definition~3.1]{Pro18}. The statement follows directly from
\cite[Theorem~3.2(i), (iii)]{Pro18}.

\end{proof}

\begin{prop}\label{conic}
Let $X$ be a smooth weak Fano threefold with $\rho(X)=2$ and $S\in |-K_X|$
be a K3 surface.
If $\pi:X\to \mathbb P^2$ is a conic bundle, then $\pi_{|S}:S\to \mathbb P^2$ is a generically finite morphism of degree two whose covering involution is the restriction of a birational involution of $X$.

\end{prop}

\begin{proof} 
Since $\rho(X)=2$, we have
$\rho(X/\PP^2)=\rho(X)-\rho(\PP^2)=1.$
Let $F$ be a general fiber of $\pi$, by assumption $F\simeq \PP^1$.
Because $\pi$ is smooth along $F$ and $X$ is smooth, the relative canonical formula gives $K_X|_F\sim K_F$, so
$(-K_X)\cdot F = \deg(-K_F)=2>0$.
Every nonzero $\pi$-contracted curve class in $\NE(X/\PP^2)$ is a positive multiple of $[F]$
(because $N_1(X/\PP^2)_\mathbb R$ has dimension $1$). Hence $(-K_X)\cdot C>0$ for every curve $C$ contracted by $\pi$.
By the relative Kleiman criterion, $-K_X$ is $\pi$-ample. 

By Proposition \ref{conicbundle}, the sheaf $\mathcal E=\pi_*\mathcal O_X(-K_X)$ is locally free of rank three and there is an embedding $\Phi$ of $X$ in the $\mathbb P^2$-bundle $\Pi:\mathbb P(\mathcal E)\to \mathbb P^2$ such that the image of a fiber of $\pi$ over $p\in \mathbb P^2$ is a conic in the plane $\Pi^{-1}(p)$.
\[
\xymatrix{
S\,\ar@{^{(}->}[r]\ar[d]^\varphi &X\ar[r]^{\Phi} \ar[d]^\pi &  \mathbb P(\mathcal E)\ar[d]^{\Pi} \\
\PP^2\ar@{=}[r]& \PP^2\ar@{=}[r]&\PP^2
}
\]
Consider an open dense subset $U$ of $\mathbb P^2$ over which the $\PP^2$-bundle $\Pi$ trivializes: 
$\mathbb P(\mathcal E)_{|U}\cong U\times \PP^2$. 
In this open set, choosing coordinates $x,y,z$ for $\PP^2$, we have that $\Phi(X)$ can be defined as the zero set of a degree two polynomial $\Gamma\in \CC(U)[x,y,z]$ 
and $\Phi(S)$ is the zero set 
of a linear polynomial $L\in\CC(U)[x,y,z]$ in $\Phi(X)$.
Let $s$ be a section of $\Pi_{|U}$ whose image belongs to the zero set of $L$ and does not intersect $\Phi(X)$. By Lemma \ref{cb} 
there exists a birational map of $\Phi(X)$
which is induced by the projection from the point $s(p)$ in each plane $\Pi^{-1}(p)$, $p\in U$.
Its restriction to $\Phi(S)$ is the covering involution of $\pi_{|S}$.
\end{proof}
The following result is contained in \cite[Lemma 4.4]{BLCubics}.

\begin{lem}\label{cb}
Let  $\Pi: P \to B$ be a $\PP^2$-bundle
over an irreducible algebraic variety $B$ and let $\pi: Q\to B$ be a fibration in conics given by the restriction of $\Pi$.
Given a rational section $s:B\to P$ (i.e. a rational map, birational to its image, such that $\Pi\circ s={\rm id}_B$) whose image is not contained in $Q$, there exists a birational involution $\iota \in {\rm Bir}(Q)$ preserving $\pi$ whose restriction to a general fibre $\pi^{-1}(b)$ is the involution induced by the projection from the point $s(b)$.
\end{lem}

\begin{proof}
Consider an open dense subset of $B$ over which the $\PP^2$-bundle $\Pi$ trivializes: 
$P\cong B\times \PP^2$. In this open set, choosing coordinates $x,y,z$ for $\PP^2$, we have that 
$Q$ can be defined as the zero set of $F\in \CC(B)[x,y,z]$ and $s=(\alpha,\beta,\gamma)$ with 
$\alpha,\beta,\gamma\in \CC(B)$. 
Let $f=F\circ s$ and $R=xf_x+yf_y+zf_z$, where $f_x,f_y,f_z$ are the evaluations of $F_x, F_y, F_z$ at $s$ respectively.
Then an easy computation shows that
\[
\iota(x,y,z)=(\alpha R-xf, \beta R-yf, \gamma R-zf)
\]
defines the required birational involution of $Q$.
\end{proof}

The following is a variant of \cite[Lemma 4.5]{BLCubics}. It shows that there are infinitely many birational involutions (non conjugated up to automorphisms) of a conic bundle, associated to the projections from different sections, which induce the same involution on a fixed K3 surface. We adopt the same notation and hypotheses of Proposition \ref{conic}.

\begin{prop}\label{prop:many bir related with conic bunldes}
There exist birational involutions of $X$ extending the covering involution of $\pi_{|S}$, each contracting a surface birational to $C\times \PP^1$, where $C$ can be chosen to have
arbitrarily large genus.
\end{prop}

\begin{proof}
We will denote by $\mathcal L\to U$ the $\PP^1$-bundle over an open subset $U$ of $\PP^2$ defined as the zero set of the line $L$.
Let $C$ be a curve of $S$ which is not invariant under the involution $\iota_S$ of $S$ and let $\Gamma=\pi(C)$. Then $\pi_{|C}$ is a birational morphism. Let $s_0:\Gamma \to C$ be its rational inverse. Observe that $s_0(\Gamma)$ is contained in $\mathcal L$. 
The section $s_0$ can be extended to a rational section $s:\PP^2\to \mathcal L$:
after trivializing $\mathcal L$ near the generic point of $\Gamma$, the section is given by a rational function on $\Gamma$, and one lifts numerator and denominator to rational functions on $\mathbb P^2$.
The birational involution $\iota$ associated to this section restricts to $\iota_S$.
Moreover, the same argument in \cite[Lemma 4.4]{BLCubics} shows that $\iota$ contracts a surface birational to $C\times \PP^1$. 
Now observe that the curve $C$ can be chosen of arbitrarily large genus on $S$.
Indeed, setting $H=(\pi|_S)^*\mathcal O_{\mathbb P^2}(1)$, for every $m\geq 3$ a general section with nonzero components in both eigenspaces
\[
H^0(S,mH)=H^0(\mathbb P^2,\mathcal O_{\mathbb P^2}(m))\oplus H^0(\mathbb P^2,\mathcal O_{\mathbb P^2}(m-3))
\]
defines a smooth curve $C_m\in|mH|$, with $g(C_m)=m^2+1$ which is not $\iota_S$-invariant.
\end{proof}

Among the $36$ deformation families of smooth Fano threefolds of Picard
number two, exactly $16$ admit at least one conic bundle structure;
see \cite[Table~2]{MM81,MM03}.

\begin{example}{\rm
If $Y$ is a smooth Fano threefold which is a $\mathbb P^1$-bundle over $\mathbb P^2$, then the projection induces a generically finite morphism of degree two from 
an anticanonical K3 surface $S$ of $Y$ to $\mathbb P^2$. Thus $S$ has an involution which is the restriction of a birational involution of $Y$ by Proposition \ref{conic}.
Examples of such Fano threefolds are 
$\mathbb{P}^1\times \mathbb{P}^2$, $\mathbb P(\mathcal O_{\mathbb P^2}\oplus \mathcal O_{\mathbb P^2}(1))$,  $\mathbb P(\mathcal O_{\mathbb P^2}\oplus \mathcal O_{\mathbb P^2}(2))$, $\mathbb P(T_{\mathbb P^2})$ and the blow-up of a smooth quadric in $\mathbb P^4$ along a line. 
For each of these threefolds, the Picard lattice of a very
general anticanonical K3 surface is given in
\cite[Theorem 4.1]{Mase2014}.
The Fano threefold $Y=\mathbb P(T_{\mathbb P^2})$ is also isomorphic to a hypersurface of degree $(1,1)$ in $\mathbb P^2\times \mathbb P^2$. In this case an anticanonical K3 surface $S$  is the intersection of $Y$ with a hypersurface $Y'$ of type $(2,2)$. Observe that $Y'$ is a Fano threefold as well, known as Verra threefold.
In this case $Y$ has two different conic bundle structures, given by the projections to $\mathbb P^2$, which induce two 
double covers $S\to \mathbb P^2$. The two cover involutions $\iota^{(1)}$ and $\iota^{(2)}$ are induced by birational involutions of $Y$.
}
\end{example}

\begin{example}{\rm 
Another example of a smooth Fano threefold of Picard number two with two different conic bundle structures is a hypersurface $Y$ of bidegree $(2,1)$ in $\mathbb{P}^2\times \mathbb{P}^2$. 
The anticanonical sections of $Y$ are now complete intersections of type $(2,1),(1,2)$ in $\mathbb{P}^2\times \mathbb{P}^2$. 
Their generic Picard lattice is given in \cite[Theorem 4.1]{Mase2014}.
These K3 surfaces, as before, admit two involutions, induced by the projection to each of the two copies of $\mathbb{P}^2$, which are induced by birational involutions of $Y$. 
}\end{example}

\subsection{Del Pezzo fibrations}
We now study the involutions induced on anticanonical K3 surfaces
by del Pezzo fibrations of degree one or two.

\begin{prop}\label{prop: Fano del Pezzo fibration}
Let $X$ be a weak Fano 3-fold admitting a fibration $\varphi:X\ra \mathbb{P}^1$  whose smooth fibers are del Pezzo surfaces of degree $d\in \{1,2\}$. 
If $S\in |-K_X|$ is a K3 surface, then the restriction $\varphi_{|S}\colon S\to\PP^1$ is a genus-one fibration, and $S$ has an involution preserving this fibration, which is induced by a birational involution of $X$. 
Moreover, $\Pic(S)$ contains a sublattice  
\[
L\cong 
\left\{
\begin{array}{ll}
U & \text{ if } d=1\\
U(2) & \text{ if } d=2 \text{ and } (-K_X)^3\equiv 0\,(\rm mod\, 4)\\
\langle 2\rangle \oplus \langle -2\rangle & \text { if } d=2 \text{ and } (-K_X)^3\equiv 2\ (\rm mod\, 4)
\end{array}
\right. 
\]
which is primitively embedded in $\Pic(S)$ if either $X$ 
is Fano or the anticanonical morphism of $X$
does not contract divisors to points. 
\end{prop}
\proof Since smooth fibers $F$ of $\varphi$ are del Pezzo surfaces of degree $1$ or $2$, then they are endowed with an involution $\iota_F$ which preserves each curve in $|-K_F|$, namely the Bertini or the Geiser involution respectively (see e.g. \cite[8.7.2, 8.8.2]{Do2}). These involutions defined on the smooth fibers glue to define a birational involution of $X$, since the generic fiber can be described as a del Pezzo surface defined over $k(\mathbb{P}^1)$. By adjunction $-K_F=(-K_X)_{|F}$, thus a K3 surface $S\in |-K_X|$ intersects the del Pezzo surface $F$ along an element of its anticanonical linear system, which is a genus $1$ curve. 
Hence $\varphi_{|S}$ is a genus-one fibration.
Moreover, since the involution $\iota_F$ preserves each anticanonical curve of $F$, then it restricts to an involution of $S$ preserving each fiber of $\varphi_{|S}$.

Observe that $d=(-K_F)^2=K_X^2F=S^2F$.
Let $L$ be the sublattice of $\Pic(S)$ generated by the classes of the following divisors of $S$: $E:=F_{|S}=S\cdot F$ and $C:={-K_X}_{|S}$. We have that $E^2=0$ (since it is a genus one curve), $E\cdot C=d$, since $E\cdot C=F_{|S}(-K_X)_{|S}=S^2\cdot F$ and $C^2=(-K_X)^3=:k$. If $d=1$, then the intersection form of $L$ is $\left[\begin{array}{cc}0&1\\1&k\end{array}\right]$, which is equivalent to the intersection form of $U$, by considering the basis associated to the divisors $\{E,C-\frac{k}{2}E\}$. Similarly, if $d=2$, the intersection form of $L$ is $\left[\begin{array}{cc}0&2\\2&k\end{array}\right]$, which is equivalent to the intersection form of either $U(2)$ or $\langle 2\rangle\oplus \langle -2\rangle$ according to the fact that $k\equiv 0\,(\rm mod\, 4)$ or $k\equiv 2\, (\rm mod\, 4)$ respectively. 
Observe that $U$ has no even overlattice, thus $L$ has a primitive embedding in $\Pic(S)$ if $d=1$.
If $L\cong \langle 2\rangle\oplus \langle-2\rangle$ and is not primitively embedded in  $\Pic(S)$, then  $\Pic(S)$ should contain the unique isotropic vector in its discriminant group $A_L$, which is given by the class 
of $E/2$. This is impossible, since $E$ is a smooth fiber of the genus-one fibration $\varphi_{|S}$.
Similarly, if $L\cong U(2)$ and is not primitive in  $\Pic(S)$, then $\Pic(S)$ should contain one of the two isotropic vectors in $A_L$, which are the classes of $E/2$ and $(C-mE)/2$, where $m=\frac{k}{4}$. The first case can be excluded as before. In the second case, observe that $(C-mE)=(-K_X-mF)_{|S}$ and $(-K_X-mF)_{|F}=(-K_X)_F=-K_F$ is not divisible by two in $\Pic(F)$, thus we conclude by Proposition \ref{prop: Pic(y)->Pic(S) injective}.
Thus in any case $L$ is a primitive sublattice of $\Pic(S)$.
\endproof

We now give examples of Fano threefolds with the three types of behaviors described in Proposition \ref{prop: Fano del Pezzo fibration}. 
Observe that the Picard number of these threefolds is necessarily greater than one, since the class of a fiber of $\varphi$ cannot be a multiple of an ample class.

\begin{example}{\rm 
Let $Y$ be a Fano $3$-fold  as in Example \ref{ex: anticanonical of Fano (8,2)}, i.e. a hypersurface of degree $6$ in $\mathbb P(1,1,1,2,3)$. We recall that $Y$ is hyperelliptic, $-K_Y=2H_Y$ and $|H_Y|$ defines a rational map to $\PP^2$. Let $X$ be the blow-up of $Y$ along a curve $C$ obtained intersecting two general divisors in $|H_Y|$. This defines a fibration $\varphi:X\to \PP^1$ whose general fiber is a del Pezzo surface of degree one.
Observe that a K3 surface in $|-K_X|$ is the proper transform of an anticanonical section of $Y$ containing the curve $C$ and its Picard lattice contains a sublattice isometric to $U$, as already observed in Example \ref{ex: anticanonical of Fano (8,2)}. Observe that $(-K_X)^3=4$ (see Proposition \ref{prop:Intersectionanticanonical} and observe that $g(C)=1$ and $2K_Y\cdot C=-4H_Y^3=-4$). The birational involution of $X$ induced by the Bertini involution on the smooth fibers of $\varphi$ is induced by the involution of $Y$ associated to the degree two morphism defined by $|-K_Y|$.
}
\end{example}

\begin{example}{\rm 
Let $Y$ be a Fano $3$-fold  as in Example \ref{hyperelliptic and Pic(S)=U(2)}, i.e. a double cover of $\PP^3$ branched along a smooth quartic surface, $-K_Y=2H_Y$ and $|H_Y|$ defines the double cover to $\PP^3$. 
Let $X$ be the blow-up of $Y$ along a curve $C$ obtained by intersecting two general divisors in $|H_Y|$. This defines a fibration $\varphi:X\to \PP^1$ whose general fiber is a del Pezzo surface of degree two. A general K3 surface $S\in |-K_X|$ is the strict transform of an
anticanonical section of $Y$ containing $C$. As observed in Example \ref{hyperelliptic and Pic(S)=U(2)}, such a section is a double cover of a smooth quadric in $\PP^3$, and thus its Picard lattice contains a sublattice isometric to $U(2)$. 
In fact $(-K_X)^3=8\equiv 0\,(\rm mod\, 4)$ (see Proposition \ref{prop:Intersectionanticanonical} and observe that $g(C)=1$ and $2K_Y\cdot C=-4H_Y^3=-8$). 
The involution of $Y$ associated to the degree two cover $Y\to \PP^3$ lifts to an involution $\iota_X$ which induces the Geiser involution on the smooth fibers of $\varphi$.
Moreover, it can be proved that $X$ is hyperelliptic, 
and $\iota_X$ is also the covering involution associated to the anticanonical morphism.
}
\end{example}

\begin{example}{\rm 

Consider a Fano $3$-fold $Y$ which is a double cover of $\mathbb{P}^1\times \mathbb{P}^2$ branched along a divisor of bidegree $(2,4)$. 
The threefold $Y$ is hyperelliptic and the morphism associated to $|-K_Y|$ is the composition of the double cover $\pi:Y\to \mathbb{P}^1\times \mathbb{P}^2$ with the Segre embedding in $\PP^5$.   
Denote by $\iota_Y$ the cover involution. The projection of $\mathbb{P}^1\times \mathbb{P}^2$ to $\mathbb{P}^1$ induces a fibration on $Y$, whose smooth fibers are double covers of $\mathbb{P}^2$ branched along a quartic curve, i.e. they are del Pezzo surfaces of degree $2$. In particular, each fiber is endowed with an involution which is the restriction of $\iota_Y$. Let $\ell_i$ be the generator of $\Pic(\mathbb{P}^i)$, $h_i=pr_i^*(\ell_i)$ where $pr_i:\mathbb{P}^1\times \mathbb{P}^2\ra \mathbb{P}^i$ is the projection, and $H_i=\pi^*(h_i)$, where $\pi:Y\ra\mathbb{P}^1\times \mathbb{P}^2$ is the double cover. Then $\Pic(Y)$ contains the subgroup $\langle H_1,H_2\rangle$ and the unique nontrivial intersection number among these divisors is $H_2^2H_1=2$. Observe that $-K_Y=H_1+H_2$ and each anticanonical section $S$ admits an involution induced by $\iota_Y$. The Picard group of $S$ contains ${H_i}_{|S}$ and their intersection properties are the following ${H_1}_{|S}^2=H_1^2(H_1+H_2)=0$, ${H_1}_{|S}{H_2}_{|S}=H_1H_2(H_1+H_2)=2$ and ${H_2}_{|S}^2=H_2^2(H_1+H_2)=2$. This implies that the Picard group of $S$ contains the sublattice $\langle 2\rangle\oplus \langle -2\rangle$ (with basis $\{H_2, H_2-H_1\}$).  In fact $(-K_Y)^3=6\equiv 2\,(\rm mod\, 4)$.

One can also consider the other projection, i.e.  $\mathbb{P}^1\times \mathbb{P}^2\ra \mathbb{P}^2$. This induces a fibration on $Y$, whose smooth fibers are double covers of $\mathbb{P}^1$ branched in two points. Therefore, this projection endows $Y$ with a conic bundle structure. 

Thus, the threefold $Y$ has all the special structures considered in this section: it is hyperelliptic, it has a conic bundle structure and carries a degree two del Pezzo fibration. 
These three structures define, by means of Propositions \ref{hyp}, 
\ref{conic} and \ref{prop: Fano del Pezzo fibration}, the same involution $\iota_Y$, which induces an involution of any K3 surface $S\in |-K_Y|$.
}
\end{example}

\section{Blow-ups of curves on Fano 3-folds and Sarkisov links}\label{sec: blowing up a curve}
Let $Y$ be a Fano 3-fold of Picard number one and let $C$ be a curve in $Y$. In this section we deal with the blow-up $X$ of $Y$ along $C$. Observe that if the curve $C$ is contained in a K3 surface $S\in |-K_Y|$, then the strict transform $\tilde S\subset X$ of $S$  is isomorphic to $S$ and it is contained in the anticanonical linear system of $X$. 

In section \ref{subset: weak Fano blow up}, after recalling some general results, we discuss cases in which there exist birational transformations of $X$ which restrict to involutions of $\widetilde{S}\simeq S$, by considering hyperelliptic 3-folds, see Proposition \ref{prop: blow up hyperelliptic}.

In subsection \ref{sec: Sarkisov link} we introduce the volume-preserving Sarkisov links, in order to prove, or to exclude, that the automorphisms of $S$ are induced by birational transformations of $Y$. We follow the ideas developed in \cite{APZ} for the study of the classical Gizatullin problem on $\mathbb P^3$: if a birational transformation on $Y$ induces an automorphism on $S$ then this birational transformation factorizes in volume-preserving Sarkisov links.
A Sarkisov link on Fano 3-folds starts with the blow-up of a curve $C\subset S\subset Y$.  
In subsection \ref{subsec: Slinks and curves} we show that the curve $C$  satisfies strong numerical and geometric constraints: denoting by $(g,d)$ its arithmetic genus and its degree, we prove that if the blow-up of $C$ starts a Sarkisov link then the pairs $(g,d)$ are contained in a finite list (see Proposition \ref{prop: rank 2 which gives weak Fano}).

\subsection{Weak Fano blow-ups of curves}\label{subset: weak Fano blow up}
 The blow-up of a smooth curve $C\subset S\subset Y$ is naturally associated to the following diagram.
\[
\begin{tikzcd}[column sep=large, row sep=large]
E\cap \widetilde S \arrow[r, hook]  \arrow[d, "\simeq"']
&
\widetilde S  \arrow[r, hook]  \arrow[d, "\simeq"']
&
X \arrow[d, "p"] =\operatorname{Bl}_C(Y)  
\\
C \arrow[r, hook]
&
S\arrow[r, hook]
&
Y 
\end{tikzcd}
\]
Let $C\subset Y$ be a smooth irreducible curve. We say that $C$ is of type $(g,d)$ if it has genus $g$ and it has degree $d$ with respect to the generator $H_Y$ of $\Pic(Y)$.
This implies that $C\subset S\subset Y$ has degree $d$ also with respect to the class $H_S:=(H_Y)_{|S}\in \Pic(S)$.

\begin{prop}[{\cite[Lemma 4]{BLCubics}}] \label{prop:Intersectionanticanonical}
    Let $C\subset Y$ be a smooth curve of type $(g,d)$ on a Fano threefold $Y$ of index $s$ with $-K_Y=sH_Y$. Denote by $X$ the blow-up of $Y$ along $C$ and by $E$ the exceptional divisor. Then 
    \begin{enumerate}[label=(\roman*)]
        \item $-K_X$ is primitive in $\Pic(X)$,
        \item $K_X^2\cdot E=-K_Y\cdot C+2-2g=sd+2-2g$,
        \item $(-K_X)^3=(-K_Y)^3+2K_Y\cdot C-2+2g=s^3H_Y^3-2sd-2+2g$.
    \end{enumerate}
 
\end{prop}

We now consider the case when $C$ is contained in a K3 surface $S$ in the anticanonical linear system of $Y$. We will identify $C$ with its class in $\Pic(S)$.

\begin{prop}\label{weakFanocondition}
     Let $Y$ be a Fano threefold of index $s$ with $-K_Y=s H_Y$, $S\in|-K_Y|$ be a K3 surface and $H_S=(H_Y)_{|S}$. Let $C\subset S$ be a smooth curve of type $(g,d)$ and denote by $X$ the blow-up of $Y$ along $C$. Then the following hold:
     \begin{enumerate}[label=(\roman*)]
      \item \label{propitem:basepointfree} $|-K_X|$ is base point free  if and only if  $|sH_S-C|$ is base point free.
         \item \label{propitem:nefnesscriterion} $-K_X$ is nef if and only if $sH_S-C\in \Pic(S)$ is nef. 
         \item if $-K_X$ is big, then $sH_S-C\in \Pic(S)$ is big.
\item\label{propitem:weakFanoconditiongeneral}$X$ is weak Fano if and only if $sH_S-C\in \Pic(S)$ is nef and big.
     \end{enumerate}
\end{prop}

\begin{proof} Observe that the blow-up $p\colon X\map Y$ defines an isomorphism between the strict transform $\tilde{S}$  of $S$ and $S$. In particular $p_*$ defines an isometry  $\Pic(\tilde S)\to \Pic(S)$. Denote by $H_X$ the pullback of $H_Y$ and by $E$ the exceptional divisor of $p$. Then $-K_X=sH_X-E$ and $\tilde S\in |-K_X|$. Moreover
\begin{equation}\label{eq:anticanonicalXandS}p_*(-K_X)|_{\Tilde{S}}=p_*(sH_X-E)|_{\Tilde{S}}=sH_S-C.
\end{equation}
Thus the statement follows from Proposition \ref{anticanonical-ls}.
\end{proof}

We now translate the conditions on the class $(-K_X)_{|\tilde S}$ in the previous proposition into lattice-theoretic terms. In particular, we show that there exists a finite list of possible types $(g,d)$ for smooth irreducible curves $C$ in $Y$ such that $X=\operatorname{Bl}_C(Y)$ is a weak Fano 3-fold. 
We keep the same notation and hypotheses as in Proposition \ref{weakFanocondition}. We recall that $H_Y^3=h$ and $H_S^2=sh$.

\begin{lemma}\label{lemma: condition on (pa,d) to have weak Fano-finite list}  
If $X$ is weak Fano, then the following conditions are satisfied 
\begin{enumerate}[label=(\roman*)]
\item $C\cdot H_S=d>0$;
\item $C^2=2g-2\geq -2$;
\item $(sH_S-C)^2=s^3h+2g-2-2sd> 0$, i.e. $g> \frac{2+2sd-s^3h}{2}$;
\item $(sH_S-C)\cdot \Gamma\geq 0$ for every smooth rational curve $\Gamma$ in $S$;
\item $(sH_S-C)\cdot H_S=s^2h-d> 0$, i.e. $d< s^2h$;
\item $(sH_S-C)\cdot C=sd-2g+2\geq 0$;
\item 
$2(g-1)sh-d^2\leq 0$, i.e. $g\leq \frac{d^2}{2sh}+1$.
\end{enumerate}
In particular, by (v) and (vii), we have a finite list of possible values for $(g,d)$.\end{lemma}
\proof
By our assumption, $H_S$ is ample and $C$ is a curve of degree $d$ with respect to the model provided by $H_S$, which implies (i). Moreover, $g\geq 0$ for every irreducible curve, which implies (ii). Since $X$ is weak Fano, then $(-K_X)_{\tilde S}=sH_S-C$ is nef and big by Proposition \ref{weakFanocondition}, which implies conditions (iv) and (iii). Moreover, $sH_S-C$ has a non-negative intersection with every curve, in particular with the ones in the linear system $|H_S|$ and with $C$. This gives conditions (v) and (vi).

For condition (vii), observe that  $\langle H_S,C\rangle$ is a sublattice of $\Pic(S)$ which is either degenerate or of signature $(1,1)$ by the Hodge index theorem and the fact that $H_S^2>0$. In particular, the discriminant of the bilinear form on the lattice is either zero or a negative number.
\endproof

\begin{remark}\label{rem: big implies (3) and (5)}
{\rm 
If $-K_X$ is big (but not necessarily nef), then $D:=sH_S-C$ is big by Proposition \ref{weakFanocondition}. 
Hence $|mD|\neq\varnothing$ for $m\gg0$.
Since \(H_S\) is ample,
$
mD\cdot H_S>0,
$
and therefore $d<s^2h$, so condition~(v) still holds.}
\end{remark}

The following proposition gives a first positive answer to Problem \ref{prob:Gizatullin}.

\begin{prop}\label{prop:weakFanoSarkisovlink}\label{prop: blow up hyperelliptic}
     Let $Y$ be a Fano threefold of index $s$ with $-K_Y=s H_Y$, $S\in|-K_Y|$ be a K3 surface and $H_S=(H_Y)_{|S}$. Let $C\subset S$ be a smooth curve of type $(g,d)$ and denote by $X$ the blow-up of $Y$ along $C$. The threefold $X$ is weak Fano and hyperelliptic (in particular $|-K_X|$ is base point free) if and only if $sH_S-C$ is nef, big and hyperelliptic (in particular base point free). In this case there is a birational involution of $X$ which restricts to an involution of $S$.  In particular this holds if  $sH_S-C$ is base point free and 
    \begin{equation}
    \label{eq: 3'}\ \ \ (sH_S-C)^2=s^3h+2g-2-2sd=2\mbox{, i.e. }g=\frac{4+2sd-s^3h}{2}.\end{equation}
     \end{prop}

\begin{proof}
The result follows from Proposition \ref{weakFanocondition}, Corollary \ref{deg} and Proposition \ref{hyp}. The last statement is due to the fact that any divisor $D$ on a K3 surface such that $|D|$ is base point free and $D^2=2$ is hyperelliptic \cite{SaintDonat}.
\end{proof}

\begin{remark}\label{SD}
{\rm By \cite[\S~2.7]{SaintDonat} the linear system of a nef divisor $D$ on a K3 surface $S$ is base point free unless $D\sim mF+E$, where $F^2=0$, $E^2=-2$, $F\cdot E=1$ and $m\geq 2$ is an integer. In particular, in this case $\Pic(S)$ contains the sublattice $\langle F,E\rangle\cong U$. 
Moreover, $D$ is hyperelliptic if and only if $|D|$ is base-point free and either $D^2=2$, or $D\sim  2B$ where $B$ is an irreducible curve with $B^2=2$, or there exists an irreducible curve $E$ such that $E^2=0$ and $E\cdot D = 2$ \cite[Theorem 5.2]{SaintDonat}. In the latter case $\Pic(S)$ contains the sublattice $\langle D,E\rangle$ which is isometric either to $U(2)$ or to $\langle 2\rangle\oplus \langle -2\rangle$ according to the parity of $D^2/2$.}
\end{remark}

\begin{lemma}\label{ample}
    If $\langle H_S,C\rangle\subseteq \Pic(S)$ has rank two and $sH_S-C$ is ample, then $X$ is weak Fano and there are only finitely many curves intersecting $K_X$ trivially (i.e. the morphism to the anticanonical model of $X$ is small). 
\end{lemma}

\begin{proof}
Let $p:X\ra Y$ be the blow-up of $Y$ along $C$. Since $sH_S-C$ is ample, it is nef and big, so that $X$ is weak Fano by Proposition \ref{weakFanocondition}. 
Assume that the morphism to the anticanonical model of $X$ is not small, i.e. that $-K_X$ contracts a divisor. Denote by $D\in\Pic(X)$ the class of an integral divisor contracted by it. Then $D=aH_X-bE$  and \[0=(-K_X)^2\cdot D=(-K_X\cdot D)|_{
 \Tilde{S}}=p_*(D|_{\tilde S})\cdot (sH_S-C)=(aH_S-bC)\cdot (sH_S-C).\] We get that $a=0=b$ by the ampleness of $sH_S-C$ and the effectiveness of $D$. Thus, $D=0$, which is a contradiction.  
\end{proof}

 \subsection{Sarkisov links}\label{sec: Sarkisov link}

The Sarkisov program is a framework in birational geometry that allows us to have a better understanding of any birational map between two Mori fiber spaces (see the definition below). We now introduce the main objects involved in the Sarkisov program, and refer the reader to \cite{KollarMori} for more precise details.

\begin{defi}\label{def:Mfs div small cont}
   Let $Y$ be a $\QQ$-factorial terminal variety. A (extremal) contraction $Y\to B$ is a surjective morphism with connected fibers to a normal variety, which is associated to an extremal ray $R\subset \NE(Y)$ (i.e. it has relative Picard rank $\rho(Y/B)=1$). We say that a contraction $Y\to B$ is:
   \begin{enumerate}
       \item a Mori fiber space if $\dim Y>\dim B$ and $-K_Y\cdot R>0$ (i.e. $-K_Y$ is relatively ample);
       \item a divisorial contraction if it is a birational morphism, $B$ is a $\QQ$-factorial terminal variety, $-K_Y\cdot R>0$ (i.e. $-K_Y$ is relatively ample), and the exceptional locus is a prime divisor of $Y$;
       \item a small contraction if it is a birational morphism and the exceptional locus has codimension at least 2 in $Y$. 
   \end{enumerate}
\end{defi}
\begin{defi}
\label{def:flip flop antiflip} Let $\chi\colon X \rmap X^+$ be a pseudo-isomorphism (i.e. an isomorphism in codimension one) between $\QQ$-factorial terminal varieties fitting into a commutative diagram
   \[
    \xymatrix@R=.5cm@C=.5cm{
    X \ar@{-->}[rr]^{\chi} \ar[rd]_{f} && X^+ \ar[ld]^(.43){f^+},\\
    & Z
    }
   \]
where $f\colon X \to Z$ and $f^+\colon X^+\to Z$ are small contractions associated to extremal rays  $R\subset \NE(X)$ and $R^+\subset \NE(X^+)$. We say that
\begin{enumerate}
    \item $\chi$ is a \emph{flip} if $K_X\cdot R<0$ and $K_{X^+}\cdot R^+>0$, 
    \item $\chi$ is an \emph{antiflip} if $K_X\cdot R>0$ and $K_{X^+}\cdot R^+<0$, 
    \item $\chi$ is a \emph{flop} if $K_X\cdot R=0=K_{X^+}\cdot R^+$.
\end{enumerate}
\end{defi}
The Mori fiber spaces arise as the end products of the Minimal Model Program applied to a uniruled variety. Our prototypical examples are Fano varieties $Y$ with $\rho(Y)=1$, where the Mori fiber structure is simply $Y\to\Spec\CC$. The Sarkisov program provides a (weak) factorization theorem for birational maps between Mori fiber spaces. It was developed by Corti \cite{Corti} in dimension 3 and by Hacon and McKernan \cite{HMcK} in higher dimensions. 

\begin{thm}[Sarkisov program]
 Every birational map between Mori fiber spaces can be decomposed as a composition of elementary birational maps between Mori fiber spaces that fit into a commutative diagram 
 \[\tag{$\star$}\label{eq:Sarkisovlink}
    \xymatrix@R=.6cm@C=0.8cm{
	&X\ar[dl]_{p}\ar@{..>}^{\chi}[rr]&  &X' \ar[dr]^{p'} & \\
	   Y  \ar[d]\ar@{-->}[rrrr]^{\psi} &&& &  Y' \ar[d]  \\
    B  \ar[drr]_{s} & &  &&B',\ar[dll]^{s'} \\
  &  &T &&   
	}\]
where the maps satisfy: 
\begin{enumerate}
\item $Y\to B$ and $Y'\to B'$ are the Mori fiber spaces,
\item $\chi$ is a composition of antiflips/flops/flips or an isomorphism,
    \item $p$ and $p'$ are divisorial contractions or isomorphisms,
    \item $s$ and $s'$ are extremal contractions or isomorphisms,
    \item \label{item:def Sak link 5}
    $\rho(X/T)=\rho(X'/T)=2$.
\end{enumerate}
Such elementary birational maps are called Sarkisov links.
\end{thm}
The condition \eqref{item:def Sak link 5} implies that either $p$ (resp. $p'$) or $s$ (resp. $s'$)  is an isomorphism. The Sarkisov program turns out to be a powerful tool for investigating the birational self-maps of a Fano threefold $Y$ with $\rho(Y)=1$. Given a birational transformation $\psi\in\Bir(Y)$, we obtain a decomposition into Sarkisov links 
\[
\psi\colon Y=Y_0\overset{\psi_1}{\rmap} Y_1\overset{\psi_2}{\rmap}\cdots \overset{\psi_n}{\rmap} Y_n=Y.
\]
For our purposes, it will suffice to analyze the admissible first Sarkisov links, that is, Sarkisov links as in \eqref{eq:Sarkisovlink} where the Mori fiber space $Y\to B$ is $Y\to\Spec\CC$. This necessarily implies that $s$ is an isomorphism, and $p$ is a divisorial contraction which can be either a symbolic blow-up of a curve (see \cite[Proposition 1.2]{Tziolas}) or a weighted blow-up of a point (see \cite[Theorem 1.1]{Kawakita}). Regarding Problem \ref{prob:Gizatullin}, the birational transformations that we are interested in are those that induce an automorphism on an anticanonical K3 surface $S\subset Y$. Thus, motivated by the version of the Sarkisov program for volume-preserving birational maps between Calabi-Yau pairs, we will concentrate on the case where $p$ is the blow-up of a curve (see Proposition \ref{prop:vol preserving cond}).

A pair $(Y,D)$ is called \emph{Calabi-Yau pair} if $Y$ is a terminal projective variety and $D$ is an effective Weil divisor on $Y$ such that $K_Y+D\sim 0$ and $(Y,D)$ has log canonical singularities. For any Calabi-Yau pair $(Y,D)$ with $\dim Y=n$, there exists a unique rational form $\omega$, up to scaling, such that $D+div(\omega)=0$. We refer to $\omega$ as the \emph{volume form} of the pair $(Y,D)$. Let $(Y,D)$ and $(Y',D')$ be Calabi-Yau pairs, and $\omega$ and $\omega'$ their respective volume forms. A \emph{volume-preserving birational map} $\varphi:(Y,D)\dasharrow(Y',D')$ is a birational map $\varphi: Y\dasharrow Y'$ such that $\varphi^*\omega'=\lambda\omega$, for some $\lambda\in\CC^*$.

Definitions \ref{def:Mfs div small cont} and \ref{def:flip flop antiflip} can be extended to this new setting by replacing all terminal varieties of highest dimension with Calabi-Yau pairs, and by requiring that the birational maps (divisorial contractions, flips, flops, and antiflips) are volume-preserving. A {\em volume-preserving Sarkisov link} is then a Sarkisov link as in \eqref{eq:Sarkisovlink}, equipped with this additional structure. Consequently, the volume-preserving Sarkisov program, as developed in \cite{CortiKal}, can be stated as follows.

\begin{thm}[volume-preserving Sarkisov program]\label{factorization}
   Every volume-preserving birational map between Mori fibered Calabi-Yau pairs can be decomposed as a composition of volume-preserving Sarkisov links. 
\end{thm}

We point out that when $X$ is a weak Fano variety and we consider a {reduced} divisor $D\in|-K_X|$ with slc singularities, the pair $(X,D)$ forms a Calabi-Yau pair. In particular, when $S\subset Y$ is an anticanonical K3 surface in a Fano threefold $Y$ with $\rho(Y)=1$, $(Y,S)$ is a Calabi-Yau pair. The following proposition explains why the volume-preserving framework is particularly well-adapted to the study of Gizatullin's problem.
 
\begin{prop}[{\cite[Propositions 2.6, 3.1 and 3.3]{ACM}}] \label{prop:vol preserving cond}\label{prop:vol preserving cond second}
     Let $Y$ be a Fano threefold with $\rho(Y)=1$ and $S\in|-K_Y|$ an anticanonical K3 surface. Then we have the following:
     \begin{enumerate}
         \item A birational map $\varphi\in \Bir(Y)$ induces an automorphism of $S$ if and only if it is a volume-preserving self-map of the Calabi-Yau pair $(Y,S)$. 
         \item Let $\psi:(Y,S)\rmap (Y',S')$ be a volume-preserving Sarkisov link. Then the volume-preserving divisorial contraction that initiates the link corresponds to the blow-up of $Y$ along a curve $C\subset S$, which is not a complete intersection of $S$ with another surface in $Y$.
     \end{enumerate} 
\end{prop}

\begin{proof} The equivalence (1) follows from \cite[Proposition 2.6]{ACM}. By \cite[Propositions 3.1 and 3.3]{ACM}, the divisorial contraction $p$ that initiates the link has as center a curve $C$ contained in $S$ which is not a complete intersection. It follows from \cite{Tziolas} that $p$ is the symbolic blow-up of $Y$ along $C$. Moreover, since $S$ is a smooth surface, $C$ is locally a complete intersection, so $p$ is the actual blow-up by \cite[Proposition 4.1.14]{Kawakitabook}.\end{proof}

Condition \eqref{item:def Sak link 5} of a Sarkisov link \eqref{eq:Sarkisovlink} allows us to run the 2-ray game on $X$ (see \cite[Section 2.2]{Corti2rays} and \cite[Section 2F]{BLZ}). This determines the Sarkisov link, thereby making it a simpler birational map between Mori fiber spaces. When $X$ is the blow-up of a Fano 3-fold $Y$ along a curve $C$, we have $\rho(X)=\rho(X/\Spec\CC)=2$, and the Sarkisov link is entirely determined by the blow-up itself. Therefore, by combining this with the volume-preserving Sarkisov program and Proposition \ref{prop:vol preserving cond}, any birational map of $Y$ stabilizing a fixed anticanonical K3 section $S$ has a decomposition into volume-preserving Sarkisov links, which is initiated with the blow-up along a curve $C\subset S$. 

We point out that the curve $C$ in Proposition \ref{prop:vol preserving cond second} may be singular.  Thus, before analyzing Sarkisov links appearing in a volume-preserving decomposition of an element $\varphi\in\Bir(Y,S)$, we first study the properties of $X$ in the more general setting where $C$ is reduced and irreducible, but not necessarily smooth. 

From now on, we will use $g$ to denote the arithmetic genus of $C$.
Moreover, we extend the definition of weak Fano threefold to include normal projective $\mathbb Q$-factorial, terminal threefolds such that $-K_X$ is nef and big.

\begin{prop}\label{prop: sing curves}{\rm(\cite[Propositions 4.1.3, 4.1.8, and 4.1.14]{Kawakitabook})} Let $Y$ be a smooth Fano 3-fold of index $s$, $S$ a smooth surface in $|-K_Y|$ and $C\subset S$ be a reduced irreducible curve of type $(g,d)$. Then the blow-up $p:X\ra Y$ of $Y$ along $C$ is $\mathbb{Q}$-factorial, terminal, and $-K_X=p^*(-K_Y)-E$, where $E$ is the exceptional divisor. Moreover 
$$(-K_X)^3=s^3H_Y^3-2sd-2+2g 
\quad\text{ and }\quad K_X^2\cdot E=sd+2-2g.
$$
\end{prop}
\proof Fix $x\in C$. Let $f_1\in\mathcal O_{Y,x}$ be a local equation of $S$ and $\mathfrak m\subset \mathcal{O}_{Y,x}$ be the maximal ideal. Smoothness of $S$ at $x$ means $f_1\in\mathfrak m\setminus\mathfrak m^2$, so $\mathcal O_{S,x}=\mathcal O_{Y,x}/(f_1)$ is a UFD. Since $C$ is reduced and irreducible, $I_C\mathcal O_{S,x}$ is a height-one prime ideal, hence principal, generated by the image of some $f_2\in\mathcal O_{Y,x}$. Therefore $I_C\mathcal O_{Y,x}=(f_1,f_2)$ and $C\subset Y$ is lci of codimension two.

By \cite[Proposition~4.1.14]{Kawakitabook}, since $Y$ is smooth and $C$ is lci, the ordinary blow-up $p \colon X\to Y$ along $C$ is the symbolic blow-up: locally $X\subset Y\times\mathbb P^1_{[y_1:y_2]}$ is cut out by $y_1f_2-y_2f_1$, the exceptional divisor $E$ is prime, Cartier, and $-E$ is relatively ample. Since $C\subset Y$ is an lci subscheme of codimension two, the
canonical divisor formula for the blow-up gives
$
K_X=p^*K_Y+E.
$
Moreover, by \cite[Proposition~4.1.8]{Kawakitabook}, since $S\in|-K_Y|$ is smooth (in particular Du Val), $X$ is $\mathbb Q$-factorial, canonical and $\rho(X/Y)=1$.

We now work with analytic germs, since being a Du Val, respectively compound Du Val, point is an analytic-local condition. Since $f_1\in\mathfrak m\setminus\mathfrak m^2$, we may extend it to a system of local analytic coordinates $f_1,x_1,x_2$ on $Y$ at $x$, so that $\mathcal O^{\mathrm{an}}_{S,x}\cong\mathbb C\{x_1,x_2\}$ and $f_2=f_2(x_1,x_2)$ is a convergent power series. In the chart $z=y_2/y_1$, the equation of $X$ becomes $zt=f_2(x_1,x_2)$ in $\mathbb D^4$, where $t:=f_1$. The other chart is a smooth graph. Singular points require $t=z=0$ and $(x_1,x_2)\in\operatorname{Sing}(f_2)$, which is isolated since $C$ is reduced. Let $m=\operatorname{mult}_x(C\subset S)$.
The restriction of $f_2$ to a
general line through $x$ has the form
\[
f_2|_{\ell}=u^m\varepsilon(u),
\qquad \varepsilon(0)\neq 0.
\]
After absorbing the unit $\varepsilon(u)$, the corresponding
hyperplane section is analytically isomorphic to
$
zt=u^m,
$
which is a Du Val singularity of type $A_{m-1}$. 
Hence $X$ has an isolated $cA_{m-1}$ point there (or is smooth if $m=1$). Since isolated compound Du Val singularities are Gorenstein terminal
by \cite{Reid}, we conclude that $X$ is terminal.

Finally, similar to the smooth case, $p$ restricts to an isomorphism between the strict transform $\tilde{S}$ of $S$ and $S$, and $p_*$ defines an isometry between their Picard groups. Thus, using that $-K_X=sp ^*H_Y-E$, we have that $p_*(-K_X)_{|\tilde{S}}=p_*(sp^*H_Y-E)_{|\tilde S}=sH_S-C$ and $p_*E_{|\tilde S}=C$. Therefore, we compute 
\[
(-K_X)^3=p_*(-K_X)_{|{\tilde S}}^2=(sH_S-C)^2=s^3H_Y^3-2sd-2+2g\]
and
\[K_X^2\cdot E=p_*(-K_X)_{|{\tilde{S}}}\cdot p_*E_{|\tilde{S}}=(sH_S-C)\cdot C=sd+2-2g.\]
\endproof

\begin{corollary}\label{rem: conditions weak Fano for singular curves}
Under the same hypothesis of Proposition \ref{prop: sing curves}, let $C$ and $C'$ be two linearly equivalent curves in $S$ such that $C'$ is smooth and $C$ is reduced and irreducible, and let $X'$ and $X$ be the blow-up of $Y$ in $C'$ and $C$ respectively. Then $X$ is weak Fano if and only if $X'$ is weak Fano.
\end{corollary}
\proof 
By Proposition \ref{prop: sing curves}  the threefolds $X$ and $X'$ are both $\mathbb Q$-factorial, terminal and their canonical divisors are Cartier. 
As $S$ is identified with its corresponding strict transforms under the blow-ups $p \colon X\to Y$ and $p'\colon X'\to Y$, we have that $(-K_X)_{|S}=sH_S-C$ and $(-K_{X'})_{|S}=sH_S-C'$ as divisor classes on $S$. Since $C$ and $C'$ are linearly equivalent, we have that $(-K_{X})_{|S}=(-K_{X'})_{|S}$ in $\Pic(S)$. 
We conclude by Proposition \ref{anticanonical-ls}(v), see Remark \ref{rem:sing curves}. \endproof

\begin{remark} \label{rem:sing curves}
{\rm Parts (iii)--(v) of Proposition~\ref{anticanonical-ls} remain valid for a
normal projective threefold with $K_X$ Cartier and a smooth member $S\in |-K_X|$ (these conditions ensure that the sequence (\ref{exseq}) is well-defined and exact).
Since $p\colon X\to Y$ is the symbolic blow-up, $\mathcal O_X(-E)$ is the tautological line bundle of the relative Proj and is therefore $p$-ample. Since $-K_X=p^*(-K_Y)-E$ and twisting by the pullback of a line bundle on $Y$ preserves relative ampleness, $-K_X$ is also $p$-ample.
Since $X$ is terminal, the pair $(X,0)$ is klt.
Relative Kawamata--Viehweg vanishing \cite[Theorem~2.70]{KollarMori} gives
$R^ip_*\mathcal O_X=0$ for $i>0$.
Since $p_*\mathcal O_X=\mathcal O_Y$, the Leray spectral sequence
and Kodaira vanishing on the smooth Fano threefold $Y$ yield
$
H^1(X,\mathcal O_X)\cong H^1(Y,\mathcal O_Y)=\{0\}
$.
Thus parts (i) and (ii) of Proposition \ref{anticanonical-ls}  hold as well.
Consequently, Proposition \ref{weakFanocondition},
Lemma~\ref{lemma: condition on (pa,d) to have weak Fano-finite list},
and Remark~\ref{rem: big implies (3) and (5)} remain valid when
$C\subset S$ is reduced and irreducible, provided that
$g=p_a(C)$. The proof of Corollary~\ref{deg} also applies in this normal terminal setting. Indeed, by Proposition \ref{anticanonical-ls} (i), the restriction of the
anticanonical morphism to $S$ is identified with the morphism defined by the
complete linear system $|M|$, while the projection formula gives
$\deg(\varphi_{|-K_X|})=\deg(\varphi_{|M|}).
$
Thus Proposition~\ref{hyp} and
Proposition~\ref{prop:weakFanoSarkisovlink} remain valid as
well.

Finally, Lemma~\ref{ample} remains valid. Indeed, since $X$ is
$\mathbb Q$-factorial, if the anticanonical morphism contracted a
prime divisor $F$, one could replace $F$ by a positive Cartier
multiple and carry out the same argument in $N^1(X)_{\mathbb Q}$.
}

\end{remark}

We conclude this subsection by deriving constraints on the curves $C$, as well as on the anticanonical surface $S$ containing $C$, with the aim of determining whether the blow-up $X$ of $Y$ along $C$ gives rise to a (volume-preserving) Sarkisov link. We begin with the following proposition, which characterizes such Sarkisov links. We note that, in its statement, we assume $X$ to be terminal. This condition is satisfied whenever $C$ lies in a smooth surface in $Y$ by the proof of Proposition \ref{prop: sing curves}.    
\begin{prop} \label{prop:equivSarkLinkRank2Fib}
       Let $C \subset Y$ be a curve on a Fano 3-fold $Y$ with $\rho(Y)=1$, and let $X$ denote the blow-up of $Y$ along $C$. Assume that $X$ is terminal. Then $X\to Y$ gives rise to a Sarkisov link if and only if the following three conditions hold: 
       \begin{enumerate}
       \item \label{item:Mori dream space} $X$ is a Mori dream space;
       \item \label{item:terminal in pesudomaps} for any pseudo-isomorphism $X\rmap X^+$ with $X^+$ $\QQ$-factorial, we have that $X^+$ is terminal;
       \item \label{item:-Kx in the movable cone} the class of $-K_X$ lies in the interior of the cone $\Mov(X)$ of movable divisors of $X$ (in particular $-K_X$ is big).
   
       \end{enumerate}
       In particular, if $X$ is weak Fano, then $X \to Y$ gives rise to a Sarkisov link if and only if $-K_X$ is trivial against only finitely many curves on $X$.    
\end{prop}
\begin{proof}
   The equivalence between the conditions (1), (2), (3) and the fact that $X\to Y$ initiates a Sarkisov link is \cite[Lemma 2.9]{AbbanKal}. Now, assume that $X$ is weak Fano. If $X\to Y$ initiates a Sarkisov link, then condition \eqref{item:-Kx in the movable cone} implies that the morphism to the anticanonical model, or equivalently, the map given by the linear system $|-nK_X|$ for $n\gg 0$, is small. Thus, it contracts only finitely many curves, and so $-K_X$ intersects trivially only finitely many curves. Conversely, condition \eqref{item:Mori dream space} holds since it is weak Fano, by \cite[Lemma 3.9]{ZikCubics} and \cite[Corollary 1.3.2]{BCHM}. Moreover, since $-K_X$ is big and its intersection is trivial on only finitely many curves, we have condition \eqref{item:-Kx in the movable cone}. Finally, condition \eqref{item:terminal in pesudomaps} follows from \cite[Remark 2.10]{AbbanKal}.
\end{proof}

\subsection{Curves initiating Sarkisov links}\label{subsec: Slinks and curves}
We now consider a smooth Fano 3-fold $Y$, an anticanonical K3 surface $S\in|-K_Y|$ and a reduced irreducible curve $C$ of type $(g,d)$ in $S$. We analyze conditions under which the blow-up $X\ra Y$ of $Y$ along $C$ gives rise to a volume-preserving Sarkisov link and the ones which guarantee that $X$ is weak Fano.

\begin{prop}\label{prop: rank 2 which gives weak Fano} Let $Y$ be a Fano 3-fold of index $s$ with $\rho(Y)=1$ and $S$ an anticanonical K3 surface. 
Let $C$ be a curve on $S$ of type $(g,d)$ such that the blow-up $X\to Y$ of $Y$ along $C$ initiates a volume-preserving Sarkisov link then \begin{equation}\label{eq: bounds for g and d not weak Fano}0\leq g<\frac{d^2}{2sh}+1< \frac{s^3h}{2}+1 \mbox{\ and \ }0< d< s^2h.\end{equation}
\begin{itemize}\item If moreover $X$ is weak Fano, then \begin{equation}\label{eq: bounds for g and d weak Fano}
sd+1-\frac{s^3h}{2}<g<\frac{d^2}{2sh}+1<\frac{s^3h}{2}+1\mbox{\ and \ } 0< d< s^2h.\end{equation} 
\item If $X$ is not weak Fano, then there exists a smooth rational curve $\Gamma$ on $S$, such that 
\begin{equation}\label{eq: sarkisov NOT weak Fano}2(d-s^2h)<(sH_S-C)\cdot \Gamma<0.\end{equation} 
\end{itemize}
In particular, there is a finite number of values $(g,d)$ for which $X\ra Y$ initiates a Sarkisov link.
\end{prop}
\proof It follows from Proposition \ref{prop:vol preserving cond second} that a first constraint on a curve $C\subset S$ so that the blow-up $X$ of $Y$ along $C$ gives a (volume-preserving) Sarkisov link is that $C$ is not a complete intersection. 
The restriction map 
\[
H^0(Y,mH)\to H^0(S,mH_S)
\]
is surjective for any $m\geq 1$, since $H^1(Y,K_Y+mH)=0$ by Kodaira vanishing. Thus the class of $C$ is not a
multiple of $H_S$. This implies that the lattice generated by $H_S$ and the class of $C$ has signature $(1,1)$, so that its discriminant is negative, which is equivalent to
$g<\frac{d^2}{2sh}+1$. If $X\ra Y$ initiates a volume-preserving Sarkisov link, then $-K_X$ is big 
by Proposition \ref{prop:equivSarkLinkRank2Fib},
which implies that $d<s^2h$ by Remark \ref{rem: big implies (3) and (5)}. Therefore $(g,d)$ satisfies \eqref{eq: bounds for g and d not weak Fano}.
If moreover we require that $X$ is weak Fano, by Lemma \ref{lemma: condition on (pa,d) to have weak Fano-finite list} one immediately obtains \eqref{eq: bounds for g and d weak Fano}.

Now, if $-K_X$ is not nef, then the same holds for $D:=sH_S-C$ by Proposition \ref{weakFanocondition}, thus there exists a smooth rational curve $\Gamma$ on $S$ such that $D\cdot \Gamma<0$.
This gives the second inequality of \eqref{eq: sarkisov NOT weak Fano}. Moreover, since $-K_{X}$ is big, then 
$D$ is big (see Remark \ref{rem: big implies (3) and (5)}). 
Thus $\alpha D$ is effective for some positive integer $\alpha\geq 1$.
Let $M$ be the movable part of $\alpha D$ and $m\geq 1$ be the multiplicity of $\Gamma$ in the base locus of $\alpha D$. Then
\[
0<M\cdot H_S\leq(\alpha D-m\Gamma)\cdot H_S=\alpha D\cdot H_S -m\Gamma\cdot H_S\leq \alpha D\cdot H_S-m
\]
and
\[
0\leq (\alpha D-m\Gamma)\cdot\Gamma=\alpha D\cdot\Gamma+2m.
\]
We obtain \eqref{eq: sarkisov NOT weak Fano} combining these two inequalities and using the fact that $D\cdot H_S=s^2h-d$.\endproof

In the next proposition, we give a purely lattice-theoretic condition to check if a curve $C\subset S\subset Y$ yields a Sarkisov link with a weak Fano manifold $X$. We observe that such a condition is based on the assumption that $sH_S-C$ is ample. There could be other curves $C$ which yield a Sarkisov link with a weak Fano manifold $X$, for which $sH_S-C$ is nef and big but not ample.

\begin{prop}\label{cor:WeakFanoSarklinksPicard2}
    Let $Y$ be a Fano 3-fold with $\rho(Y)=1$, $S\in |-K_Y|$ a K3 surface, $C\subset S$ a curve of type $(g,d)$ and $X$ the blow-up of $Y$ along $C$. Assume that $\langle H_S, C\rangle$ has rank 2, $sH_S-C$ is ample on $S$. 
Then $X$ is weak Fano and $X\to Y$ initiates a Sarkisov link.  
\end{prop}

\begin{proof}
    The ampleness of $sH_S-C$, Proposition \ref{weakFanocondition} (iv) and Lemma \ref{ample} imply that $X$ is weak Fano and $-K_X$ is trivial against only finitely many curves on $X$. Then Proposition \ref{prop:equivSarkLinkRank2Fib} implies that $X\to Y$ initiates a Sarkisov link. Observe that $X$ is terminal by Proposition \ref{prop: sing curves}.
\end{proof}

\section{Gizatullin's Problem in Picard number two}\label{sec: autom of K3 surface with Picard number 2}

Let $S$ be a projective K3 surface with Picard number one. Then $\Pic(S)=\langle 2d\rangle$ for some positive integer $d$. If $d\neq 1$, then the automorphism group of $S$ is trivial and hence Problem~\ref{prob:Gizatullin} has a trivial answer. In case $d=1$ the automorphism group is generated by the cover involution of the  $2:1$ cover $S\ra \mathbb{P}^2$ induced by the generator of $\Pic(S)$. The K3 surfaces with this Picard lattice that arise as anticanonical sections of a Fano 3-fold with Picard number one are considered in Examples \ref{ex: anticanonical of Fano 2:1 P3} and \ref{ex: anticanonical of Fano (8,2)}. This essentially settles Problem~\ref{prob:Gizatullin} for K3 surfaces of Picard number one. We therefore turn to the case of K3 surfaces with Picard number two in this section.
 
We first recall basic results on projective K3 surfaces with Picard number 2: in Section \ref{subsec: some lattice theory} we consider the Picard group and in Section \ref{subsec: automorphisms} their automorphism groups. 
Then we present one of our main results in Section \ref{subsec: finite positive answer to Gizatullin}: let $S$ be a K3 surface with $\rho(S)=2$ which is an anticanonical section of a Fano 3-fold $Y$ with $\rho(Y)=1$; if there is an automorphism of $S$ which is induced by a non-regular birational transformation of $Y$, then $\Pic(S)$ belongs, up to isometry, to a finite list depending on $Y$. This result generalizes the analogous result for $Y=\mathbb{P}^3$, proved in \cite{paivaquedo}.

In Section \ref{subsec: procedure} we recap all the previous results giving a sort of algorithm to determine whether the automorphism group of a K3 surface with Picard number $2$ is induced by a birational transformation of the ambient Fano 3-fold $Y$. 

\subsection{Some lattice theory}\label{subsec: some lattice theory}
\begin{prop}\label{prop: H as generator}
Let $S$ be a K3 surface with Picard number two and $A\in \Pic(S)$ with $A^2=2a$, where $a$ is a positive integer.
If $a$ is square-free, then there exists  $B\in \Pic(S)$ such that $\{A,B\}$ is a $\mathbb{Z}$-basis of $\Pic(S)$ and the intersection form computed on it is 
$$
M(a,b,c):=\left[
\begin{array}{cc}2a&b\\b&2c\end{array}
\right]
$$ for certain $b,c\in\mathbb{Z}$ such that $\det M(a,b,c)=4ac-b^2<0$.

If $A^2=8$ (i.e. $a=4$) and $A$ is very ample, then there exists $B\in \Pic(S)$ such that $\{A,B\}$ is a $\mathbb{Z}$-basis of $\Pic(S)$. 
\end{prop}

\proof We show that if $a$ is square-free, then $A$ is primitive. Indeed, if not, there exists a class $Z$ of self-intersection $2z$ and an integer $n\neq 0,1$ such that $A=nZ$. This implies $2a=A^2=n^2Z^2=2n^2z$, i.e. $n^2|a$. 

Since $A$ is primitive, for every basis $\{U,V\}$ of $\Pic(S)$, $A=\alpha U+\beta V$ with $\gcd(\alpha,\beta)=1$ and then there exist two integers $\gamma$ and $\delta$
such that $\delta\alpha+\gamma\beta=1$. Let us define $B:=-\gamma U+\delta V$. We observe that $\{A,B\}$ is a basis, since the matrix which maps $\{U,V\}$ to $\{A,B\}$ has determinant one. 

In the case $A^2=8$, we observe that if $A=nZ$, then $n=2$ and $Z^2=2$. In this case, by \cite{SaintDonat}, $A$ would not be very ample, so this case has to be excluded and the result is obtained as in the other cases.

Since we assumed $S$ to be projective, $\Pic(S)$ is hyperbolic by the Hodge index theorem, which implies that the discriminant of $\Pic(S)$ is negative.\endproof

The previous statement applies for example to K3 surfaces $S$ with ample divisors $A$ of self-intersection $2$, $4$, $6$, $10$, $14$, $22$ as well as to very ample divisors of self-intersection $8$. In particular, these cases can be realized as anticanonical sections of a Fano 3-fold of Picard number one assuming $A=H_S$.

\begin{prop}\label{prop: unique lattice with fixed  discriminant}
Let $a$ be a positive integer such that \begin{equation}\label{eq: lattices and discriminant}x^2\equiv y^2\mod 4a\mbox{ implies that either }x-y\equiv 0 \mod 2a\mbox{ or }x+y\equiv 0\mod 2a.\end{equation}
Then, chosen $b,c,\beta,\gamma\in\mathbb{Z}$, one has
$$M(a,b,c)\cong M(a,\beta,\gamma)\mbox{ if and only if }\det M(a,b,c)=\det M(a,\beta,\gamma),$$
where $\cong$ denotes an isometry between the lattices whose bilinear forms are represented by the above matrices.\end{prop}
\proof If two lattices are isometric, then their discriminants coincide. 
To complete the proof, one has to show that if the two lattices have the same discriminant,
then there is an isometry between them.

Let $\{H,D\}$ be the basis of the first lattice. The condition $4ac-b^2=4a\gamma-\beta^2$ implies $b^2\equiv\beta^2\mod 4a$. So either $(b-\beta)/2a$ or $(b+\beta)/2a$ is an integer and then $H\mapsto H$ and $D\mapsto D':=\frac{\beta\mp b}{2a}H\pm D$ is a base change. The bilinear form computed on the basis $\{H,D'\}$ is 
$M(a,\beta,\gamma)$.

\endproof
\begin{cor}\label{cor:DiscdeterminesPic}
If $S$ is a K3 surface with $\rho(S)=2$ such that $\Pic(S)$ is generated by $\{H,D\}$ and $H^2=2a$, with $a$ satisfying \eqref{eq: lattices and discriminant}, then $\Pic(S)$ is uniquely determined by its discriminant up to isometries.
\end{cor}

\begin{rem}
{\rm The condition \eqref{eq: lattices and discriminant} is satisfied by $a=1,2,3$, and hence the previous corollary implies that the discriminant of the Picard lattice of a K3 surface with Picard number $2$ which admits a model as a double cover of $\mathbb{P}^2$, as a quartic in $\mathbb{P}^3$ or as a complete intersection of a cubic and a quadric in $\mathbb{P}^4$ uniquely determines the Picard lattice. 

The condition \eqref{eq: lattices and discriminant} is not satisfied by $a=4$. Indeed the lattices with intersection matrices $M(4,4,2)$ and $M(4,8,5)$
have the same discriminant but are not isometric (the first one can not contain a vector of length $10$).

If $S$ is an anticanonical section of a Fano 3-fold $Y$ with Picard number 1 and $H_S={H_Y}_{|S}$ with $H_S^2=2a$, then condition \eqref{eq: lattices and discriminant} is satisfied for all the pairs $(-K_Y^3,s)$ such that $(-K_Y^3,s)\not\in\{ (8,1),(12,1), (16,1), (18,1), (32,2)\}$. The pairs $(8,1)$ and $(32,2)$ correspond to the case $a=4$ already mentioned.}\end{rem}

For every fixed pair of integers $(a,r)$ there exists a finite number (possibly 0) of lattices $\Lambda^i_{(a,r)}$ of rank $2$ whose discriminant is $r$ and which contain a primitive class of self-intersection $2a$. If $r<0$ the lattice is hyperbolic and, since $\rho(S)=2$, there is exactly one primitive embedding of $\Lambda_{(a,r)}^i$ in $\Lambda_{K3}$ up to isometries (see \cite[Theorem 1.14.4]{Nikulin2}). 
The corresponding moduli space of $\Lambda^i_{(a,r)}$-polarized K3 surfaces has dimension $18$ \cite{Do-mir}.
This fact and Corollary \ref{cor:DiscdeterminesPic} allow us to classify the families of K3 surfaces with Picard number two admitting a model as a double cover of $\mathbb{P}^2$, as quartic surfaces in $\mathbb{P}^3$, or as complete intersections of type $(2,3)$ in $\mathbb{P}^4$, by the discriminant of their Picard group.

\subsection{Automorphism groups}\label{subsec: automorphisms}
Let $S$ be a K3 surface and $\omega_S$ be a generator of $H^{2,0}(S)$. Consider the following subgroup of $\Aut(S)$: 
\[
G_S\defeq\{\alpha\in \Aut(S)|\alpha^*\omega_S=\pm\omega_S\}.
\]
The group $G_S$ has finite index in $\Aut(S)$ by \cite[Theorem 10.1.2 a)]{Nikulin3}.
A K3 surface is called {\em Aut-general} if $\Aut(S)= G_S$. This is equivalent to the fact that 
any automorphism of $S$ acts as $\pm{\rm id}$ on its transcendental lattice $T_S$. 
It follows that, in a marked deformation for which the Picard lattice and the
corresponding Kähler chamber are kept fixed, the elements of $G_S$ remain Hodge isometries and hence, by the global Torelli theorem, induce automorphisms
of the deformed surface. On the other hand, if $S$ admits an automorphism $\alpha$ such that $\alpha^*(\omega_S)=\zeta_n\omega_S$, where  $\zeta_n$ is a primitive root of unity of order $n> 2$, then  $T_S\otimes \mathbb{C}$ splits as the direct sum of the eigenspaces of $\alpha^*$ (one for each primitive $n$-th root of unity). In this case the period $\omega_S$ is contained in the eigenspace $(T_S\otimes\mathbb{C})_{\zeta_n}$. Thus a very general deformation of $S$ with the same Picard lattice does
not preserve $\alpha$.

\begin{prop}
\label{prop:Autgroup} 
Let $S$ be a K3 surface with Picard number 2 such that $\Pic(S)\not\cong U, U(2)$. Then 
\begin{enumerate}[label=(\roman*)]
    \item \label{prop:involutionsK3} $S$ has an involution if and only if
    \begin{equation}\tag{$A$}\label{inv}
\text{there exists a nef and big class } A\in\Pic(S) \text { with } A^2=2.
    \end{equation}
    Moreover, any such class defines a unique involution and vice versa.
    \item $\Aut(S)$ is finite if and only if
     \begin{equation}\tag{$B$}\label{fin}
\text{ there exists } D\in\Pic(S) \text { with } D^2\in \{-2,0\}.
    \end{equation}
    
    \item \label{item:Gpossibilities} 
The finite index subgroup $G_S\subseteq\Aut(S)$ is isomorphic to 
\[
\begin{array}{lll}
\{1\}& \text{if} & \text{(A) is false and (B) is true}\\[0.2pt]
\ZZ/2\ZZ & \text{if} & \text{(A) and (B) are true}\\
\ZZ & \text{if} & \text{(A) and (B) are false}\\
 \ZZ/2\ZZ\ast\ZZ/2\ZZ  & \text{if} & \text{(A) is true and (B) is false}
\end{array}
\]
\end{enumerate}   

\end{prop}
\proof We first prove {\it (i)}. If $\iota\in \Aut(S)$ is an involution, then $\iota^*(\omega_S)=-\omega_S$ (by \cite{nikulin}, if a K3 surface admits an involution acting trivially on the period, then it has Picard number at least $8$). 
The invariant lattice $H^2(S,\mathbb{Z})^{\iota}\simeq \Pic(S)^{\iota}$ is a $2$-elementary lattice with signature $(1,\rank(\Pic(S)^{\iota})-1)$, see \cite{Nikulin3}. Clearly $\Pic(S)^{\iota}$ is a primitive sublattice of $\Pic(S)$. A $2$-elementary lattice of rank $2$ and signature $(1,1)$ is isometric to either $U,U(2)$ or $\langle 2\rangle\oplus \langle -2\rangle$. Since we are assuming $\Pic(S)\not\cong U,U(2)$, we deduce that either $\Pic(S)^{\iota}=\langle 2\rangle\oplus \langle -2\rangle$ or $\Pic(S)^{\iota}$ is a positive definite 2-elementary lattice of rank $1$, i.e. it has intersection matrix $\langle 2\rangle$. 
In both cases $\Pic(S)$ contains an invariant class $A$ with $A^2=2$.

If there are no $(-2)$-classes orthogonal to $A$, then $A$ is in the interior of a chamber of the positive cone of $S$, which can be chosen to be the ample cone, i.e. one can assume that $A$ is ample. We observe that in this case the map $\varphi_{|A|}\colon S\rightarrow \mathbb{P}^2$ is a double cover and $\iota$ is the cover involution.  If there is a $(-2)$-class orthogonal to $A$, then $\Pic(S)$ is necessarily $\langle 2\rangle\oplus \langle -2\rangle$, which corresponds to the Picard lattice of a K3 surface which is the double cover of $\mathbb{P}^2$ such that the branch locus is a sextic with a simple node. In this case $\varphi_{|A|}\colon S\rightarrow \mathbb{P}^2$ is a generically $2:1$ map which contracts a rational curve. So $A$ is nef and big (but not ample) and  $\iota$ is again the cover involution.

Conversely, suppose that $\Pic(S)$ contains a nef and big class $A$ with $A^2=2$. By \cite{SaintDonat}, either $|A|$ is base point free or $A=2F+E$, where $F^2=0, E^2=-2$ and $E\cdot F=1$. The second case cannot occur under our assumptions: $F,E$ would generate a sublattice of $\Pic(S)$ with intersection matrix $U$, contradicting the hypotheses.
 Thus $|A|$ is base point free and defines a degree two morphism $\varphi_{|A|}\colon S\to \mathbb{P}^2$, whose covering automorphism is an involution of $S$. 

For {\it (ii)} and {\it (iii)} see \cite[Corollary 1]{Galluzzi}
 and \cite[Propositions 3 and 4]{Galluzzi}.
\endproof

Under the assumptions of Corollary \ref{cor:DiscdeterminesPic}, the existence of the divisors $A$ and $D$ mentioned in Proposition \ref{prop:Autgroup} depends only on $r$, the discriminant of $\Pic(S)$.

\begin{rem}{\rm 
 
There exist K3 surfaces of Picard number two with nontrivial automorphism group and admitting very ample polarizations of arbitrarily large self-intersection.
Indeed, by the surjectivity of the period map, for any pair of integers $a,b$ such that $4a-b^2<0$, there exists a K3 surface $S$ such that $\Pic(S)$ has intersection matrix $M(a,b,1)$ with respect to a basis $\{A,B\}$ (see \cite[Corollary 2.9]{Morrison}). If $a>1$ and for infinitely many $b>2$, the linear system $|A|$ is associated to an embedding of $S$ in $\mathbb{P}^{a+1}$ and the linear system $|B|$ exhibits $S$ as double cover of $\mathbb{P}^2$  \cite{SaintDonat}, so $S$ admits both an involution and an embedding in $\mathbb{P}^{a+1}$. }\end{rem}

\begin{prop}\label{prop: pic2 autom+genus 1 curve}
Let $S$ be a K3 surface with Picard number $2$. Then there is a divisor with self-intersection $0$ in $S$ if and only if $|r|=|\det\Pic(S)|$ is a square. The surface  $S$ admits a divisor with self-intersection $0$ and the group $G_S$ is nontrivial (equivalently it is isomorphic to $\Z/2\Z$) if and only if $\Pic(S)$ is isometric to either $U$, $U(2)$ or $M(0,b,1)$ with $b\geq 2$ 
(observe that different values of $b$ correspond to different lattices even up to isometries).
\end{prop}
\proof If there is a divisor of self-intersection $0$, there is a primitive divisor with such an intersection, which can be chosen to be the first element of the basis on $\Pic(S)$, hence $\Pic(S)\simeq M(0,b,c)$ for certain $b$ and $c$, which implies that $r=-b^2$. 
Vice versa, if the Picard group of $S$ is represented with respect to a basis $\{A,B\}$ by a matrix $M(a,b,c)$ such that there exists an integer $d$ with $4ac-b^2=-d^2$, then $(-b+d)A+2aB$ is a class with self-intersection $0$ in $\Pic(S)$. 
The other results follow from Proposition \ref{prop:Autgroup}, see also \cite[Proposition 3.7]{vG}.
\endproof

We now show that, given a K3 surface of Picard number two embedded in a projective space,  no nontrivial automorphism of the surface is induced by an automorphism of the ambient space, with a few exceptions characterized by their Picard lattice. 

\begin{prop}
Let $S$ be a K3 surface with Picard number two embedded in $\mathbb{P}^n$ by a linear system $|H|$. If $S$ is Aut-general, then there are no non-trivial automorphisms of $S$ induced by automorphisms of $\mathbb{P}^n$ unless either $H=lD$, where $D^2=2$, or $\Pic(S)\in \{U,U(2),\langle 2\rangle\oplus\langle -2\rangle\}$. 

Removing the assumption that $S$ is Aut-general, the result remains true but there are more possibilities for $\Pic(S)$, which are $U,\langle 2\rangle\oplus \langle -2\rangle, U(k)$ for $ k=2,3,11$, and $H_5:=M(1,1,-1)$.
\end{prop}
\proof By Proposition \ref{prop: automorphism preserving ample divisors} and Remark \ref{auto-finite} the automorphisms induced by projectivities of $\mathbb{P}^n$  preserve the class $H$ and have finite order.

If $S$ is Aut-general, the only finite-order automorphisms which appear are involutions. In particular, if $\Pic(S)\neq U, U(2)$, each involution $\iota$ preserves a class $D$ with self-intersection 2 and $\iota$ does not act as the identity on $\Pic(S)$ unless $\Pic(S)=\langle 2\rangle\oplus \langle -2\rangle$. If $H$ is not a multiple of $D$, the lattice $\langle H,D\rangle$ has rank 2 and splits into eigenspaces for the action of $\iota^*$, so that there is a vector $aH+bD$ such that $\iota(aH+bD)=-(aH+bD)$. On the other hand $\iota(aH+bD)=a\iota(H)+bD$, which implies that $\iota(H)\neq H$. So $\iota$ is not induced by a projectivity of the ambient space. 

If $S$ is not Aut-general and has a nontrivial automorphism of finite order, then it admits a non-symplectic automorphism of prime order. 
Therefore, one has to remove all the rank two lattices on which a non-symplectic automorphism of finite order could act as the identity, see \cite{AST}. \endproof

\subsection{Discriminant bounds and finiteness}

\label{subsec: finite positive answer to Gizatullin}

In Section~\ref{sec: blowing up a curve}  we showed that, if $\Bir(Y,S)\ne\Aut(Y,S)$,
there exists a volume-preserving Sarkisov link starting
with the blow-up of a curve $C\subset S$ which is not
a complete intersection.
The genus and degree of $C$ satisfy bounds depending
only on the ambient Fano threefold $Y$.
When $\rho(S)=2$, these bounds imply that $\Pic(S)$ belongs,
up to isometry, to a finite list of lattices.
Each of these choices determines a family of lattice polarized K3 surfaces, by standard results in K3 surfaces \cite{Do-mir}.

\begin{theorem}\label{theorem: bouond depending on s and h}
Let $Y$ be a Fano 3-fold of index $s$ with $\Pic(Y)=\ZZ H_Y$, $H_Y^3=h$, and $S$ a smooth anticanonical section of $Y$ such that $\rho(S)=2$.
Denote by $r$ the discriminant of $\Pic(S)$. 
If $r<- (s^2h-1)^2-2sh$ then $\Bir(Y,S)=\Aut(Y,S)$, i.e.
an automorphism of $S$ is either induced by an automorphism of $Y$, or it is not induced by a birational transformation of $Y$.
\end{theorem}
\begin{proof} Assume that $\beta$ is a birational transformation of $Y$ which induces an automorphism of $S$, and suppose that $\beta$ is not an automorphism of $Y$. By Proposition \ref{prop:vol preserving cond}, $\beta$ is a volume-preserving birational transformation for the Calabi--Yau pair $(Y,S)$. By Theorem \ref{factorization}, the map  $\beta$ factorizes as a composition of volume-preserving Sarkisov links.  In particular, there is a volume-preserving Sarkisov link which starts with the blow-up of a curve $C\subset S$, where $C$ is not a complete intersection, by Proposition \ref{prop:vol preserving cond second}. This implies that the lattice $L:=\langle H_S,C\rangle$ is a rank two sublattice of $\Pic(S)$ and, since $\rho(S)=2$, it has finite index $i$. Thus $r=\disc(L)/i^2$ so that $|r|\leq |\disc(L)|$, where $$|\disc(L)|=|H_S^2C^2-(H_S\cdot C)^2|=|sh(2g-2)-d^2|=d^2-sh(2g-2).$$ By Proposition \ref{prop: rank 2 which gives weak Fano}, if the blow-up of $Y$ along $C$ initiates a Sarkisov link, $C$ is of type $(g,d)$, where $(g,d)$ satisfies the condition \eqref{eq: bounds for g and d not weak Fano}, in particular $$|\disc(L)|=d^2-sh(2g-2)\leq (s^2h-1)^2-sh(2g-2)\leq (s^2h-1)^2+2sh$$ where in the first inequalities we used that $d< s^2h$ and in the second that $g\geq 0$. Hence, if there exists a curve $C\subset S$ such that the blow-up of $Y$ in $C$ initiates a Sarkisov link, then $|r|\leq (s^2h-1)^2+2sh$, i.e. $r\geq -(s^2h-1)^2-2sh$. 
Thus if $r<- (s^2h-1)^2-2sh$ there is no non-regular birational transformation of $Y$ inducing
an automorphism of $S$. Hence $\Bir(Y,S)=\Aut(Y,S)$.
\end{proof}

As a consequence we obtain the following result, under the same assumptions of the previous theorem.

\begin{corollary}\label{cor: finite Picard lattices}
There are only finitely many isometry classes of rank two lattices $\Pic(S)$ for which 
\[ \Bir(Y,S)\neq \Aut(Y,S). \]  
Equivalently, non-regular birational transformations of $Y$ inducing
automorphisms of $S$ can occur only for finitely many Picard lattices $\Pic(S)$, up to isometries.
\end{corollary}

\begin{proof}
Assume that $\Bir(Y,S)\neq \Aut(Y,S)$. Then there exists a non-regular
birational transformation of $Y$ inducing an automorphism of $S$. By the proof of Theorem \ref{theorem: bouond depending on s and h}, $\Pic(S)$ is a finite-index overlattice 
of the lattice $L:=\langle H_S,C\rangle$,
where $H_S^2=sh, H_S\cdot C=d, C^2=2g-2$.
By Proposition \ref{prop: rank 2 which gives weak Fano} only finitely many pairs $(g,d)$ can occur.
Consequently, only finitely many lattices $L$ can occur. Since each lattice has only finitely many finite-index even overlattices, only finitely many isometry classes of lattices \(\Pic(S)\) can occur.
\end{proof}

 \begin{remark}{\rm In  case $Y=\mathbb{P}^3$ (which corresponds to $(s,h)=(4,1)$),  Theorem \ref{theorem: bouond depending on s and h} gives exactly the result already proved in \cite[Theorem 17]{paivaquedo}. The strategy of the proof in \cite{paivaquedo} is similar to the one applied here (one considers invariants of the lattice generated by $H_S$ and $C$), but it is not based on the Sarkisov program. Indeed, it is based on a result by Takahashi (see \cite[Theorem~2.3 and Remark~2.4]{Takahashi}), which implies that $\Bir(\mathbb{P}^3,S)=\Aut(\mathbb{P}^3,S)$ if all the curves in $S$ of degree less than $16$ are complete intersections. This result can be applied to bound the discriminant of the Picard group of $S$.
 A different proof of Theorem \ref{theorem: bouond depending on s and h} can be obtained generalizing Takahashi's result to Fano 3-folds of Picard number one, under the assumption that every curve on $S$ of degree less than $s^2h$ is a complete intersection.
 }\end{remark}

\begin{rem}{\rm The bound for $r$ obtained in Theorem \ref{theorem: bouond depending on s and h} strongly depends on the Fano $Y$ which one considers. For example, if $S$ is a K3 surface admitting a model as a smooth quartic in $\mathbb{P}^3$, it can be considered both as an anticanonical section of a smooth quartic hypersurface $Y$ in $\mathbb{P}^4$ and as an anticanonical section of $\mathbb{P}^3$. In the first case $(s^2h-1)^2+2sh=17$, in the latter $(s^2h-1)^2+2sh=233$. In particular, if $Y$ is a smooth quartic hypersurface in $\mathbb{P}^4$ and if $r<-17$, we have $\Bir(Y,S)=\Aut(Y,S)$. By \cite{IskovskihManin}, every smooth quartic hypersurface $Y$ in $\PP^4$ is birationally super-rigid, i.e. $\Bir(Y)=\Aut(Y)$. Moreover, according to \cite[Theorems 1, 2, and 5]{Matsumura}, $\Aut(Y)$ is a finite group, and is trivial for generic $Y$. On the other hand if $-233<r<-17$, in \cite{APZ} it is proved that there are automorphisms of $S$, some of infinite order, which are induced by non-regular birational transformations of $\mathbb{P}^3$.} \end{rem}

\subsection{A strategy for   Gizatullin's problem in Picard number two}\label{subsec: procedure}
Let $Y$ be a Fano 3-fold with $\rho(Y)=1$, index $s$ and degree $H_Y^{3}=h$; let $S$ be a K3 surface in $|-K_Y|$, with $\rho(S)=2$. 
Then we can apply the following procedure to understand if (or what) the automorphisms of $S$ are induced or not by birational transformations of $Y$ (which are not automorphisms of $Y$).
\begin{enumerate}
\item \label{item:strategy step1} Compute the discriminant $r$ of $S$; if $r<- (s^2h-1)^2-2sh$ the automorphisms of $S$ are not induced by birational transformations (not automorphisms) of $Y$ and the procedure ends (see Theorem \ref{theorem: bouond depending on s and h}).
\item\label{item:strategy step2} If point (\ref{item:strategy step1}) does not conclude the procedure, i.e. $-(s^2h-1)^2-2sh\leq r<0$, check if there is a curve on $S$ which satisfies Proposition \ref{prop:weakFanoSarkisovlink}. If so, there is an involution of $S$ induced by a birational transformation of $Y$ (which is the cover involution of the anticanonical map of $X$, the blow-up of $Y$ in $C$). By Proposition \ref{prop:Autgroup}, one can compute the automorphism group of $S$ and if it is generated by this involution, the procedure ends.
\item\label{item:strategy step3} If points (\ref{item:strategy step1}) and (\ref{item:strategy step2}) do not conclude the procedure, one checks, by using Proposition \ref{prop: rank 2 which gives weak Fano} if there are curves which start a Sarkisov link on $S$. If not, the automorphisms of $S$ are not induced by birational transformations of $Y$ which are not automorphisms and the procedure ends. 
\item\label{item:strategy step4} If the procedure is not yet concluded, then there are curves that initiate Sarkisov links \eqref{eq:Sarkisovlink}. This allows us to produce weak Fano 3-folds $X^+$, and it is possible that the birational transformation of $Y$ which induces the considered automorphism on $S$ is an automorphism or a birational transformation of $X$ or $X^+$, given by the Sarkisov link. In particular, it is possible that one can apply Propositions \ref{hyp}, \ref{conic}, or \ref{prop: Fano del Pezzo fibration} to conclude that the automorphisms on $S$ are induced by birational transformations on $Y$. It is even possible that none of the previous propositions applies, but still the automorphism group is induced by a birational transformation of $Y$ (see e.g. cases $Y=Q$, $S\in |-K_X|$, $r=-40,-45$ in the proof of Theorem \ref{theo: all the results on degree 6}).  This case very much depends on the curves $C$ and on the geometry of the problem.
\end{enumerate}

Clearly, one can directly apply the points \eqref{item:strategy step3} and \eqref{item:strategy step4} in order to immediately determine the K3 surfaces containing the curves $C$ whose blow-up on $Y$ starts Sarkisov links and to analyze these links. We underline the passages \eqref{item:strategy step1} and \eqref{item:strategy step2} since they immediately give results for any Fano 3-fold  $Y$ with $\rho(Y)=1$, without requiring any specific geometric construction.

\section{K3 surfaces of degree six and Picard number two}\label{sec: degree 6 and Picard number 2 K3 surfaces}
We consider, as an explicit example illustrating our results, a K3 surface which admits a model as a complete intersection of a quadric and a cubic in $\mathbb{P}^4$, i.e. a K3 surface of degree 6. By Lemma \ref{lem: K3 in Fanos}, these K3 surfaces appear as anticanonical sections of three different Fano 3-folds: a quadric in $\mathbb{P}^4$, which will always be denoted in the following by $Q$; a cubic in $\mathbb{P}^4$, which will always be denoted in the following by $T$; and a complete intersection of a quadric and a cubic in $\mathbb{P}^5$, which will always be denoted in the following by $Z$. Hence, if $Y$ is one of the Fano 3-folds $Q$, $T$ or $Z$, then a K3 surface $S\in |-K_Y|$ is such that $\varphi_{|H_S|}(S)=Q\cap T\subseteq  \mathbb{P}^4$. Vice versa, a K3 surface $W$ which admits a model as a complete intersection of a smooth quadric and a smooth cubic can be viewed as anticanonical section of the Fano 3-folds $Q$, $T$ and $Z$.
In this Section we will apply the general results we saw before to obtain a complete answer to the Gizatullin problem for all the pairs $(Y,S)$ with $Y=Q,T,Z$ and $\rho(S)=2$.

\subsection{Picard lattices and automorphisms}\label{subsec: deg 6 rho=2}
We recall that a K3 surface admits a smooth model as a complete intersection of a quadric and a cubic in $\mathbb{P}^4$ if and only if there exists a very ample divisor on $S$ with self-intersection $6$.
This divisor is the restriction $H_S$ of the very ample divisor $H_Y$ on the Fano 3-fold $Y=Q,T,Z$.

We begin by examining the automorphisms of $S$ induced by ambient automorphisms. Applying Proposition \ref{prop: automorphism preserving ample divisors}, we obtain the following which holds without any assumption on $\rho(S)$.

\begin{corollary}\label{cor: automorphisms of quadric in P4}
Let $S=Q\cap T$ be a K3 surface which is the complete intersection of a smooth quadric $Q$ and a smooth cubic $T$ in $\mathbb{P}^4$ and let $H_S\in {\rm Pic}(S)$ be the hyperplane class. If $\alpha\in \Aut(S)$ is such that $\alpha^*(H_S)=H_S$, then $\alpha$ is induced by a projectivity of $\mathbb{P}^4$ which preserves the quadric, and in particular by an automorphism of $Q$. 
Vice versa, if $\alpha$ is an automorphism of $S$ induced by an automorphism of $Q$, then $\alpha^*(H_S)=H_S$ and $\alpha$ is induced by a projectivity of $\mathbb{P}^4$.
\end{corollary}
\proof 

If $\alpha\in {\rm Aut}(S)$ is such that $\alpha^*(H_S)=H_S$, then $\alpha$ is induced by a projectivity of $\mathbb{P}^4$ by Proposition \ref{prop: automorphism preserving ample divisors}. 
Since there is a unique quadric $Q$ containing $S$, then it is necessarily preserved, so the projectivity of $\mathbb{P}^4$ restricts to an automorphism of $Q$ (see also Remark \ref{rem}).
Vice versa, if $\alpha_Q$ is an automorphism of $Q$, then $\alpha$
is induced by a projectivity of $\mathbb{P}^4$ 
by Proposition \ref{prop:aut non K3 case}.\endproof

\begin{rem}\label{remTZ}{\rm If an automorphism of $S$ is induced by an automorphism of the cubic $T$, then it is also induced by a projectivity of $\mathbb{P}^4$ by Proposition \ref{prop:aut non K3 case}. The vice versa is not necessarily true, i.e. there could be automorphisms of $S$ induced by a projectivity of $\mathbb{P}^4$ which do not restrict to automorphisms of $T$.

Similarly, if an automorphism $\alpha$ of $S$ is induced by an automorphism of $Z$, a smooth complete intersection of a quadric and a cubic in $\mathbb{P}^5$, then $\alpha^*H_S=H_S$ since $Z$ has Picard number one, and so $\alpha$ is induced by a projectivity of the projective ambient space. Nevertheless, the converse is not necessarily true.
}\end{rem}

From now on, and throughout the rest of this section, we assume that $\rho(S)=2$.
We first determine which rank two Picard lattices occur, and then use this to describe $\Aut(S)$ and the automorphisms induced by the ambient space.

\begin{prop}\label{prop: Pic deg 6 rank 2}
Let $S$ be a K3 surface with $\rho(S)=2$. Then $S$ can be embedded in $\mathbb{P}^4$ as a smooth complete intersection of a quadric and a cubic if and only if the following conditions hold:
\begin{enumerate}[label=(\roman*)]
\item there is a divisor with self-intersection $6$ in $\Pic(S)$;
\item $\Pic(S)$ is not isometric to one of the following lattices:
$
U,\ \langle 2\rangle\oplus \langle -2\rangle,\ \langle 6\rangle\oplus \langle -2\rangle
$.
\end{enumerate}
\end{prop}
\proof The surface $S$ admits the required projective model if and only if $\Pic(S)$ contains a very ample divisor with self-intersection 6. 

Let $H\in \Pic(S)$ be a divisor class with self-intersection $6$. It is ample if it is effective and has a positive intersection with all the $(-2)$-curves. Moreover, if it is ample, it is very ample if and only if there are no genus one curves $E$ on $S$ such that $H\cdot E\in \{1,2\}$, see \cite{SaintDonat}. 

If $\Pic(S)\simeq U$, we denote by $e_1,e_2$ the standard basis with $e_1^2=e_2^2=0$ and $e_1\cdot e_2=1$. One can assume that $E:=e_1$ is nef and defines an elliptic fibration, and that $N:=e_2-e_1$ is the class of a $(-2)$-curve. The only class $H$ of degree $6$ which intersects positively both $e_1$ and $N$ is $H\defeq3e_1+e_2$, but $(3e_1+e_2)\cdot E=1$, which implies that $H$ is not very ample.

If  $\Pic(S)\simeq\langle 2\rangle\oplus \langle -2\rangle$, we denote $e_1$ and $e_2$ the basis such that $e_1^2=2$, $e_1\cdot e_2=0$, $e_2^2=-2$. 
As before one can assume $e_1$ to be nef and $e_2$ to be the class of a $(-2)$-curve.
The only class of self-intersection $6$ in this lattice which has non-negative intersection with both $e_1$ and $e_2$ is $H:=2e_1-e_2$. However, $H$ is not very ample, since  $e_1-e_2$ is the class of a smooth curve of genus one and $H\cdot (e_1-e_2)=2$ (see \cite[Theorem 5.2]{SaintDonat}). 

If  $\Pic(S)\simeq\langle 6\rangle\oplus \langle -2\rangle$, all the classes of self-intersection $6$ are necessarily orthogonal to an effective class of self-intersection $-2$, therefore they are not ample.

This shows that if $S$ has Picard number two and admits a model as a smooth complete intersection of a quadric and a cubic in $\mathbb{P}^4$, then (i) and (ii) hold.  

Vice versa, assume that (i) and (ii) hold. 
If $S$ contains a $(-2)$-curve orthogonal to $H$, then $\Pic(S)$ would contain a sublattice isometric to $\langle6\rangle\oplus \langle-2\rangle$. Since such a lattice has no proper even overlattice of the same rank, then it would coincide with $\Pic(S)$, a contradiction. 
Thus there are no $(-2)$-classes orthogonal to $H$, so up to reflection in $(-2)$-curves we can assume that $H$ is ample. It is not very ample if and only if there exists $E$ with $E^2=0$ and $H\cdot E=1,2$, but this forces $\Pic(S)$ to be isometric to $U$ or $\langle 2\rangle\oplus \langle-2\rangle$ respectively. \endproof

\begin{corollary}\label{prop: discriminant degree 6 and rho=2}
Let $S$ be a K3 surface with $\rho(S)=2$.
If $S$ can be embedded in $\mathbb{P}^4$ as a smooth complete intersection of a quadric and a cubic, then $r:=\disc(\Pic(S))\equiv 0,3,8,11\,({\rm mod}\, 12)$ and $r\neq -1, -4,-12$.
\end{corollary}
\proof 

By Proposition \ref{prop: Pic deg 6 rank 2} $\Pic(S)\simeq M(3,b,c)$. In particular $r=12c-b^2$, thus $-r$ is a square mod $12$. Moreover, $\Pic(S)$ is not isometric to the lattices in Proposition~\ref{prop: Pic deg 6 rank 2}, (ii), thus $r\neq -1,-4,-12$.
\endproof

\begin{prop}\label{prop: automorphisms of K3 surfaces of degree 6}
Let $S$ be a K3 surface with $\rho(S)=2$ embedded as the smooth complete intersection of a quadric and a cubic in $\mathbb{P}^4$.
If $S$ is Aut-general, then $\Aut(S)$ is finite and nontrivial (equivalently, it is isomorphic to $\ZZ/2\ZZ$) if and only if there exist $A,D\in \Pic(S)$ with $A^2=2$, $D^2=-2$ and $A\cdot D>0$. Moreover, if there exists $D\in \Pic(S)$ with $D^2=0$, then $\Aut(S)$ is trivial.
\end{prop}

\begin{proof}
If $S$ is Aut-general, then the automorphism group is finite and nontrivial if and only if there exist $D\in \Pic(S)$ such that $D^2\in \{0,-2\}$ and a big and nef class $A\in \Pic(S)$ such that $A^2=2$ by Proposition \ref{prop:Autgroup}. 
Assume that $D^2=-2$. Then, possibly substituting $D$ with $-D$, we can assume that $D$ is effective and that $A\cdot D\geq 0$. If $A\cdot D=0$, then $\Pic(S)=\langle 2\rangle\oplus \langle -2\rangle$, which is excluded by Proposition \ref{prop: Pic deg 6 rank 2}.

On the other hand, if $D^2=0$, the automorphism group is nontrivial if and only if $\Pic(S)$ is isometric to either $U$, $U(2)$ or $M(0,b,1)$, $b\geq 2$ (see Proposition \ref{prop: pic2 autom+genus 1 curve}). 
The case $\Pic(S)\simeq U$ is excluded by Proposition \ref{prop: Pic deg 6 rank 2}.

If $\Pic(S)\simeq U(2)$, then $\Pic(S)$ contains no class of self-intersection $6$. Finally, a lattice of type $M(0,b,1)$, with $b\geq 2$, contains a divisor of self-intersection $6$ if and only if $b=2$. In this case the lattice is isometric to $\langle 2\rangle \oplus \langle -2\rangle$, which has already been excluded. 
\end{proof}

\begin{theorem}\label{theor: automorphisms of K3 surfaces of degree 6}
Let $S$ be a K3 surface with $\rho(S)=2$ embedded as the smooth complete intersection of a quadric $Q$ and a cubic $T$ in $\mathbb{P}^4$. Then the following are equivalent
\begin{enumerate}[label=(\roman*)]
\item $S$ has an automorphism $\alpha\not={\rm id}_S$ induced by an automorphism  of $\mathbb{P}^4$;
\item $S$ has an automorphism $\alpha\not={\rm id}_S$ induced by an automorphism of a smooth cubic $T'$ containing $S$;
\item $S$ has an automorphism $\alpha\not={\rm id}_S$ induced by an automorphism of $Q$;
\item $S$ has an automorphism of order $3$ and $\Pic(S)\cong U(3)$. 
\end{enumerate}

If $S$ has an automorphism $\alpha\neq id_S$ induced by an automorphism of $Z$, then $S$ has an automorphism of order $3$ and $\Pic(S)\cong U(3)$.

If the previous conditions hold, then $S$ is not Aut-general and the unique quadric hypersurface containing $S$ is singular.
\end{theorem}
\proof
By Remark \ref{auto-finite} the group of automorphisms of $S$ induced by automorphisms of the projective space is finite (see also \cite[Theorem 3.1]{B}).  Moreover, finite symplectic automorphisms exist on a projective K3 surface $S$ only if $\rho(S)\geq 9$. 
Thus, if $\alpha\in \Aut(S)$ is a nontrivial automorphism induced 
by an automorphism of $\PP^4$, then it is non-symplectic of finite order
and a power of it is a non-symplectic automorphism $\beta$ of prime order $p$. By classical results on these automorphisms, the sublattice of $\Pic(S)$ invariant for $\beta^*$ is $p$-elementary and $p\leq 19$ (see \cite{AST}).
On the other hand, since $\beta$ is induced by an automorphism of $\mathbb{P}^4$, then the ample class $H$ defining the embedding of $S$ in $\PP^4$ is invariant for $\beta^*$. Since $H^2=6$, the lattice $\langle H\rangle$ is not $p$-elementary. It follows that $\Pic(S)=\Pic(S)^{\beta^*}$ and it is $p$-elementary. By the classification of invariant lattices in \cite{AST},
the rank-two lattice $\Pic(S)$ is therefore isometric
to one of the following:
\[
U,\quad U(p)\ (p=2,\dots,19),\quad \langle 2\rangle\oplus\langle -2\rangle,\quad H_5.
\]
The cases $U$ or $\langle 2\rangle\oplus\langle -2\rangle$ are excluded by Proposition \ref{prop: Pic deg 6 rank 2}.
There are no classes with self-intersection $6$ in neither $H_5$ nor $U(p)$ for $p\not=3$, so also these lattices are excluded by Proposition \ref{prop: Pic deg 6 rank 2}.
It remains the case $\Pic(S)\cong U(3)$, which was already considered in \cite{AST}. 
In this case $\beta$ is a non-symplectic automorphism of order $3$ acting on $\omega_S$ as multiplication by a primitive third root of unity, in particular $S$ is not Aut-general.
By \cite[Proposition~4.7]{AS08}, after a projective change
of coordinates, the pair $(S,\beta)$ has the following
equations:
$$
\left\{\begin{array}{l}x_0^3+F_3(x_1,\ldots ,x_4)=0\\F_2(x_1,\ldots ,x_4)=0\end{array}\right.\quad  \beta\colon(x_0,x_1,x_2,x_3,x_4)\ra(\zeta_3 x_0,x_1,x_2,x_3,x_4),
$$
where $F_i$ are homogeneous polynomials of degree $i$ and $\zeta_3$ is a primitive third root of unity.
One observes that the automorphism $\beta$  restricts to an automorphism of both the quadric $Q$ and the cubic $T$ and that $Q$ is singular (it is a cone over a quadric in $\mathbb{P}^3$). 
This proves that $(i)$ is equivalent to $(iv)$, that $(i)$ implies $(ii)$ and $(iii)$, and the last sentence in the statement.

If $\alpha$ is induced by an automorphism $\beta$ of $Q$,
then $\beta^*\omega_Q\simeq\omega_Q$ and
$\omega_Q\simeq\mathcal O_Q(-3)$ imply
$3\alpha^*H_S=3H_S$. Since $\operatorname{Pic}(S)$ is torsion
free, we obtain $\alpha^*H_S=H_S$. Thus $\alpha$ is induced
by a projectivity of $\mathbb P^4$ by Proposition~\ref{prop: automorphism preserving ample divisors}.
The cases of a smooth cubic $T'$ and of $Z$ follow from
Remark~\ref{remTZ}.
\endproof

\subsection{Gizatullin's problem in the three Fano models}
Let $S$ be of degree 6 and Picard number 2. By Section \ref{sec: blowing up a curve}, the fact that automorphisms of $S$ are induced by birational transformations of $Y$, is related to the presence of curves on $S$. For this reason we recall the following result by Knutsen.

\begin{theorem}[\cite{Knutsen}]\label{Thm: Knutsen}
Let $d>0$ and $g\geq 0$ be integers. There exists a K3 surface $S \subseteq \mathbb P^4$
which is a complete intersection of type $(2,3)$ and which contains a smooth curve
$C \subset S$ of degree $d$ and genus $g$ if and only if one of the following conditions holds:
\begin{itemize}
\item[(a)] $g=\frac{d^2}{12}+1$;
\item[(b)] $g=\frac{d^2}{12}+\frac{1}{4}$;
\item[(c)] $g<\frac{d^2}{12}$ and $(g,d)\neq (4,7)$.
\end{itemize}
Furthermore, the first case holds if and only if $C$ and the hyperplane class $H$ are dependent in $\operatorname{Pic}(S)$, i.e. $C$ is a complete intersection. 
In the other cases $S$ can be chosen such that $\Pic(S)=\mathbb ZH\oplus\mathbb ZC$.
\end{theorem}
\begin{rem}{\rm Let $S$ be a K3 surface embedded in $\mathbb{P}^4$ by the linear system $|H|$. If $\Pic(S)=\Z H\oplus \Z C$, where $H\cdot C=d$ and $C^2=2g-2$ with $(g,d)$ as in (b) or (c), then the linear system $|C|$ contains an irreducible element. Indeed, the proof of the existence of the pair $(S,C)$ with $C$ an irreducible curve on a chosen K3 surface $S$, is obtained just by using lattice-theoretic properties of the Picard lattice (see \cite{Knutsen, SaintDonat, Oguiso-threefold}). Therefore the property does not depend on the specific K3 surface chosen by Knutsen but holds for every K3 surface with the same Picard group.}\end{rem}
Now we apply the procedure described in Section \ref{subsec: procedure} to completely answer the Gizatullin problem for K3 surfaces of degree 6 and Picard number 2.\\

{\bf Point \eqref{item:strategy step1} of the procedure in Section \ref{subsec: procedure}}  is the application of 
Theorem \ref{theorem: bouond depending on s and h} and implies the following Corollary.

\begin{corollary}\label{cor: no birat for degree 6}Let $S$ be a K3 surface of degree $6$ with $\rho(S)=2$. Let $r$ be the discriminant of $\Pic(S)$. Then $\Bir(Y,S)= \Aut(Y,S)$ if the following conditions hold:
\begin{itemize}
\item $r<- 301$ and $Y=Q$;
\item $r<- 133$ and $Y=T$;
\item $r<- 37$ and $Y=Z$.
\end{itemize}
\end{corollary}

It remains to consider the finite list of cases, in which $r$ is greater than or equal to the mentioned values.\\

{\bf Point \eqref{item:strategy step2} of the procedure in Section \ref{subsec: procedure}} suggests to  check if there are curves on $S$ which satisfy Proposition \ref{prop: blow up hyperelliptic}, since this guarantees that there is an involution of $S$ induced by a birational transformation of $X$, which is hyperelliptic.

\begin{prop}\label{prop: weak Fano with anticanonical map double cover, S deg 6}
Let $Y$ be a Fano 3-fold among $Q$, $T$ and $Z$.  
There exists a K3 surface $S\in |-K_Y|$ with $\rho(S)=2$ and a smooth
curve $C \subseteq S$ of type $(g,d)$, such that the blow-up $X$ of $Y$ along $C$
is a weak Fano threefold whose anticanonical model is hyperelliptic if and only if
one of the following cases occurs:
\begin{itemize}
\item $g=3d-25$ and $9\leq d\leq 13$, if $Y=Q$; 
\item $g=2d-10$ and $d=5,6$, if $Y=T$;
\item $g=0$ and $d=1$, if $Y=Z$. 
\end{itemize}
In each of these cases the linear system $|sH_S-C|$ realizes $S$ as a double cover of $\mathbb{P}^2$. Moreover, the corresponding cover involution $\iota_S$ is the restriction  of a birational involution of $Y$.
\end{prop}

\proof 
By Proposition \ref{prop:weakFanoSarkisovlink}  we need to characterize the types $(g,d)$ of smooth curves $C\subseteq S$ such that 
$sH_S-C$ is nef, big and hyperelliptic. 
By Remark \ref{SD} this holds 
if $sH_S-C$ is base point free and either $(sH_S-C)^2=2$, or 
$sH_S-C=2B$ with $B^2=2$, or there exists an elliptic curve $E$ such that $(sH_S-C)\cdot E=2$.
The second case is not possible by Remark \ref{2b}.

The third case can not appear since an easy computation shows that   $\Pic(S)$ would be isometric to either $U, U(2)$ or $\langle 2\rangle\oplus \langle-2\rangle$,
contradicting Proposition \ref{prop: Pic deg 6 rank 2}, $(ii)$.
Thus we ask $(-K_X)^3=(sH_S-C)^2=2$. 
Under this condition, if $sH_S-C$ is nef, then it is also base point free by Remark \ref{SD} and Proposition \ref{prop: Pic deg 6 rank 2}, $(ii)$.

Assume $Y=Q$. If there exists a curve $C$ as required, conditions (i) and (v) in Lemma \ref{lemma: condition on (pa,d) to have weak Fano-finite list} imply that $0<d< 18$. Condition (iii) and the fact that $(-K_X)^3=(sH_S-C)^2=2$  give $g=3d-25$. Moreover, conditions (vi) and (vii) imply that $9\leq d\leq 14$. It remains to exclude the case $d=14$. This is case $g=3d-25=17$, which contradicts Theorem \ref{Thm: Knutsen}. 

To prove the vice versa, let us fix a pair $(g,d)$ which satisfies $g=3d-25$ and $9\leq d\leq 13$. Observe that for these choices of $(g,d)$, it holds that $g<d^2/12$ and $d\neq 7$. Therefore, by Theorem \ref{Thm: Knutsen}, there exists a K3 surface $S$ which is a complete intersection of a quadric $Q$ and a cubic $T$ which contains a smooth curve $C$ of type $(g,d)$ and $\Pic(S)=\Z H_S\oplus \Z C$. To conclude that the blow-up of $Q$ along $C$ is hyperelliptic it suffices to show that $3H_S-C$ is nef and big. In all the cases $(3H_S-C)^2=2>0$, so it remains to prove that $(3H_S-C)\cdot \Gamma\geq 0$ for all the $(-2)$-curves on $S$. Observe that  $\Pic(S)=\Z H_S\oplus \Z C$ has intersection matrix 
$M(3,d,g-1)$, then one can explicitly compute the $(-2)$-classes. If $d= 9,12$ there are not $(-2)$-curves, so that $3H_S-C$ is nef and big.
If $d=10,11,13$ then $S$ has exactly two  $(-2)$-curves. Since $S$ is a  smooth complete intersection, the intersection of these curves with $H_S$ is positive. One can explicitly compute the ample cone of $S$ and check that $3H_S-C$ is ample.

The proofs in the cases $Y=T$ and $Y=Z$ are analogue. Notice that, for example, if $Y=T$, the pair $(4,7)$ does not occur by Theorem \ref{Thm: Knutsen}. If $Y=Z$, the pair $(g,d)=(1,2)$, would give that $H_S$ is hyperelliptic, giving a contradiction.
\endproof

\begin{remark}\label{2b}
{\rm Suppose that
$sH_S-C=2B$ with $B^2=2$, and set $b=H_S\cdot B>0$.
The Hodge index theorem and the irreducibility of $C$ give
$b^2\geq 12$ and $C^2=6s^2+8-4sb\geq-2$.
Since $s\in\{1,2,3\}$, we obtain $b\in\{4,5\}$.
If $b=4$, the lattice $\langle H_S,B\rangle$ is isometric
to $\langle2\rangle\oplus\langle-2\rangle$.
Thus $\operatorname{Pic}(S)$ is isometric to this lattice
or to $U$, contradicting Proposition~\ref{prop: Pic deg 6 rank 2}.
If $b=5$, necessarily $s=3$, and $\Gamma=H_S-B$ satisfies
$\Gamma^2=-2$ and $H_S\cdot\Gamma=1$, so it is represented
by a line. But $C\cdot\Gamma=-3$, contradicting the
irreducibility of $C$.}
\end{remark}

{\bf Point \eqref{item:strategy step3} of the procedure in section \ref{subsec: procedure}} implies to check if there are curves which starts the Sarkisov link. Notice that in Corollary \ref{cor: no birat for degree 6} we already found a condition (more precisely a bound on $r$) which assures that these curves do not exist, but the bound is not sharp and does not guarantee the existence in the complementary conditions. 

So we now consider $C\subset S$ a curve of type $(g,d)$ which is not a complete intersection (otherwise its blow-up cannot start a Sarkisov link).  
We discuss the restrictions imposed to the type $(g,d)$ of a curve $C$ such that the blow-up of $T$, $Q$ or $Z$ along $C$  yields a Sarkisov link and we show that under these conditions the blow-up manifold $X$ is necessarily weak Fano.  Vice versa we discuss what are the conditions which assure that the blow-up of $Y$ along $C$ initiates a Sarkisov link and/or produces a weak Fano 3-fold. 
\begin{prop}\label{prop:classificationCurves}\label{prop:possible antiflips} 
Let $S\subset\PP^4$ be a K3 surface embedded in $\mathbb{P}^4$ as a complete intersection 
of a quadric hypersurface $Q$ and a cubic hypersurface $T$
such that $\rho(S)=2$, and $C\subset S$ be a reduced irreducible curve of type $(g,d)$. 
    \begin{enumerate}
        \item \label{itemprop:g d weak Fano cubic} 
        Assume that $T$ is smooth and that $C$ is not a complete intersection 
        of $S$ with another hypersurface of $T$. Let $X_T$ be the blow-up of $T$ along $C$ 
        and assume that $X_T\to T$ gives rise to a Sarkisov link. Then $X_T$ is weak Fano. Moreover,
        the type  $(g,d)$ of $C$ and the discriminant $r$ of the Picard lattice of $S$ belong to the following table. 
        In particular, $ -37\leq r<0$, $r\neq-33,-36$.

   \[\def\arraystretch{1.2}
   \label{table:CurvesCubic}\tag{$\blacklozenge$}
   \begin{array}{|c|rrrrrrrr|}
   \hline
        g&0&0&0&1&0&0&1&2  \\
        \hline
        d&1&2&3&3&4&5&5&6\\
        \hline
        r&-13&-16&-21&-9&-28&-37&-25&-24\\
        \hline
   \end{array}\]
           
     \item \label{itemprop:g d weak Fano quadric}
Assume that  $Q$ is smooth and $C$ is not a complete intersection of $S$ 
with another hypersurface of $Q$. Let $X_Q$ be the blow-up of $Q$ along $C$ 
and assume that $X_Q\to Q$ gives rise to a Sarkisov link. 
Then $X_Q$ is weak Fano. Moreover the type $(g,d)$ of $C$ and the discriminant $r$ 
belong to the following table. In particular,  $-76\leq r<0$, $r\neq-60,-72,-73$.
 \[\label{table:CurvesQuadric}\tag{$\blacksquare$}
 \def\arraystretch{1.2}
 \begin{array}{|c|rrrrrrrrrrrrrrrr|}
\hline                 g&0&0&0&0&1&0&1&0&1&2&0&1&2&3&0&1  \\
\hline
d &1&2&3&4&4&5&5&6&6&6&7&7&7&7&8&8\\
\hline
r &-13&-16&-21&-28&-16&-37&-25&-48&-36&-24&-61&-49&-37&-25&-76&-64\\
\hline
\hline
g &2&3&4&5&2&3&4&5&6&5  &6&7&8&9&11&14 \\
\hline
d &8&8&8&8&9&9&9&9&9&10  &10&10&11&11&12&13\\
\hline
r&-52&-40&-28&-16&-69&-57&-45  &-33&-21&-52  &-40&-28&-37&-25&-24&-13\\
\hline

            \end{array}\]

 \item \label{itemprop:g d weak Fano completeinters} 
 Assume that $Z\subset\PP^5$ is the complete intersection of a quadric and a cubic in $\mathbb{P}^5$, 
$S$ is a hyperplane section of $Z$, and $C$ is not a complete intersection of $S$ with another hypersurface of $Z$. 
 Let $X_Z$ be the blow-up of $Z$ along $C$ and assume that $X_Z\to Z$ gives rise to a Sarkisov link. 
 Then $X_Z$ is weak Fano. Moreover the type $(g,d)$ of $C$ and the discriminant $r$ 
belong to the following table
  \[\label{table:CurvesCompleteInt}\tag{$\blacktriangle$}
 \def\arraystretch{1.2}
 \begin{array}{|c|c|c|}
 \hline
 g&d&r\\
 \hline
 0&1&-13\\
 \hline
 \end{array}\]
 \end{enumerate}
\end{prop}

 \begin{proof}  
In what follows  $Y=T, Q$ or $Z$ with the notation in the statement. 
We recall that $(s,h)=(2,3), (3,2), (1,6)$ for $Y=T, Q$ and $Z$ respectively.
Suppose that the blow-up $X$ of $Y$ along the curve $C$ initiates a Sarkisov link. 

The condition \eqref{eq: bounds for g and d not weak Fano} in Proposition \ref{prop: rank 2 which gives weak Fano}
gives a finite list of possible cases for $(g,d)$, with bounds depending on $s,h$. 

We now assume, for a contradiction, that $X$ is not weak Fano.
By Proposition~4.17, there exists a smooth rational curve
$\Gamma\subset S$ satisfying
\eqref{eq: sarkisov NOT weak Fano}.
We use a computation in Magma, available at
\begin{center}
\url{https://github.com/michelaartebani-lgtm/gizatullin-k3-sarkisov},
\end{center}
to determine the possible numerical types $(g,d)$.
For each pair $(g,d)$ satisfying the bounds in
\eqref{eq: bounds for g and d not weak Fano},
the program considers the lattice
$L=\langle H_S,C\rangle$, with intersection matrix
\[
\begin{pmatrix}
6 & d\\
d & 2g-2
\end{pmatrix}.
\]
Since $\rho(S)=2$, the Picard lattice of $S$ is an
even overlattice of $L$. The program enumerates all
even overlattices $\widetilde L$ of $L$ by computing
the isotropic subgroups of the discriminant group
$L^\vee/L$, and retains those satisfying the
following necessary conditions:
\begin{itemize}
\item The class $H_S$ remains primitive in
$\widetilde L$.

\item If $g=1$, the class $C$ remains primitive
in $\widetilde L$, since a nonprimitive isotropic
class cannot be represented by an integral curve
on a K3 surface.

\item $\det(\widetilde L)\notin\{-1,-4\}$,
since these values are incompatible with the
existence of a very ample class of square $6$,
by Corollary~\ref{prop: discriminant degree 6 and rho=2}.

\item There exists a class $\Gamma\in\widetilde L$
such that
\[
\Gamma^2=-2,\qquad H_S\cdot\Gamma>0,\qquad
2(d-s^2h)<A\cdot\Gamma<0,
\]
where $A=sH_S-C$.

\item Setting
$
m=\left\lceil-\frac{A\cdot\Gamma}{2}\right\rceil
$
and
$D=A-m\Gamma,$
the residual class $D$ satisfies $D\cdot H_S>0$.
\end{itemize}

The search for $\Gamma$ is finite: the above inequalities
restrict the integer $A\cdot\Gamma$ to a finite interval,
and for each possible value the conditions
$\Gamma^2=-2$ and $A\cdot\Gamma=\mathrm{const}$
reduce to a quadratic Diophantine equation.
The computation yields only the following possibilities:
\[
\begin{array}{c|c}
Y & (g,d)\\ \hline
T & (2,5)\\
Q & (5,10), (10,11)\\
Z & \text{none}
\end{array}
\]
Moreover, for $Y=Q$ and $(g,d)=(5,10)$,
the relevant class is
\[
\Gamma=H_S-\frac{C}{2},
\qquad H_S\cdot\Gamma=1,\qquad C\cdot\Gamma=6.
\]
Since $H_S$ is very ample, this class is represented
by a line which is $6$-secant to $C$.
We emphasize that the computation only imposes
necessary numerical conditions; in particular, it
does not establish the existence of the corresponding
irreducible curves or Sarkisov links.
By Proposition~\ref{anticanonical-boundary} we see that the previous cases do not yield to a Sarkisov link.
Therefore $X$ is weak Fano.

Recall that $g=p_a(C)$ and $C^2=2g-2$.
If $g=0$, then $C':=C$ is a smooth rational curve. If $g\geq 1$, Riemann-Roch theorem gives
$
h^0(S,\mathcal O_S(C))\geq g+1\geq 2.
$
Since $C$ is a reduced irreducible member of $|C|$, this linear
system has no fixed components. By
\cite[Corollary~3.2]{SaintDonat}, it is therefore base point free.
A general member $C'\in |C|$ is smooth by Bertini and is
irreducible, since $|C|$ contains the integral member $C$.
Let $X'$ be the blow-up of $Y$ along $C'$. By Corollary~\ref{rem: conditions weak Fano for singular curves},
$X'$ is weak Fano because $X$ is weak Fano. Thus the classifications of
smooth curves whose blow-ups are weak Fano apply to the
numerical type $(g,d)$ of $C$.

For $Y=T$, the classification in \cite{BLCubics} gives
the following possibilities:
\[
(0,1),\ (1,3),\ (1,4),\ (4,6),\ (0,2),\
(0,3),\ (0,4),\ (0,5),\ (1,5),\ (2,6).
\]

The case $(4,6)$ is excluded by \eqref{eq: bounds for g and d weak Fano} (the lattice generated by $H_S$ and $C$ has rank one), while the case 
 $(g,d)=(1,4)$ can be excluded by Proposition \ref{anticanonical-boundary}. Therefore, we get the list in \eqref{table:CurvesCubic}. 

In \cite{Schnattinger} the author classifies the pairs $(g,d)$ for smooth curves $C\subseteq Q$ such that the blow-up of $Q$ along $C$ is weak Fano.
This implies as before that the pair $(g,d)$ belongs to the list in the statement, together with the cases:
\[
(2,5),\ (4,6),\ (8,10),\ (13,12).
\]
The cases $(4,6)$ and $(13,12)$ can be excluded by \eqref{eq: bounds for g and d weak Fano}. The cases $(2,5)$ and $(8,10)$ are excluded by Proposition \ref{anticanonical-boundary}. Therefore, we get the list in \eqref{table:CurvesQuadric}. 

In case $Y=Z$ it follows from Proposition \ref{prop: rank 2 which gives weak Fano} that  $(g,d)\in \{(0,1),(1,1),(1,2)\}$. The last two cases can be excluded since the lattice $L=\langle H_S,C\rangle$ would be isometric to either $U$ or $\langle2\rangle\oplus \langle-2\rangle$, which is not possible by Proposition \ref{prop: Pic deg 6 rank 2}.

We now show that under the given hypotheses, $L=\langle H_S,C\rangle$ is the Picard lattice of $S$ and therefore we compute $r$. 
Denote $t$ the discriminant of $L$.

If $-t$ is square-free, then  $L$ has no even integral overlattices, thus $\Pic(S)=L$.

If $-t$ is the square of a prime number, then the only possible proper overlattice of $L$ is isometric to $U$.

If $t=-16$, then the only possible overlattices of $L$ are isometric to either $U$ or $\langle2\rangle\oplus \langle-2\rangle$.

In all the cases $t=-28, -24, -76, -40, -45$ one can prove that $L$ has no proper integral even overlattice.
In case $t=-48$ the only integral even proper overlattice of $L$ is isometric to $\langle6\rangle\oplus \langle-2\rangle$, which is not allowed by Proposition \ref{prop: Pic deg 6 rank 2}.

In case $t=-36$ the possible proper overlattices are isometric to $U$, $\langle2\rangle\oplus \langle-2\rangle$ or $U(3)$. The first two cases are excluded by Proposition \ref{prop: Pic deg 6 rank 2}. 

In the last case,
writing $U(3)=\langle E,F\rangle$ with
$E^2=F^2=0$ and $E\cdot F=3$, one has, up to exchanging $E$ and
$F$, $H_S=E+F$ and $C=2E$.
Thus $C$ is not primitive, contradicting the assumption that $C$
is reduced and irreducible.

In case $t=-64$ and $(g,d)=(1,8)$ the possible proper overlattices are $U$, $\langle2\rangle\oplus \langle-2\rangle$ and $\langle8\rangle\oplus \langle-2\rangle$. However, the latter can be excluded since it is obtained by adding to $L$ the class $C/2$, which is impossible since $C$ is primitive.

In case $t=-52$ and $(g,d)=(5,10)$ the only proper overlattice of $L$ is generated by $H_S, \frac{C}{2}$ and the class $R:=H_S-\frac{C}{2}$ is an effective class of square $-2$ with $R\cdot H_S=1$ and $R\cdot C=6$. Thus $R$ would be the class of a $6$-secant line to $C$, contradicting the fact that $X$ is weak Fano. 

Finally, in case $t=-52$ and $(g,d)=(2,8)$, the only proper overlattice of $L$ is generated by $H_S, \frac{H_S+C}{2}$ and the class $R:=\frac{C-H_S}{2}$ is an effective class of square $-2$ with $R\cdot H_S=1$ and $R\cdot C=-1$.  Thus $R$ would be the class of a line which has negative intersection with $C$, contradicting the fact that $C$ is irreducible.  \end{proof}

\begin{prop}\label{anticanonical-boundary}
Let $Y\subset \PP^4$ be either a smooth cubic or a smooth quadric threefold,
and let $X$ be the blow-up of $Y$ along an integral curve $C$ contained in
a smooth K3 surface $S\in |-K_Y|$. Assume that $X$ is $\mathbb Q$-factorial
and Gorenstein. In each of the following cases $-K_X$ belongs to the boundary of the movable cone:
\begin{enumerate}
\item $Y$ is a cubic and either $(g,d)=(2,5)$ or $(g,d)=(1,4)$;
\item $Y$ is a quadric and one of the following holds:
\begin{enumerate}
\item $(g,d)=(10,11)$;
\item $(g,d)=(5,10)$ and $S$ contains a $6$-secant line to $C$;
\item $(g,d)=(2,5)$;
\item $(g,d)=(8,10)$.
\end{enumerate}
In particular, in each of these cases, the blow-up of $Y$ along $C$ can not initiate a Sarkisov link.
\end{enumerate}

\end{prop}

\begin{proof}
Let $H$ be the pull-back of a general hyperplane section of $Y$ and let
$E$ be the exceptional divisor. Set $s=2$ if $Y$ is a cubic and $s=3$ if
$Y$ is a quadric. Then $
-K_X=sH-E.
$
Since $X$ is $\mathbb Q$-factorial and Gorenstein, the divisors $H$ and
$E$ are Cartier. Indeed, $H$ is the pull-back of a Cartier divisor and
$E=K_X+sH$.
The exact sequence
\[
0\to\mathcal O_X(-H)\to\mathcal O_X\to\mathcal O_H\to 0,
\]
together with $h^0(X,\mathcal O_X)=h^0(H,\mathcal O_H)=1$ and
$h^1(X,\mathcal O_X)=0$, gives
$h^1(X,\mathcal O_X(-H))=0$. Moreover, the exact sequence
\[
0\to\mathcal O_X(-2H)\to\mathcal O_X(-H)
\to\mathcal O_H(-H)\to 0
\]
gives $h^1(X,\mathcal O_X(-2H))=0$, since
$h^0(H,\mathcal O_H(-H))=0$.
For each of the cases in the statement, define an integer $k$ and a divisor
$D$ on $S$ as follows:
\[
\begin{array}{c|c|c|c}
Y & (g,d) & k & D\\ \hline
\text{cubic} & (2,5),(1,4) & 1 & H_S-C\\
\text{quadric} & (10,11),(5,10),(8,10) & 2 & 2H_S-C\\
\text{quadric} & (2,5) & 1 & H_S-C.
\end{array}
\]

We first show that $h^0(S,D)=1$. Except in the quadric case
$(g,d)=(5,10)$, we have $D^2=-2$ and
$H_S\cdot D\in\{1,2\}$. Since $H_S\cdot D>0$, Riemann-Roch theorem on $S$ implies that $D$ is effective.
If $H_S\cdot D=1$, then $D$ is reduced irreducible, and it is the
class of a line on $S$. In particular, $h^0(S,D)=1$. This applies to the
cubic case $(g,d)=(2,5)$ and to the quadric cases $(g,d)=(10,11)$ and
$(g,d)=(2,5)$.
Suppose that $H_S\cdot D=2$. We claim that $|D|$ has no moving part.
Indeed, suppose that $D=F+M$, where $F$ is the fixed part and $M$ is a
nonzero moving part. If $H_S\cdot M=1$, then every member of $|M|$ is a
line and is therefore rigid, a contradiction. If $H_S\cdot M=2$, then
$H_S\cdot F=0$, so $F=0$ since $H_S$ is ample. Two general distinct
members of $|D|$ would then have no common components and hence
nonnegative intersection, contradicting $D^2=-2$. Thus $h^0(S,D)=1$.
This applies to the cubic case $(g,d)=(1,4)$ and to the quadric case
$(g,d)=(8,10)$.
Finally, consider the quadric case $(g,d)=(5,10)$. By the description of
the non-weak-Fano case when $\rho(S)=2$, there exists a $6$-secant line
$\Gamma\subset S$ such that
$
2H_S-C=2\Gamma.
$
Since $\Gamma^2=-2$, the linear system $|2\Gamma|$ consists only of
$2\Gamma$. Indeed, if $D'\sim 2\Gamma$ is effective, then
$D'\cdot\Gamma=-4$, so $\Gamma$ is a component of $D'$. It follows that
$D'-\Gamma$ is an effective divisor linearly equivalent to $\Gamma$, and
hence $D'=2\Gamma$. Thus $h^0(S,D)=1$ also in this case.
We now use the exact sequence
\[
0\to\mathcal O_X((k-s)H)
\to\mathcal O_X(kH-E)
\to\mathcal O_S(D)
\to 0.
\]
Since $k-s$ is either $-1$ or $-2$, the vanishings proved above give
$
h^0(X,kH-E)=h^0(S,D)=1.
$
Therefore there exists a unique effective divisor in $|kH-E|$, we denote it by
$\Pi$. We now prove that $\Pi$ is prime. If $k=1$, $\Pi$ is the proper transform of a
hyperplane section of $Y$ containing $C$, and hyperplane sections of a smooth quadric
threefold are irreducible. In the cubic case, a reducible hyperplane
section would contain a plane, and hence the smooth cubic threefold would
contain a plane, which is impossible.
If $k=2$, so that $Y$ is a quadric, and $\Pi$ were not prime, then it would be the union of two (possibly coincident) hyperplane sections, since $\operatorname{Pic}(Y)=\mathbb ZH_Y$. Since $C$ is integral, it would
be contained in a hyperplane section of $Y$. This would imply that $H_S-C$ is effective, which is impossible because
$H_S\cdot(H_S-C)=6-d<0$ in all the cases with $k=2$. Thus $\Pi$ is
reduced irreducible.

Let $L=(-K_X)|_\Pi$
and set $A=(-K_X)|_S=sH_S-C$. Since $S\in |-K_X|$, the divisor
$S|_\Pi$ belongs to $|L|$. Moreover,
$
S\cap\Pi=D,
$
because $\Pi|_S=D$. Therefore $D\in |L|$.

We now separate the cases according to whether $L$ is negative along the
support of $D$ or is nef with square zero.
Assume first that either $Y$ is cubic and $(g,d)=(2,5)$, or $Y$ is a
quadric and $(g,d)=(10,11)$. In these cases $D=\Gamma$ is a line and 
\[
L\cdot\Gamma=A\cdot\Gamma=-1.
\]
Consequently, $H^0(\Gamma,mL|_\Gamma)=0$ for every $m\geq 1$. The exact
sequence
\[
0\to\mathcal O_\Pi((m-1)L)
\to\mathcal O_\Pi(mL)
\to\mathcal O_\Gamma(mL)
\to 0
\]
then gives, by induction,
$
h^0(\Pi,mL)=1
$
for every $m\geq 1$.
Consider now the quadric case $(g,d)=(5,10)$. Here $D=2\Gamma$ and
$
A\cdot\Gamma=(3H_S-C)\cdot\Gamma=-3.
$
On $S$, the double curve $2\Gamma$ fits into the exact sequence
\[
0\to\mathcal O_\Gamma(mA-\Gamma)
\to\mathcal O_{2\Gamma}(mA)
\to\mathcal O_\Gamma(mA)
\to 0.
\]
The degrees of the outer terms are $-3m+2$ and $-3m$, respectively, and
are negative for every $m\geq 1$. Hence
$H^0(2\Gamma,mL|_{2\Gamma})=0$. The exact sequence
\[
0\to\mathcal O_\Pi((m-1)L)
\to\mathcal O_\Pi(mL)
\to\mathcal O_{2\Gamma}(mL)
\to 0
\]
again gives
$
h^0(\Pi,mL)=1
$
for every $m\geq 1$.
In each of these three cases, the image of the restriction map
\[
H^0(X,-mK_X)\to H^0(\Pi,mL)
\]
is one-dimensional. Indeed, if $s\in H^0(X,-K_X)$ is the defining
section of $S$, then $s^m|_\Pi\neq 0$. Thus every rational map defined by
$|-mK_X|$ is constant on a dense open subset of $\Pi$. In particular,
$L$ is not big.

It remains to consider the cubic case $(g,d)=(1,4)$ and the quadric cases
$(g,d)=(2,5)$ and $(g,d)=(8,10)$. In these cases $-K_X$ is nef, and
\[
L^2=L\cdot D=A\cdot D=0.
\]
Hence $L$ is nef but not big. Notice that $L$ is not numerically trivial,
since
$
L\cdot H|_\Pi=H_S\cdot D>0.
$
Thus the anticanonical morphism contracts $\Pi$ to a curve.

We have therefore proved in every case that the restriction
$L=(-K_X)|_\Pi$ is not big. Suppose that $-K_X$ belongs to the interior
of $\operatorname{Mov}(X)$. Let $B$ be an ample divisor. For sufficiently
small $\varepsilon>0$, the divisor $-K_X-\varepsilon B$ would be movable.
The restriction of a movable class to a prime divisor is
pseudoeffective, so
\[
L=\varepsilon B|_\Pi+(-K_X-\varepsilon B)|_\Pi
\]
would be big on $\Pi$, being the sum of an ample class and a
pseudoeffective class. This is a contradiction.

On the other hand, since
$
\Pi+|(s-k)H|\subseteq |-K_X|
$
and $|(s-k)H|$ is base point free, we have
$\operatorname{Bs}|-K_X|\subseteq\Pi$.
Moreover, $S\in|-K_X|$ does not contain $\Pi$, so
$
\operatorname{Bs}|-K_X|\subseteq\Pi\cap S.
$
Thus $|-K_X|$ has no fixed components, and $-K_X$ is movable.
Consequently, $-K_X$ lies on the boundary of
$\operatorname{Mov}(X)$.
\end{proof}
 
In Proposition \ref{prop:classificationCurves} we assume that the blow-up of an irreducible reduced curve $C\subset S\subset Y$ gives a Sarkisov link and we observe that this produces a list of possible types $(g,d)$ of the curve $C$. The following proposition is a sort of vice versa; indeed we prove that for each of the possible types $(g,d)$, there exists a K3 surface which contains a smooth curve $C$ of this type and that blowing up such a curve one obtains a Sarkisov link. Observe that in the following proposition we consider smooth curves. 
\begin{prop}\label{prop:curve give Sarklinks}

For any pair $(g,d)$ and any $Y$ as follows 
\begin{enumerate}\item $(g,d)\in $\eqref{table:CurvesCubic} if $Y=T$;
\item $(g,d)\in $\eqref{table:CurvesQuadric} if $Y=Q$;
\item $(g,d)\in $\eqref{table:CurvesCompleteInt} if $Y=Z$;
\end{enumerate}
there exists a K3 surface $S\in |-K_Y|$ 
of Picard number two containing a smooth curve $C$ of type $(g,d)$. Moreover, the blow-up of $Y$ along $C$ is weak Fano and initiates a Sarkisov link. 
\end{prop}
\begin{proof}
For all the curves listed in \eqref{table:CurvesCubic}, \eqref{table:CurvesQuadric}, \eqref{table:CurvesCompleteInt} but $(g,d)=(1,3)$, it holds $g<d^2/12$, for $(g,d)=(1,3)$ it holds $g=(d^2/12)+(1/4)$. Then, by Theorem \ref{Thm: Knutsen}, there exists a K3 surface $S\subset\mathbb{P}^4$ with $\rho(S)=2$ which contains a smooth irreducible curve of genus $g$ and degree $d$.

In \cite[Theorem A]{BLCubics} it is proved that the blow-up $X$ of $Y=T$ along a smooth curve $C$ is weak Fano if $C$ is of type $(g,d)\in\{(0,1), (
0, 2), (0, 3), (1, 3), (1, 4), (4, 6)\}$, or if it is of type $\{(0, 4), (0, 5), (1, 5), (2, 6)\}$ and there are no lines $\ell$ on $T$ which are 3-secant to $C$. Observe that if $\ell$ exists, then it has a negative intersection with $-K_X$ and so it is contained in the base locus of $|-K_X|$. In particular, it is contained in $S$, whose Picard lattice is necessarily generated by $H_S$ and $\ell$. Since $H_S^2=6$, $\ell^2=-2$ and $H_S\ell=1$, the discriminant of $\Pic(S)$ would be $r=-13$. But if $C$ is of type $\{(0, 4), (0, 5), (1, 5), (2, 6)\}$, $r\neq-13$ (see table \eqref{table:CurvesCubic}). Therefore, such a line does not exist and the blow-up $X$ of $Y=T$ along $C$ as in \eqref{table:CurvesCubic} is weak Fano. Moreover, by \cite[Table 5]{BLCubics}, this blow-up initiates a Sarkisov link. This concludes the proof for $Y=T$.

In the case $Y=Q$, one applies the results in \cite{Schnattinger}, where the author proves that the blow-up of $Q$ in all the smooth curves as in \eqref{table:CurvesQuadric} is weak Fano (see \cite[Theorem A]{Schnattinger}). 
The fact that the blow-up $X$ of $Y=Q$ along a curve $C$ is weak Fano requires, in some cases, that there are no 4-secant lines or 7-secant conics. To prove the non-existence of a 4-secant line one proceeds as in the case $Y=T$. The case of the conic has to be considered only for curves $C$ of type $(g,d)\in\{(0, 8), (1, 8), (2, 9), (3, 9), (5, 10)\}$, which correspond to $r=-76,-64,-69,-57, -52$. A complete intersection of a quadric and a cubic in $\mathbb{P}^4$ whose Picard number is $2$ contains a conic if and only if its discriminant is $-16$. 
We now prove that $X\to Q$ initiates a Sarkisov link. By \cite[Sections~5.2--5.4]{Schnattinger}, for the pairs $(g,d)$ in \eqref{table:CurvesQuadric}  the morphism to the anticanonical model of $X$ is an isomorphism
or a small contraction, and hence yields a Sarkisov link,
except possibly when
$
(g,d)\in\{(0,4),(3,8),(6,10),(11,12)\}.
$
It remains to treat these four cases. By Theorem~\ref{Thm: Knutsen}, we may
choose $S$ such that $\operatorname{Pic}(S)=\mathbb ZH_S\oplus
\mathbb ZC$. Set $A=3H_S-C$, which is nef and big since $X$
is weak Fano. We have that $A^\perp\cap\operatorname{Pic}(S)$ is generated,
respectively, by
$
H_S-C, 2H_S-C, 5H_S-2C, 8H_S-3C.
$
These generators have self-intersection $-4,-4,-10,-12$,
respectively. Thus there are no classes of self-intersection
$-2$ orthogonal to $A$, so $A$ is ample.
Proposition~\ref{cor:WeakFanoSarklinksPicard2} therefore implies that $X\to Q$ initiates
a Sarkisov link also in these four cases.

It remains the case $Y=Z$ and $(g,d)=(0,1)$. The K3 surface $S$ contains two $(-2)$-curves, which are $C$ and $3H_S-4C$. Observe that $sH_S-C=H_S-C$ is ample, since it has a positive self-intersection with both the $(-2)$-curves and a positive self-intersection. So, the blow-up of $Z$ in $C$ gives a Sarkisov link by Proposition \ref{cor:WeakFanoSarklinksPicard2} and produces a weak Fano 3-fold (by Proposition \ref{weakFanocondition}). \end{proof}

It follows from step \eqref{item:strategy step3} of our strategy, together with Proposition \ref{prop:classificationCurves} that if $r<-76$, then the automorphisms of $S=T\cap Q\subset\PP^4$, when $\rho(S)=2$, are not induced by birational transformations of $Q$, $T$ or $Z$. Thus, we now assume that $-76\leq r<0$, and proceed to fix a convenient basis of the Picard group of $S$. We then describe the automorphism group with respect to this basis.
Recall that Corollary \ref{prop: discriminant degree 6 and rho=2} describes the property of $\Pic(S)$ and the restriction on $r$
\begin{prop}\label{prop:generatorsAut}
    Let $S=T\cap Q\subset\PP^4$ be a K3 surface embedded in $\mathbb{P}^4$ with $\rho(S)=2$ and $-76\leq r<0$. Assume that $S$ is Aut-general. Then there is a smooth curve $C\subset S$ of type $(g,d)$ such that $\Pic(S)=\ZZ H_S\oplus\ZZ C$ and the generators of $\Aut(S)$ in this basis is given in the following table
 \[\label{table:Autgenerators}\tag{$\bigstar$}\def\arraystretch{1.2} \begin{array}{|c|c|c|c|c|}
\hline
\Aut(S) & r & g & d & \text{generators}\\
\hline
 \multirow{2}{*}{$\{1\}$} & -9, -16, -21, -25, -28, -36,  &  \multirow{2}{*}{-} &  \multirow{2}{*}{-} &  \multirow{2}{*}{-} \\
& -48, -49, -57, -64, -76  &  &  &  \\[3pt]
\hline
 \multirow{5}{*}{$\ZZ/2\ZZ$} & -13& 0& 1 &    \tau_1=\left(
    \begin{smallmatrix*}[r]
        4 & 3\\
        -5 & -4
    \end{smallmatrix*}
    \right)\\[3pt]
 & -37 & 0& 5& \tau_1= \left(
    \begin{smallmatrix*}[r]
        13 & 24\\
        -7 & -13
    \end{smallmatrix*}
    \right)\\[3pt]
 & -52 & 5 & 10 & \tau_1=\left(
    \begin{smallmatrix*}[r]
        23 & 66\\
        -8 & -23
    \end{smallmatrix*}
    \right)\\[3pt]
 & -61 & 0 & 7 & \tau_1=\left(
    \begin{smallmatrix*}[r]
        79 & 195\\
        -32 & -79
    \end{smallmatrix*}
    \right)\\[3pt]
     & -73 & 5 & 11 & \tau_1=\left(
    \begin{smallmatrix*}[r]
        -1693 & -693\\
         4136& 1693 
    \end{smallmatrix*}
    \right)\\[3pt]
\hline
\multirow{3}{*}{$\ZZ/2\ZZ\ast\ZZ/2\ZZ$} & -24& 2& 6 &   \tau_1= \left(
    \begin{smallmatrix*}[r]
        11 & 20\\
        -6 & -11
    \end{smallmatrix*}
    \right),\ \tau_2= \left(
    \begin{smallmatrix*}[r]
        -1 & 0\\
        6 & 1
    \end{smallmatrix*}
    \right)\\[3pt]
 & -33 & 5& 9& \tau_1=\left( \begin{smallmatrix*}[r]
        59 & 145\\
        -24 & -59
    \end{smallmatrix*}
    \right),\ \tau_2=\left(
    \begin{smallmatrix*}[r]
        -13 & -7\\
        24 & 13
    \end{smallmatrix*}
    \right)\\[3pt]
 & -69 & 2 & 9 & \tau_1=\left(\begin{smallmatrix*}[r]
        26 & 75\\
        -9 & -26
    \end{smallmatrix*}
    \right),\ \tau_2=\left(
    \begin{smallmatrix*}[r]
        -1 & 0\\
        9 & 1
    \end{smallmatrix*}
    \right)\\[3pt]
\hline
\multirow{4}{*}{$\ZZ$} & -40& 3& 8 &    f=\left(
    \begin{smallmatrix*}[r]
        43 & 12\\
        -18 & -5
    \end{smallmatrix*}
    \right)\\[3pt]
 & -45 & 4& 9& f= \left(
    \begin{smallmatrix*}[r]
        55 & 21\\
        -21 & -8
    \end{smallmatrix*}
    \right)\\[3pt]
     & -60 & 8&12 & f= \left(
    \begin{smallmatrix*}[r]
        79 & 56\\
        -24 & -17
    \end{smallmatrix*}
    \right)\\[3pt]
     & -72 & 7 &12 & f= \left(
    \begin{smallmatrix*}[r]
      1393   &816 \\
      -408   &-239
    \end{smallmatrix*}
    \right)\\[3pt]
\hline
\end{array}\]

\end{prop}

\begin{proof}
    All the values $(g,d)$ in the table satisfy Theorem \ref{Thm: Knutsen}, so that there exist a K3 surface $S$ and a smooth curve $C$ on $S$ such that $H_S\cdot C=d$ and $C^2=2(g-1)$. Moreover, one can chose $S$ such that $\Pic(S)=\langle H_S,C\rangle$, so that $r=12(g-1)-d^2$. 
 
    In order to determine the automorphism group of $S$, we follow the idea in \cite[Lemma 9]{paivaquedo} and investigate the integer solutions of the generalized Pell equations $x^2+ry^2=-12$ and $x^2+ry^2=12$, related to the existence of divisors of self-intersection $-2$ and $2$, respectively, as well whether $|r|$ is a square number which is related to the existence of divisors with self-intersection $0$. Finally, in order to find generators of $\Aut(S)$ we follow Lee's method in \cite[Theorem 1.1 and 1.2]{Lee}, which consists in investigate integer solutions of the quadratic equation $\alpha^2-\frac{d}{g-1}\alpha\beta+\frac{3}{g-1}\beta^2=1$.
\end{proof}

For the previous steps of our procedure we know that if $S$ is a K3 surface embedded in $\mathbb{P}^4$ with $\rho(S)=2$, there could be a positive answer for the Gizatullin problem only if $r>-76$ and we know the automorphism group for all the admissible Picard groups. \\

{\bf Point \eqref{item:strategy step4} of procedure in Section \ref{subsec: procedure}} suggests now a case by case analysis.
First we consider specific examples, and then we analyze Problem \ref{prob:Gizatullin} for all the K3 surfaces embedded in $\mathbb{P}^4$.

\begin{example}\label{ex: Y=T,r=13}
{\rm (The case $r=-13$ and $Y=T$) Let  $T$ be a cubic hypersurface in $\mathbb{P}^4$ and $S\in|-K_T|$ be a K3 surface which contains a line $\ell$. If $\rho(S)=2$, then $\Pic(S)=\ZZ H_S\oplus\ZZ\ell$ has discriminant $-13$ and $\Aut(S)=\Z/2\Z$ by Proposition \ref{prop:generatorsAut}. The blow-up $X$ of $T$ along $\ell$ is a Fano 3-fold with $\rho(X)=2$, naturally endowed with a conic bundle: the net $\mathcal{P}$ of planes in $\mathbb{P}^4$ containing $\ell$ defines a map 
$X\to \mathbb{P}^2$, whose fibers are the residual intersections of $T$ with each plane in the pencil. 
Observe that this conic bundle 
already comes with an embedding in a $\mathbb{P}^2$-bundle over $\mathbb{P}^2$. 

Since $S=Q\cap T$, where $Q$ is a quadric hypersurface, and $\ell$ is contained in $S$, then $\ell\subset Q$. So each plane of the net $\mathcal{P}$ intersects $Q$ in $\ell$ and a residual line $m$, which intersects each fiber of the conic bundle in two points. These are the points switched by the involution of $S$. 

This construction is described in \cite{BLCubics} and fits in the situation described in Lemma \ref{cb} and Proposition \ref{conic}.
We observe that Lemma \ref{cb} and Proposition \ref{conic} are indeed the generalizations of the construction proposed originally in \cite{BLCubics}. 

In particular, the automorphism group of $S$ is induced by a birational transformation of $Y=T$.}
\end{example}
\begin{example}\label{ex: r=-13,Q}{\rm (The case $r=-13$ and $Y=Q$) 
By applying the similar construction considering $X$ to be the blow-up of $Q$ along $\ell$, one obtains that $X$ is a Fano 3-fold, which still satisfies the assumption of Lemma \ref{cb} and Proposition \ref{conic}, so that one obtains that the automorphism group of $S$ is also induced by a birational transformation of $Y=Q$. We already obtained the same result in a different way, since the K3 surface $S$ we are considering contains also a curve $C$ of type $(g,d)=(14,13)$ and the blow-up of $Q$ in this curve is another weak Fano 3-fold whose anticanonical map is a double cover of $\mathbb{P}^3$, see Proposition \ref{prop: weak Fano with anticanonical map double cover, S deg 6}. }
\end{example}
\begin{ex}\label{ex: Y=Q,r=61}{\rm (The case $r=-61$ and $Y=Q$) 
Let $Q$ be a quadric hypersurface in $\PP^4$
and $S\in |-K_Q|$ be a K3 surface which contains a smooth rational curve $C$ of degree $7$.
If $\rho(S)=2$, then $\Pic(S)=\ZZ H_S\oplus \ZZ C$, where $H_S$ is a hyperplane class and $C$ still denotes the class of $C$, by an abuse of notation, so $H_S^2=6, C^2=-2$ and $H_S\cdot C=7$. Moreover, the discriminant is $r=-61$ and $\Aut(S)=\Z/2\Z$ by Proposition \ref{prop:generatorsAut}.
Let $X$ be the blow-up of $Q$ along $C$ and $\tilde S\cong S$ be the proper transform of $S$ in $X$. We have that ${\rm Pic}(X)=\ZZ H_X\oplus \ZZ E$, where $H_X$ denotes the pullback to $X$ of the ample generator of ${\rm Pic}(Q)$ and $E$ denotes the class of the exceptional divisor.
Observe that the restriction homomorphism $\Pic(X)\to \Pic(\tilde S)$ is an isomorphism. 
 We have that  $(-K_X)_{|\tilde S}=3H_S-C$ is ample, of self-intersection $10$, and base point free since $\Pic(S)$ contains no classes of square zero. Thus $\varphi=\varphi_{|-K_X|}$ is a small birational morphism by Lemma \ref{ample} and Proposition \ref{prop:weakFanoSarkisovlink}.
 Observe that $\varphi$ is not an embedding since $C$ admits at least a trisecant line by \cite{LeBarz}, whose proper transform is contracted 
 by $\varphi$.

By \cite{Schnattinger} and 
\cite[Case 7, Table Section A.7]{JPRII} (notice that the roles of $X$ and $X^+$ are switched in our context with respect to this paper) there is the following diagram 
\begin{equation}\label{eq:Sarklink-Conicbun}
\begin{tikzcd}
X \arrow[rr, "\chi", dashed] \arrow[rdd, "\psi"] \arrow[dd, "\phi"'] &    & X^+ \arrow[ldd, "\psi^+"'] \arrow[dd, "\phi^+"] \\
                                                                     &    &                                                 \\
Q                                                                    & X' & \mathbb{P}^2                                   
\end{tikzcd}
\end{equation}
where $\phi$ is the divisorial contraction associated to the blow-up of the curve $C$, $\psi$ is the anticanonical morphism, $\chi$ is a small birational map (the flop of the $-K_X$-trivial curves) to the smooth weak Fano $3$-fold $X^+$ with anticanonical morphism $\psi^+$ and $\phi^+$ is the unique Mori contraction on $X^+$, which is a conic bundle. 

 By Proposition \ref{conic},
 $\iota$ is induced by a birational involution of $X^+$, and thus of $X$ and of $Q$.} 
\end{ex}

\begin{example}\label{ex: Y=Q,r=33}{\rm (The case $r=-33$, $Y=Q$)
Let $Q$ be a quadric hypersurface in $\PP^4$
and $S\in |-K_Q|$ be a K3 surface which contains a smooth curve $C$ with $(g,d)=(5,9)$.
We apply the same method as in the previous example, based on the results in 
\cite{Schnattinger} and 

  \cite[Case 8, Table in Section A.7]{JPRII}. As before, the blow-up $X$ of $Q$ along $C$ has a small birational map $\chi$ to a smooth weak Fano $3$-fold $X^+$ carrying a conic bundle structure which induces an involution on $S$ (associated to the ample class $5H_S-2C$, where $H_S^2=6, C^2=8, H_S\cdot C=9$). 
  We observe that in this case $S$ contains a second curve $C'$ with $(g,d)=(5,9)$, whose class is $3H_S-C$. Blowing up $Q$ along $C'$ (which essentially means that one is considering a base change from $\{H_S,C\}$ to $\{H_S,C'\}$) one  obtains the analogue result for another involution on $S$, which is  the cover involution of $\varphi_{|5H_S-2C'|}:S\ra \mathbb{P}^2$. Since $5H_S-2C$ and $5H_S-2C'$ are not linearly equivalent, they define different maps to $\mathbb{P}^2$, associated to two different involutions on $S$, which generate $\Aut(S)$, see Proposition \ref{prop:generatorsAut}.}
\end{example}

\begin{defi}
Let $V$ and $V'$ be two closed subvarieties of an ambient variety $Y$. We will say that they are $\Aut(Y)$-equivalent if there exists an automorphism $f\in \Aut(Y)$ such that $f(V)=V'$.
\end{defi}

Observe that this notion generalizes projective equivalence. 
\begin{rem}{\rm Let $\iota:S\hookrightarrow Y$ be the embedding of $S$ in $Y$ and $\beta\in Bir(Y)$ be such that $\beta(\iota(S))$ is $\Aut(Y)$-equivalent to $\iota(S)$.
Then there exist $\alpha\in\Aut(Y)$ and $g\in \Aut(S)$ such that $\alpha\circ \beta\circ \iota=\iota\circ g$. 

Hence the birational map $\alpha\circ\beta\colon Y\dashrightarrow Y$
preserves $\iota(S)$ and induces an automorphism of $S$.
In particular, in order to obtain a positive answer to the Gizatullin
problem, it is enough to show that $\beta(\iota(S))$ is
$\Aut(Y)$-equivalent to $\iota(S)$; it is not necessary that
$\beta(\iota(S))=\iota(S)$. }
\end{rem}

\begin{lemma}\label{lem: proj equiv and Q-equiv}
Let $Q$ be a smooth quadric in $\mathbb{P}^4$ and $\iota:S\to Q$ be an embedding of a K3 surface as a smooth complete intersection of $Q$ and a cubic $T$. Let $H$ be the generator of the Picard group of $Q$ and $\beta:Q\dashrightarrow Q$ be a birational transformation of $Q$.  
Assume that $\beta$ induces an isomorphism $\varphi_{\beta}:S\to S_{\beta}:=\beta(\iota(S))$. Let 
$L:=\iota^*(H)$ and 
$L_{\beta}:=\varphi_{\beta}^*(H_{|S_{\beta}}).$

Then $S_\beta$ is $\Aut(Q)$-equivalent to $\iota(S)$ if and only if there exists an automorphism $g\in \Aut(S)$ such that 
$g^*(L)=L_{\beta}$.
\end{lemma}
\begin{proof} 
Denote by $j:Q\ra \mathbb{P}^4$ the fixed embedding of $Q$ in $\mathbb{P}^4$. We first prove that $j(\iota(S))$ and $j(S_{\beta})$ are projectively equivalent if and only if they are $\Aut(Q)$-equivalent. Indeed, let $p\in {\rm PGL}(5)$ be a projectivity such that $(p\circ j\circ\iota)(S)=j(S_{\beta})$. 
Observe that $S_{\beta}\subseteq Q$ by definition.

Thus $(p\circ j\circ\iota)(S)(=j(S_{\beta}))$ is a K3 surface embedded in both $(p\circ j)(Q)$ and in $(j\circ\beta)(Q)=j(Q)$. There is a unique quadric which contains a K3 surface embedded as complete intersection in $\mathbb{P}^4$, thus $(p\circ j)(Q)=j(Q)$, i.e. $p$ restricts to an automorphism of $Q$, thus $S_{\beta}$ is $\Aut(Q)$-equivalent to $\iota(S)$. Vice versa, if $S_{\beta}$ is $\Aut(Q)$-equivalent to $\iota(S)$, then there exists an automorphism of $Q$ which maps $S_{\beta}$ to $\iota(S)$. By Proposition \ref{prop:aut non K3 case} any automorphism of $Q$ extends to a projectivity of $\mathbb{P}^4$, so that $j(S_{\beta})$ is projectively equivalent to $j(\iota(S))$.

A K3 surface $S$ is embedded in a quadric $Q$ in $\mathbb{P}^4$ as a complete intersection of a smooth quadric $Q$ and a cubic $T$ if and only if it is embedded in $\mathbb{P}^4$ by a complete linear system $|H_S|$, where $H_S$ is the restriction of the hyperplane section of $\mathbb{P}^4$ to the embedded copy of $S$ (therefore the restriction of $H_Q$ to the embedded copy of $S$).  
Therefore the embedding $j\circ\iota: S\hookrightarrow\mathbb{P}^4$ is given by the complete linear system associated to $L=\iota^*(H)$ and the embedding $j\circ\beta\circ \iota:S\hookrightarrow \mathbb{P}^4$ is given by the complete linear system associated to $L_{\beta}$.

Observe that for any surface $W$ with two embeddings $i:W\hookrightarrow \mathbb{P}^n$ and $i':W\hookrightarrow \mathbb{P}^n$, given respectively by the complete linear systems $|H_W|$ and $|H'_W|$, it holds that $i(W)$ and $i'(W)$ are projectively equivalent if and only if there exists an automorphism $g_W\in \Aut(W)$ such that $g^*(H_W)=H'_W$ (cf. \cite[Lemma 3.5]{APZ}). In particular, $(j\circ\iota)(S)$ and $(j\circ\beta\circ \iota)(S)$ are projectively equivalent if and only if there exists $g\in \Aut(S)$ such that 
$g^*(L)=L_{\beta}$.
\end{proof} 

\begin{example}\label{ex: Y=Q,r=40}{\rm (The case $r=-40$, $Y=Q$)
Let $Q$ be a smooth quadric hypersurface in $\PP^4$ with $\Pic(Q)=\mathbb Z H$
and $S\in |-K_Q|$ be a K3 surface with $\rho(S)=2$ which contains a smooth curve $C_1$ with $(g_1,d_1)=(3,8)$. 

The blow-up of $Q$ along $C_1$  starts a Sarkisov link as in the left side of diagram (\ref{sk}),     where $p_1$
    is the blow-up of $Q$ along $C_1$,
    $p_1^+$ is the blow-up along a curve $C_1^+$ of the same type $(g_1,d_1)$ and $\chi_1$ is either a flop or an isomorphism. These kinds of links have been described before in \cite{Cutrone-Marshburn, BLCubics, Zikas, cutroneMarshburn2, Schnattinger}. Denoting by $H_1$, $H_{1}^+$ the pull-backs of $H$ and by $E_1$, $E_1^+$ the classes of the exceptional divisors of $p_1$ and $p_1^+$ respectively, we have that $\Pic(X_1)=\ZZ H_{1}\oplus\ZZ E_1$ and $\Pic(X_1^+)=\ZZ H_{1}^+\oplus\ZZ E_1^+$. The isomorphism  $\chi_1^*\colon \Pic(X_1^+)\to\Pic(X_1)$ is given by 
      \begin{eqnarray}\label{eq: action on Pic(X)}
  \left(\begin{array}{cc}
-\frac{1+\alpha}{\beta} & s\alpha \\
\frac{\alpha-\beta+1}{s\beta} & \beta-\alpha
\end{array}\right)
=
\left(\begin{array}{cc}5&12\\-2&-5\end{array}\right),
  \end{eqnarray}
  where $s=3$ is the index of $Q$ and  $(\alpha,\beta)=(4,-1)$. 

  Let $\tilde S$ the proper transform of $S$ by $p_1$,  $S_1:=\psi_1(S)$ and $\tilde S_1$ the proper transform of $S_1$ by $p_1^+$. 
  Observe that the restriction of $p_1$ to $\tilde S\to S$ is an isomorphism and any curve $\gamma$ flopped by $\chi_1$ is disjoint from $\tilde S$, since $\tilde S\in |-K_{\tilde X}|$ and $(-K_{\tilde X})_{|\tilde S}$ is ample. Moreover, any curve contracted by $p_1^+$ intersects $\tilde S_1$ at one simple point since the class of $\tilde S_1$ in $X_1^+$ is $-K_{X_1^+}=3H_1^+-E_1^+$.
Thus $\chi_1$  
induces an isomorphism 
$\varphi_1:S\to S_1$.

\begin{equation}\label{sk}
\begin{tikzcd}[
    column sep=large,
    row sep=large
]
X_1
    \arrow[r, dashed, "\chi_1"]
    \arrow[d, "p_1"']
&
X_1^+
    \arrow[d, "p_1^+"]
&
X_2
    \arrow[r, dashed, "\chi_2"]
    \arrow[d, "p_2"']
&
X_2^+
    \arrow[d, "p_2^+"]
\\
Q
    \arrow[r, dashed, "\psi_1"']
&
Q
    \arrow[r, equal]
&
Q
    \arrow[r, dashed, "\psi_2"']
&
Q
\\
S
    \arrow[u, hook]
    \arrow[r, "\varphi_1"]
&
S_1
    \arrow[u, hook]
    \arrow[r, equal]
&
S_1
    \arrow[u, hook]
    \arrow[r, "\varphi_2"]
&
S_2
    \arrow[u, hook]
\end{tikzcd}
\end{equation}
 By Table \eqref{table:Autgenerators} there is no automorphism of $S$ such that $g^*(H_S)=5H_S-2C_1$. Thus $S_1$ and $S$ are neither projectively equivalent nor $\Aut(Q)$-equivalent by Lemma \ref{lem: proj equiv and Q-equiv}.
 Consider now the Sarkisov link associated to the blow-up of $Q$ along a smooth curve $C_2$ of type $(g_2,d_2)=(6,10)$ contained in $S_1$
 as in (\ref{sk}) and let $S_2:=\psi_2(S_1)$. As before one can observe that $\psi_2$ induces an isomorphism $\varphi_2:S_1\to S_2$.
In this case the isomorphism 
$\chi_2^*:\Pic(X_2^+)\ra \Pic(X_2)$  is given by the matrix 
\[
\left(\begin{array}{cc}11&30\\-4&-11\end{array}\right)
\]
in the bases 
$\{H_{2}^+,E_2^+\}$ and $\{H_2,E_2\}$,
where $H_2, H_2^+$ denote the pull-backs of $H$ by $p_2$ and $p_2^+$, and 
$E_2, E_2^+$ the exceptional classes as before.

The matrix of the composition $(\varphi_2\circ \varphi_1)^*:\Pic(S_2)\to \Pic(S)$ with respect to the bases of $\Pic(S_2)$ and $\Pic(S)$ given by the restrictions of 
 $\{H_2^+,3H_2^+-E_2^+\}$ and $\{H_1,E_1\}$  respectively is given by

  $$\left[\begin{array}{cc}43 & 12\\
        -18 & -5\end{array}\right]=\left[\begin{array}{cc}5&12\\-2&-5\end{array}\right]
        \left[\begin{array}{cc}1&3\\0&-1\end{array}\right]\left[\begin{array}{cc}11&30\\-4&-11\end{array}\right]\left[\begin{array}{cc}1&3\\0&-1\end{array}\right]^{-1}.
        $$

Let $f$ be the generator of $\operatorname{Aut}(S)$ whose action on $\Pic(S)$ is given in Table~\eqref{table:Autgenerators}.
Since
$$f^*(H_S)=43H_S-18C_1=  (\varphi_2\circ \varphi_1)^*((H_2^+)_{|S_2}),$$
Lemma~\ref{lem: proj equiv and Q-equiv}  gives $\alpha\in\operatorname{Aut}(Q)$ such that
$\alpha(S_2)=S$. Set
$g=(\alpha\circ\psi_2\circ\psi_1)|_S$.
Since $\alpha^*$ fixes the hyperplane class, we have
$g^*H_S=f^*H_S$. Thus $g\circ f^{-1}$  is the identity by Theorem~\ref{theor: automorphisms of K3 surfaces of degree 6}.
Hence $g=f$, so $\alpha\circ\psi_2\circ\psi_1$ induces
the required generator of $\operatorname{Aut}(S)$.
}
  \end{example} 

\begin{thm}\label{theo: all the results on degree 6}
     Let $S=T\cap Q\subset\PP^4$ be an Aut-general K3 surface embedded in $\mathbb{P}^4$ with $\rho(S)=2$. Then the following holds
     \begin{enumerate}
         \item \label{item:trivialGizproblemCubic} If $r<-37$ or $r=-33$, then $\Bir(T,S)=\Aut(T,S)=\{1\}$.
         \item \label{item:surjGizproblemCubic} If $-37\leq r<0$, $r\neq -33$, then the map $\Bir(T,S)\to\Aut(S)$ is surjective.
         \item \label{item:trivialGizproblemQuadric}If $r<-76$ or $r=-60,-72,-73$, then $\Bir(Q,S)=\Aut(Q,S)=\{1\}$. 
         \item \label{item:surjGizproblemQuadric} If $-76\leq r<0$, $r\neq -60,-72,-73$, then the map $\Bir(Q,S)\to\Aut(S)$ is surjective.
         \item\label{item:trivialGizproblemComplete} If $r<- 16$, then $\Bir(Z,S)=\Aut(Z,S)$ 
         and the image of the map $\Bir(Z,S)\to\Aut(S)$ is trivial.
         \item \label{item:surjGizproblemComplete}If $-16\leq r<0$, then the map $\Bir(Z,S)\to\Aut(S)$ is surjective.   
     \end{enumerate}
\end{thm}

\begin{proof}
    Assume there is $\varphi\in \Bir(Y,S)\setminus\Aut(Y,S)$, where either $Y=T$ or $Y=Q$ or $Y=Z$, thus there exists a volume-preserving Sarkisov decomposition where the first link is initiated by the blow-up $X$ of $Y$ along a curve $C_1\subset S$. Thus $X\to Y$ gives rise to a Sarkisov link with $X$ weak Fano by Proposition \ref{prop:possible antiflips}.  Therefore, by considering the tables \eqref{table:CurvesCubic}, \eqref{table:CurvesQuadric} and \eqref{table:CurvesCompleteInt} in Proposition \ref{prop:classificationCurves}, together with Theorem \ref{theor: automorphisms of K3 surfaces of degree 6}, one proves that, under the assumptions in \eqref{item:trivialGizproblemCubic}, \eqref{item:trivialGizproblemQuadric} and \eqref{item:trivialGizproblemComplete}, $\Bir(Y,S)=\Aut(Y,S)$ and the map $\Bir(Y,S)\to\Aut(S)$ has trivial image. Moreover, when $Y=T$ or $Y=Q$, any element $\varphi\in\Aut(Y,S)$ is induced by a projectivity of $\PP^4$ that fixes point-wise $S$, thus such a projectivity should be the identity. This proves assertions \eqref{item:trivialGizproblemCubic}, \eqref{item:trivialGizproblemQuadric} and \eqref{item:trivialGizproblemComplete}.
    In order to prove \eqref{item:surjGizproblemCubic}, \eqref{item:surjGizproblemQuadric} and \eqref{item:surjGizproblemComplete}, we construct the respective birational maps of $T$, $Q$ and $Z$ realizing the generators of $\Aut(S)$ in Table \eqref{table:Autgenerators}. We will apply slightly different strategies according to the cases $\Aut(S)=\Z/2\Z,\ \Z/2\Z\ast\Z/2\Z,\ \Z$.

    {\bf The case $\Aut(S)=\Z/2\Z$. } In all the cases with $\Aut(S)=\Z/2\Z$, there exists a curve $C\subset S\subset Y$ such that the blow-up $X$ of $Y$ along $C$ is a weak Fano 3-fold. Moreover, either $X$ is
hyperelliptic or a threefold $X'$, obtained from $X$ by
a flop or an isomorphism, admits a conic bundle structure.
In the first case we apply Proposition~\ref{hyp} to $X$;
in the second we apply Proposition~\ref{conic} to $X'$.  This implies that there is a birational transformation of $Y$ which induces an involution on $S$. Since $S$ admits a unique nontrivial automorphism $\tau_1$, we conclude that $\tau_1$ is induced by a birational transformation of $Y$. We summarize the results in Table \ref{table Z2}, where the third column distinguishes among the previous cases. Notice that to show that $X$ is hyperelliptic it suffices to apply Proposition  \ref{prop: weak Fano with anticanonical map double cover, S deg 6}, while the conic bundle structure has to be proved in a more geometric way; these latter cases were considered in previous examples.
\begin{eqnarray}\label{table Z2}\begin{array}{|c|c|c|c|c|c|c|c|c}
\hline
r&Y&(g,d)&\mbox{ Structure of }X \mbox{ or } X'&\mbox{Reference}\\
\hline\hline
-13&Q&(14,13)&\mbox{hyperelliptic}&\mbox{ Proposition }\ref{prop: weak Fano with anticanonical map double cover, S deg 6}\\
\hline
-13&T&(0,1)&\mbox{conic bundle}&\mbox{Example }\ref{ex: Y=T,r=13}\\
\hline
-13&Z&(0,1)&\mbox{hyperelliptic}&\mbox{ Proposition }\ref{prop: weak Fano with anticanonical map double cover, S deg 6}\\
\hline
-37&Q&(8,11)&\mbox{hyperelliptic}&\mbox{ Proposition }\ref{prop: weak Fano with anticanonical map double cover, S deg 6}\\
\hline
-37&T&(0,5)&\mbox{hyperelliptic}&\mbox{ Proposition }\ref{prop: weak Fano with anticanonical map double cover, S deg 6}\\
\hline
-52&Q&(5,10)&\mbox{hyperelliptic}&\mbox{ Proposition }\ref{prop: weak Fano with anticanonical map double cover, S deg 6}\\
\hline
-61&Q&(0,7)&\mbox{conic bundle}&\mbox{Example } \ref{ex: Y=Q,r=61}\\
\hline
\end{array}\end{eqnarray}

{\bf The case $\Aut(S)=\Z/2\Z\ast\Z/2\Z$.} If $\Aut(S)=\Z/2\Z\ast\Z/2\Z$, it is generated by two involutions, $\tau_1$ and $\tau_2$, which are described in \eqref{table:Autgenerators} with respect to a prescribed basis $\{H_S,C\}$ of $\Pic(S)$. In all the cases, we show that there exist two linearly independent curves $C_1, C_2\subset S\subset Y$ such that the blowup $X_i$ of $Y$ along $C_i$ is hyperelliptic or $X_i^+$ obtained after a flop from $X_i$ admits a conic bundle structure. Therefore, by Propositions \ref{hyp} or \ref{conic} respectively, there exist two birational transformations $\iota_i$ of $Y$ which induce involutions on $S$. It remains to show that the involutions induced by $\iota_1$ and $\iota_2$ on $S$ are $\tau_1$ and $\tau_2$. 
In order to prove this, one writes the matrix $M_i$ of the action of involutions $\iota_i$ on $\Pic(X_i)$. The restriction of $\iota_i$ to $S$ acts as $M_i$ on the basis $\{H_S,C_i\}$ of $\Pic(S)$. Writing both these actions on the same basis $\{H_S,C\}$, one observes that the matrices associated to the two involutions are different (and coincide with those of $\tau_i$, $i=1,2$).

In cases $(Y,r)=(T,-24),(Q,-24),(Q,-69)$ the threefolds $X_i$, obtained by the blow up of $Y$ in $C_i$, are hyperelliptic, and the matrix $M_i$ can be computed as in Example \ref{ex: Y=Q,r=40}; the corresponding values for $\alpha$ and $\beta$ are given in Table \ref{table: Z/2*Z/2}, where we also summarize the properties of the curves $C_i$ with respect to the basis $\{H,C\}$ considered in \eqref{table:Autgenerators}. 

When $(Y,r)=(Q,-33)$, $C_i$ is of type $(5,9)$ and $X_i^+$ admits a conic bundle structure. This is Example \ref{ex: Y=Q,r=33}, where we conclude that the generating involutions of $\Aut(S)$ are induced by birational maps of $Q$.
  
  \begin{eqnarray}\label{table: Z/2*Z/2}\begin{array}{|c|c|c|c|c|c|c|c|c|c|}
  \hline
  r&Y&(g,d)&\alpha&\beta&\mbox{class of }C_1&\mbox{class of }C_2\\
  \hline\hline
  -24&T&(2,6)&10&-1&C&2H_S-C\\
  \hline
  -24&Q&(11,12)&16&-1&3H_S-C&H_S+C\\
    \hline
  -69&Q&(2,9)&25&-1&C&3H_S-C\\
  \hline
  \end{array}\end{eqnarray}

  {\bf Case $\Aut(S)=\Z$.} In this case, we have no geometric result which associates to a birationality of $Y$ an automorphism of $S$ (i.e. we do not have an analogue of Propositions \ref{hyp}, \ref{conic}, \ref{prop: Fano del Pezzo fibration}). Then we proceed as in Example \ref{ex: Y=Q,r=40}: 
    we find two Sarkisov links whose composition $\phi$ is a birationality of $Y$ which acts on the basis of $S$ as the generator of $\Aut(S)$, then we apply Lemma \ref{lem: proj equiv and Q-equiv} to conclude that $\phi$ induces the required automorphism on $S$. Observe that it is possible to apply Lemma \ref{lem: proj equiv and Q-equiv} because in all the cases that have to be considered, $Y=Q$. The properties of the curves which initiate the Sarkisov links can be found in Table \eqref{table: Z}.

 \begin{eqnarray}\label{table: Z}\begin{array}{|c|c|c|c|c|c|c|c|c|c|}
  \hline
  r&Y&C_1&(g_1,d_1)&\alpha_1&\beta_1&C_2&(g_2,d_2)&\alpha_2&\beta_2\\
  \hline\hline
  -40&Q&C&(3,8)&4&-1&3H_S-C&(6,10)&10&-1\\
  \hline
  -45&Q&C&(4,9)&7&-1&3H_S-C&(4,9)&7&-1\\
  \hline
  \end{array}\end{eqnarray}

\end{proof}    

\begin{rem}{\rm Let $S\subset Y$ be one of the K3 surface listed in the previous theorem which admits an involution induced by a birational transformation of $Y$ as described in Propositions \ref{hyp} and \ref{conic}, i.e. corresponding to one of the pairs $(Y,r)=(T,-13),\ (T,-24),\ (T,-37), (Q,-13), (Q,-24), (Q,-37), (Q,-52), (Q,-69),$ $(Z,-13)$. Let $S'$ be a K3 surface which is contained in the same Fano 3-fold $Y$ and specializes $S$, i.e. $\Pic(S)$ is primitively embedded in $\Pic(S')$. We recall that $\Pic(S)$ is generated by $H_S$ and $C$, where $C$ is the class of the curve blown up on $Y$ to construct the weak Fano threefold $X$. We use the same notation for their corresponding classes in $\Pic(S')\supset \Pic(S)$. Assume that $C$ is still the class of a smooth irreducible curve and that $sH_S-C$ is still nef and big. Then, the same arguments used for $S$, show that the surface $S'$ admits an involution induced by 
a birational transformation of $Y$. That is, for these kinds of construction we do not need to impose $\rho (S)=2$ (this assumption is used uniquely to compute the full automorphism group). More in general, the birational transformation of $Y$ constructed as in Propositions \ref{hyp}, \ref{conic} and \ref{prop: Fano del Pezzo fibration}, induce involutions on smooth K3 surfaces $S\in |-K_Y|$, independently on the Picard number of $S$.}\end{rem}

\begin{rem}{\rm The same involution on a K3 surface $S$ can be induced by a birational transformation on $Y$ constructed in two different ways. For example, we observe that if $Y=Q$ and $S\in |-K_Y|$ is characterized by $r=-13$, then it admits two different interesting curves $C$ and $C'$. The first has $(g,d)=(14,13)$ and the second $(g,d)=(0,1)$. Let us denote $X$ (resp. $X'$) the blow-up of $Y$ in $C$ (resp. $C'$). Then $\varphi_{|-K_X|}:X\ra \mathbb{P}^3$ is a double cover of $\mathbb{P}^3$ and $X'$ admits a structure as conic bundle (see Example \ref{ex: r=-13,Q}). Both these models define a birational transformation on $Y$ which restricts to the unique involution which exists on $S$. 

A similar phenomenon appears, for example, if $Y=Q$, $S\in |-K_Y|$ is characterized by $r=-37$, $C$ has invariant $(8,11)$ and $C'$ has invariants $(0,5)$, and if $Y=\mathbb{P}^3$, $S\in |-K_Y|$ is characterized by $r=-28$, $C$ has invariants $(10,10)$ and $C'$ has invariant $(2,6)$. 
}\end{rem}


\begin{thebibliography}{{Ogu}12}

\bibitem[AK16]{AbbanKal}
Hamid Ahmadinezhad and Anne-Sophie Kaloghiros.
\newblock Non-rigid quartic 3-folds.
\newblock \emph{Compos. Math.}, 152(5):955--983, 2016.

\bibitem[ACM26]{ACM}
Carolina Araujo, Alessio Corti, and Alex Massarenti.
\newblock Birational geometry of Calabi-Yau pairs and 3-dimensional Cremona
  transformations.
\newblock \emph{J. Reine Angew. Math.}, 2026(832):1--57, 2026.

\bibitem[APZ24]{APZ}
Carolina Araujo, Daniela Paiva, and Sokratis Zikas.
\newblock On Gizatullin's problem for quartic surfaces of Picard rank 2.
\newblock \emph{Algebraic Geometry}, 13(6):866--897, 2026.

\bibitem[AS08]{AS08}
M. Artebani and A. Sarti,
\emph{Non-symplectic automorphisms of order 3 on K3 surfaces},
Math. Ann. \textbf{342} (2008), no.~4, 903--921.


\bibitem[AST11]{AST}
Michela Artebani, Alessandra Sarti, and Shingo Taki.
\newblock K3 surfaces with non-symplectic automorphisms of prime order.
\newblock \emph{Math. Z.}, 268(1-2):507--533, 2011.

\bibitem[Bel26]{fanography}
Pieter Belmans.
\newblock Fanography.
\newblock \url{https://fanography.info}, 2026.

\bibitem[Ben13]{B}
Olivier Benoist.
\newblock S\'eparation et propri\'et\'e de Deligne-Mumford des champs de
  modules d'intersections compl\`etes lisses.
\newblock \emph{J. Lond. Math. Soc.}, 87:138--156, 2013.

\bibitem[BCHM10]{BCHM}
Caucher Birkar, Paolo Cascini, Christopher~D. Hacon, and James McKernan.
\newblock Existence of minimal models for varieties of log general type.
\newblock \emph{J. Amer. Math. Soc.}, 23(2):405--468, 2010.

\bibitem[BL15]{BLCubics}
J\'er\'emy Blanc and St\'ephane Lamy.
\newblock On birational maps from cubic threefolds.
\newblock \emph{North-West. Eur. J. Math.}, 1:55--84, 2015.

\bibitem[BLZ21]{BLZ}
J\'er\'emy Blanc, St\'ephane Lamy, and Susanna Zimmermann.
\newblock Quotients of higher-dimensional Cremona groups.
\newblock \emph{Acta Math.}, 226(2):211--318, 2021.

\bibitem[Cor95]{Corti}
Alessio Corti.
\newblock Factoring birational maps of threefolds after Sarkisov.
\newblock \emph{J. Algebraic Geom.}, 4(2):223--254, 1995.

\bibitem[Cor00]{Corti2rays}
Alessio Corti.
\newblock Singularities of linear systems and 3-fold birational geometry.
\newblock In \emph{Explicit birational geometry of 3-folds}, volume 281 of
  London Math. Soc. Lecture Note Ser., pages 259--312. Cambridge Univ. Press,
  Cambridge, 2000.

\bibitem[CHNP13]{CHNP}
Alessio Corti, Mark Haskins, Johannes Nordstr\"om, and Tommaso Pacini.
\newblock Asymptotically cylindrical Calabi-Yau 3-folds from weak Fano
  3-folds.
\newblock \emph{Geom. Topol.}, 17(4):1955--2059, 2013.

\bibitem[CK16]{CortiKal}
Alessio Corti and Anne-Sophie Kaloghiros.
\newblock The Sarkisov program for Mori fibred Calabi-Yau pairs.
\newblock \emph{Algebr. Geom.}, 3(3):370--384, 2016.

\bibitem[CM13]{Cutrone-Marshburn}
Joseph~W. Cutrone and Nicholas~A. Marshburn.
\newblock Towards the classification of weak Fano threefolds with $\rho=2$.
\newblock \emph{Cent. Eur. J. Math.}, 11(9):1552--1576, 2013.

\bibitem[CM25]{cutroneMarshburn2}
Joseph~W. Cutrone and Nicholas~A. Marshburn.
\newblock An update on the classification of rank 2 weak Fano threefolds.
\newblock \emph{Taiwanese J. Math.}, 29(6):1283--1295, 2025.

\bibitem[Dol96]{Do-mir}
Igor~V. Dolgachev.
\newblock Mirror symmetry for lattice polarized K3 surfaces.
\newblock \emph{J. Math. Sci.}, 81(3):2599--2630, 1996.
\newblock Algebraic geometry, 4.

\bibitem[Dol11]{Do}
Igor~V. Dolgachev.
\newblock Quartic surfaces and Cremona transformations.
\newblock Lecture in the workshop \emph{Arithmetic and Geometry of K3 surfaces
  and Calabi-Yau threefolds}, University of Toronto and Fields Institute,
  August 16--25, 2011.

\bibitem[Dol12]{Do2}
Igor~V. Dolgachev.
\newblock \emph{Classical algebraic geometry}.
\newblock Cambridge University Press, Cambridge, 2012.
\newblock A modern view.

\bibitem[Fuj80]{Fu}
Takao Fujita.
\newblock On the hyperplane section principle of Lefschetz.
\newblock \emph{J. Math. Soc. Japan}, 32(1):153--169, 1980.

\bibitem[GLP10]{Galluzzi}
Federica Galluzzi, Giuseppe Lombardo, and Chris Peters.
\newblock Automorphs of indefinite binary quadratic forms and K3-surfaces with
  Picard number 2.
\newblock \emph{Rend. Sem. Mat. Univ. Politec. Torino}, 68(1):57--77, 2010.

\bibitem[HM13]{HMcK}
Christopher~D. Hacon and James McKernan.
\newblock The Sarkisov program.
\newblock \emph{J. Algebraic Geom.}, 22(2):389--405, 2013.

\bibitem[IM71]{IskovskihManin}
Vasilii Iskovskikh and Ju.~I. Manin.
\newblock Three-dimensional quartics and counterexamples to the L\"uroth
  problem.
\newblock \emph{Mat. Sb. (N.S.)}, 86(128):140--166, 1971.

\bibitem[Isk77]{IskI}
Vasilii Iskovskikh.
\newblock Fano 3-folds. I.
\newblock \emph{Mathematics of the USSR-Izvestiya}, 11:485--527, 1977.

\bibitem[Isk78]{IskII}
Vasilii Iskovskikh.
\newblock Fano 3-folds. II.
\newblock \emph{Mathematics of the USSR-Izvestiya}, 12:469--506, 1978.

\bibitem[IP99]{IskProk}
V.~A. Iskovskikh and Yuri~G. Prokhorov.
\newblock Fano varieties.
\newblock In \emph{Algebraic geometry, V}, volume~47 of Encyclopaedia Math.
  Sci., pages 1--247. Springer, Berlin, 1999.

\bibitem[JPR05]{JPRI}
Priska Jahnke, Thomas Peternell, and Ivo Radloff.
\newblock Threefolds with big and nef anticanonical bundles. I.
\newblock \emph{Math. Ann.}, 333(3):569--631, 2005.

\bibitem[JPR11]{JPRII}
Priska Jahnke, Thomas Peternell, and Ivo Radloff.
\newblock Threefolds with big and nef anticanonical bundles II.
\newblock \emph{Cent. Eur. J. Math.}, 9(3):449--488, 2011.

\bibitem[Kaw01]{Kawakita}
Masayuki Kawakita.
\newblock Divisorial contractions in dimension three which contract divisors
  to smooth points.
\newblock \emph{Invent. Math.}, 145(1):105--119, 2001.

\bibitem[Kaw24]{Kawakitabook}
Masayuki Kawakita.
\newblock \emph{Complex algebraic threefolds}, volume 209 of Cambridge Studies
  in Advanced Mathematics.
\newblock Cambridge University Press, Cambridge, 2024.

\bibitem[Knu02]{Knutsen}
Andreas~Leopold Knutsen.
\newblock Smooth curves on projective K3 surfaces.
\newblock \emph{Math. Scand.}, 90(2):215--231, 2002.

\bibitem[KM98]{KollarMori}
J\'anos Koll\'ar and Shigefumi Mori.
\newblock \emph{Birational geometry of algebraic varieties}.
\newblock Cambridge University Press, 1998.

\bibitem[Laz04]{Lazarsfeld}
Robert Lazarsfeld.
\newblock \emph{Positivity in algebraic geometry. I}, volume~48 of
  Ergebnisse der Mathematik und ihrer Grenzgebiete. 3. Folge. A Series of
  Modern Surveys in Mathematics [Results in Mathematics and Related Areas.
  3rd Series. A Series of Modern Surveys in Mathematics].
\newblock Springer-Verlag, Berlin, 2004.
\newblock Classical setting: line bundles and linear series.

\bibitem[LB82]{LeBarz}
Patrick Le~Barz.
\newblock Formules multis\'ecantes pour les courbes gauches quelconques.
\newblock In Patrick Le~Barz and Yves Hervier, editors, \emph{Enumerative
  Geometry and Classical Algebraic Geometry}, volume~24 of Progress in
  Mathematics, pages 165--197. Birkh\"auser, Boston, 1982.

\bibitem[Lee23]{Lee}
Kwangwoo Lee.
\newblock Automorphisms of K3 surfaces with Picard number two.
\newblock \emph{Bull. Korean Math. Soc.}, 60(6):1427--1437, 2023.

\bibitem[Mas14]{Mase2014}
Makiko Mase.
\newblock Families of K3 surfaces in smooth Fano 3-folds with Picard number 2.
\newblock \emph{Vietnam Journal of Mathematics}, 42(3):295--304, 2014.

\bibitem[MM64]{Matsumura}
Hideyuki Matsumura and Paul Monsky.
\newblock On the automorphisms of hypersurfaces.
\newblock \emph{J. Math. Kyoto Univ.}, 3:347--361, 1963/64.

\bibitem[MM81]{MM81}
Shigefumi Mori and Shigeru Mukai.
\newblock Classification of Fano 3-folds with $B_2\geq 2$.
\newblock \emph{Manuscripta Math.}, 36(2):147--162, 1981.

\bibitem[MM03]{MM03}
Shigefumi Mori and Shigeru Mukai.
\newblock Erratum: Classification of Fano 3-folds with $B_2\geq 2$.
\newblock \emph{Manuscripta Math.}, 110(3):407, 2003.

\bibitem[Mor84]{Morrison}
David Morrison.
\newblock On K3 surfaces with large Picard number.
\newblock \emph{Invent. Math.}, 75:105--121, 1984.

\bibitem[Nik79]{nikulin}
Vyacheslav Nikulin.
\newblock Finite automorphism groups of K\"ahler K3 surfaces.
\newblock \emph{Trudy Moskov. Mat. Obshch.}, 38:75--137, 1979.

\bibitem[Nik80]{Nikulin2}
Vyacheslav Nikulin.
\newblock Integral symmetric bilinear forms and some of their applications.
\newblock \emph{Math. USSR Izv.}, 14:103--167, 1980.

\bibitem[Nik83]{Nikulin3}
Vyacheslav Nikulin.
\newblock Factor groups of groups of automorphisms of hyperbolic forms with
  respect to subgroups generated by 2-reflections.
\newblock \emph{J. Soviet Math.}, 22:1401--1475, 1983.

\bibitem[Ogu94]{Oguiso-threefold}
Keiji Oguiso.
\newblock Two remarks on Calabi-Yau Moishezon threefolds.
\newblock \emph{J. Reine Angew. Math.}, 452:153--161, 1994.

\bibitem[Ogu13]{Oguiso1}
Keiji Oguiso.
\newblock Quartic K3 surfaces and Cremona transformations.
\newblock In \emph{Arithmetic and geometry of K3 surfaces and Calabi-Yau
  threefolds}, volume~67 of Fields Inst. Commun., pages 455--460. Springer,
  New York, 2013.

\bibitem[Ogu20]{Oguiso2}
Keiji Oguiso.
\newblock Smooth quartic K3 surfaces and Cremona transformations, II.
\newblock \emph{Nagoya Mathematical Journal}, 239:110--122, 2020.

\bibitem[PQ25]{paivaquedo}
Daniela Paiva and Ana Quedo.
\newblock Automorphisms of quartic surfaces and Cremona transformations.
\newblock \emph{Journal of Pure and Applied Algebra}, 229(1):107850, 2025.

\bibitem[Pro18]{Pro18}
Yuri~G. Prokhorov.
\newblock The rationality problem for conic bundles.
\newblock \emph{Russian Mathematical Surveys}, 73(3):375--456, 2018.

\bibitem[PCS05]{PrzhiyalkovskiCheltsovShramov}
V.~V. Przhyjalkowski, I.~A. Cheltsov, and K.~A. Shramov.
\newblock Hyperelliptic and trigonal Fano threefolds.
\newblock \emph{Izv. Ross. Akad. Nauk Ser. Mat.}, 69(2):145--204, 2005.

\bibitem[Que26]{Quedo26}
Ana Quedo.
\newblock Automorphisms of hypersurfaces in polarized varieties.
\newblock Preprint, arXiv:2610.00709, 2026.

\bibitem[RS09]{RS09}
G.~V. Ravindra and V.~Srinivas.
\newblock The Noether--Lefschetz theorem for the divisor class group.
\newblock \emph{Journal of Algebra}, 322(9):3373--3391, 2009.

\bibitem[Rei83]{Reid}
Miles Reid.
\newblock Minimal models of canonical 3-folds.
\newblock In \emph{Algebraic varieties and analytic varieties (Tokyo, 1981)},
  volume~1 of Advanced Studies in Pure Mathematics, pages 131--180.
  North-Holland, Amsterdam, 1983.

\bibitem[SD74]{SaintDonat}
Bernard Saint-Donat.
\newblock Projective models of K-3 surfaces.
\newblock \emph{Am. J. Math.}, 96:602--639, 1974.

\bibitem[Sch25]{Schnattinger}
Anne Schnattinger.
\newblock Weak Fano threefolds arising as the blow up a hyperquadric in
  $\mathbb{P}^4$ along a curve.
\newblock Preprint, arXiv:2512.20315, 2025.

\bibitem[Sho80]{Sh}
V.~V. Shokurov.
\newblock Smoothness of the general anticanonical divisor on a Fano 3-fold.
\newblock \emph{Math. USSR, Izv.}, 14:395--405, 1980.

\bibitem[Tak98]{Takahashi}
Nobuyoshi Takahashi.
\newblock An application of Noether-Fano inequalities.
\newblock \emph{Math. Z.}, 228:1--9, 1998.

\bibitem[Tzi03]{Tziolas}
Nikolaos Tziolas.
\newblock Terminal 3-fold divisorial contractions of a surface to a curve. I.
\newblock \emph{Compos. Math.}, 139(3):239--261, 2003.

\bibitem[vG05]{vG}
Bert van Geemen.
\newblock Some remarks on Brauer groups of K3 surfaces.
\newblock \emph{Advances in Mathematics}, 197:222--247, 2005.

\bibitem[Zik23a]{Zikas}
Sokratis Zikas.
\newblock Rigid birational involutions of $\mathbb{P}^3$ and cubic threefolds.
\newblock \emph{J. \'Ec. Polytech., Math.}, 10:233--252, 2023.

\bibitem[Zik23b]{ZikCubics}
Sokratis Zikas.
\newblock Sarkisov links with centre space curves on smooth cubic surfaces.
\newblock \emph{Publ. Mat., Barc.}, 67(2):481--513, 2023.

\end{thebibliography}
\end{document}